\documentclass[10pt]{article}

\usepackage{amssymb,latexsym,amsmath,epsfig,amsthm}
\usepackage[hidelinks]{hyperref}
\usepackage[numbers,square,comma]{natbib}
\usepackage{booktabs}
\usepackage{enumitem}
\usepackage{float}
\usepackage{cleveref}
\usepackage{subcaption}
\usepackage[euler]{textgreek}
\usepackage{thm-restate}
\usepackage[title]{appendix}
\usepackage{siunitx}

\newtheorem{corollary}{Corollary}
\newtheorem{lemma}{Lemma}

\newtheorem{proposition}{Proposition}

\theoremstyle{definition}
\newtheorem{definition}{Definition}

\title{A Counter Machine in Infinite Chess with Finitely Many Pieces}
\author{Matthew Bolan\footnotemark[1] \and Andreas Tsevas\footnotemark[2]}
\date{}

\begin{document}

\maketitle

\begingroup
\renewcommand{\thefootnote}{\fnsymbol{footnote}}
\footnotetext[1]{%
\begin{tabular}[t]{@{}l@{\qquad\qquad}l@{}}
\begin{tabular}[t]{@{}l@{}}
Department of Mathematics\\
University of Toronto\\
Bahen Centre\\
40 St. George Street, Room 6290\\
Toronto, Ontario, M5S 2E4\\
Canada\\
\texttt{matthew.bolan@mail.utoronto.ca}
\end{tabular} &
\footnotemark[2]%
\begin{tabular}[t]{@{}l@{}}
Department of Physics\\
Ulm University\\
Albert-Einstein-Allee 11\\
89081 Ulm\\
Germany\\
\texttt{andreas.tsevas@uni-ulm.de}
\end{tabular}%
\end{tabular}%
}
\endgroup

\begin{abstract}
    We prove that chess played on an infinitely large chessboard with finitely many pieces can simulate every $\Sigma_1^0$ game. This is achieved by embedding into the infinite chessboard a counter machine capable of accepting input from both players. Consequently, not only is infinite chess Turing complete, but the set of White-winning positions of infinite chess with finitely many pieces is $\Pi_1^1$-complete, and for any hyperarithmetic set $A$ there is some winning position $p$ such that $A$ is recursive in any winning strategy for $p$. This also implies that every recursive ordinal is realized as a game value of infinite chess with finitely many pieces. All these results hold with a uniformly bounded finite number of pieces, independent of the game being simulated, and under the principal rule variations of infinite chess: both with and without the fifty-move rule, and both under the usual checkmate win condition and under the misère `selfmate' win condition.
\end{abstract}


\vspace{0.5em}

\section{Introduction}
The purpose of this paper is to answer several open problems on the computational complexity of playing infinite chess. Infinite chess is a natural extension of the rules of chess to allow play on the integer lattice $\mathbb Z^2$, already studied in \cite{bolan2026universality,brumvele2012mate,evans2013transfinite,evans2017position}. This extension is mostly standard: Queens, bishops, and rooks move in the same directions as in the finite case, but may now move any finite number of squares, since they are no longer confined by the edges of the chessboard. Kings, knights, and pawns move as expected, though there is no concept of pawn promotion or castling, and pawns are assumed never to be able to move two squares at once. Each player has exactly one king, infinite play is defined to be a draw, and the rules of check, checkmate, and stalemate remain unchanged. The threefold repetition draw rule is usually omitted, as it only serves as a finite proxy for the convention that infinite play is drawn. In the previous literature on infinite chess, the fifty-move rule of chess is also usually omitted, but we sidestep the question of whether to include it by producing versions of our construction for both scenarios.

Lacking a natural starting position, most questions about infinite chess concern individual positions. This raises the issue of how such positions should be specified: for computability-theoretic purposes, it is desirable to exclude trivial examples where all difficulty lies in decoding the game tree from some convoluted encoding. Accordingly, positions with finitely many pieces are required to be given as a computable list of piece types and locations of known finite length. This encoding is desirable because, after any finite play, both move legality and whether the game has ended are decidable. Henceforth, all positions with finitely many pieces are assumed to be given in this form.

In 2010, Richard Stanley asked \cite{MO2010decidability} about the decidability of positions in infinite chess having finitely many pieces. In \cite{brumvele2012mate}, it was shown that the question of whether White can mate in $n$ moves for a given $n\in\mathbb{N}$ is decidable, but in the absence of a bound on $n$ for a given position this was not enough to show the decidability of the problem in general. Indeed, it is known that no such bound on $n$ exists, as was first discussed in the answers to \cite{MO2011Checkmate} and shown in \cite{evans2013transfinite}. In fact, there exist positions where White can always force mate in finite time, but Black can choose to delay mate by an arbitrarily large number of moves. This led to the consideration of ordinal game values, which measure the depth of the game tree until checkmate under optimal play \cite{evans2013transfinite}. For instance, it was shown in 2017 that infinite chess with infinitely many pieces realizes positions of game value $\omega^4$ \cite{evans2017position}.

In 2026, the authors of the present paper showed that infinite chess with infinitely many pieces is as powerful and as strategically complex as it could possibly be, by showing that it can simulate a very large class of games which contains infinite chess itself \cite{bolan2026universality}. However, since that construction necessarily uses infinitely many pieces and cannot be adapted to the finite-piece case, many questions about the complexity of infinite chess with finitely many pieces still remained open. In particular, it remained unknown whether the winning position problem was undecidable and, if so, what its precise computability-theoretic complexity was.

In this paper, we resolve these questions by constructing a computer made of chess pieces on the infinite board. In this computer, optimal gameplay by the two players simulates the execution of some program taking occasional input from each player, such that White forcibly checkmates Black if and only if this chess computer halts. All in all, we demonstrate that infinite chess (including its main rule variations) not only can simulate the execution of any Turing machine, but it can also simulate any automaton that can ask one or two adversarial agents for arbitrary countable input during runtime --- all using a uniformly bounded finite number of pieces, independent of the program being simulated. This computer we create is simple enough to embed onto a chessboard but powerful enough to simulate a very large class of games, which in turn is strong enough to give our main results on the complexity of infinite chess.

Our principal result is to show that every $\Sigma^0_1$ game arises from a chess position in a strong sense, first shown for `orthodox' infinite chess without the fifty-move rule:

\begin{restatable}{thm}{mainthm}
    \label{thm:main}
    There exist a finite number $N_g\in\mathbb{N}$ and a computable algorithm which, given any $\Sigma^0_1$ game $G$, computes an infinite chess position $p$ with $N_g$ pieces, having the following properties:
    \begin{enumerate}[label=(\roman*)]
        \item White can force a win from $p$ if and only if player $1$ can force a win in $G$. Black can force a win or draw from $p$ if and only if player $2$ can force a win in $G$.
        \item For any winning strategy $\sigma$ in $p$ for White, there exists a $\Delta_1^{0,\sigma}$ winning strategy for player~1 in $G$ and vice versa. For any winning or drawing strategy $\tau$ in $p$ for Black, there exists a $\Delta_1^{0,\tau}$ winning strategy for player~2 in $G$ and vice versa.
    \end{enumerate}
    We say that the chess position $p$ `simulates' the Gale-Stewart game $G$.
\end{restatable}

Our proof of Theorem~\ref{thm:main} will be fully constructive, thus explicitly yielding the algorithm mentioned in the statement of the theorem.

As mentioned, it will turn out that all our results are valid both in the presence and in the absence of the fifty-move rule. Moreover, we will show that the results of this paper apply not only to normal infinite chess but also to misère infinite chess, which is played under normal chess rules with a swapped win condition under which each player aims to have their own king checkmated:

\begin{restatable}{thm2}{secondthm}
    \label{thm:secondthm}
    Theorem~\ref{thm:main} and all corollaries of Section~\ref{sec:results} hold for all the following rule combinations of infinite chess:
    \begin{enumerate}[label=(\roman*)]
        \item Infinite chess without the fifty-move rule,
        \item Infinite chess with the fifty-move rule,
        \item Misère infinite chess without the fifty-move rule and
        \item Misère infinite chess with the fifty-move rule.
    \end{enumerate}
\end{restatable}

Section~\ref{sec:preliminaries} introduces the technical definitions used throughout the paper. In particular, it defines the class of games we wish to simulate and the counter machine used to realize those simulations on the chessboard.

Section~\ref{sec:chess-minsky-machine-with-input} is devoted to the construction of all the chess components needed to assemble the positions realizing the machine on the infinite chessboard. Sections~\ref{sec:register-mechanism}, \ref{sec:global-logic} and \ref{sec:main_components} serve as the centerpiece of the chess analysis, and they outline the global logic dictating play in the chess position overall. Subsequent subsections of Section~\ref{sec:chess-minsky-machine-with-input} dive into specific aspects of the position in greater detail, analyzing how they function and how they fit into the broader scheme. Finally, Section~\ref{sec:assembly} concludes the chess analysis with a brief overview and a proof of correctness of the chess construction, while Section~\ref{sec:extensions} discusses a possible extension of the construction.

Section~\ref{sec:results} completes the proof of Theorems~\ref{thm:main} and \ref{thm:secondthm} and discusses their consequences in great detail. Essentially, the theorems allow us to leverage the theory of $\Sigma^0_1$ games in order to resolve a number of open questions about the complexity of infinite chess. A reader only interested in the main mathematical results about the complexity of infinite chess can skip ahead to that section.

\section*{Acknowledgments}
We are grateful to Naviary, the creator of \url{https://www.infinitechess.org}, for enabling us to test our positions on his website and kindly accommodating our requests for features. We wish to thank the founders and maintainers of MathOverflow for enabling the initial discussions of infinite chess which led to this work. We also wish to thank Joel David Hamkins and Davide Leonessi for their organization of the Infinite Games Workshop in 2023, and Joel David Hamkins for his encouragement and for taking time for a discussion with us.

Matthew Bolan acknowledges and is grateful for the support of an Ontario Graduate Scholarship.

On December 26, 2026, while the present paper was in preparation, we were contacted by Marcos Martín Salvador, who has produced an independent AI-assisted Lean-verified result recovering Corollary~\ref{cor:turing} of the present paper, thus establishing the undecidability of infinite chess with finitely many pieces \cite{MartinSalvador2026Chess}.

\section*{Statement on AI Use}
The mathematical ideas, chess constructions, figures, and proofs presented in this paper were developed by the authors without the use of AI tools. AI assistance was introduced only during the final stages of manuscript preparation to polish the language and improve the exposition. The accompanying software repository described in Appendix~\ref{sec:app_source} was subsequently developed with substantial assistance from ChatGPT and is provided for illustrative purposes.

\section{Preliminaries}
\label{sec:preliminaries}
In this section, we introduce the game-theoretic and computational preliminaries underlying our construction.

\subsection{Infinite Chess as a Gale-Stewart Game}
\label{sec:gs-games}
We first define the relevant class of games we wish to simulate in infinite chess. A \emph{Gale-Stewart game}, first defined in \cite{GaleStewart1953}, is a game of perfect information played between two players in which the players name in turn elements of some discrete space $X$. Play proceeds endlessly, so that a sequence $s \in X^\mathbb{N}$ is produced. The first player then wins if $s$ lies in some payoff set $S \subseteq X^\mathbb{N}$, otherwise the second player wins. We are only concerned with the case $X = \mathbb{N}$, and henceforth the term Gale-Stewart game will imply $X = \mathbb{N}$.

A Gale-Stewart game is further called \emph{open} (resp.\ \emph{closed}) if the payoff set $S$ is open (resp.\ closed) in the product topology on $\mathbb{N}^\mathbb{N}$. It is known that if the payoff set is open or closed (in fact any Borel set), then one of the two players has a winning strategy \cite{GaleStewart1953,martin1975}. Open Gale-Stewart games have the further property that, if the first player ultimately wins a given play of the game, then there was some finite time at which the win was guaranteed. In particular, there exists a predicate $P$ such that
\begin{equation} \label{open_predicate}
    f \in S \quad\Longleftrightarrow\quad \exists n P(\bar f(n)),
\end{equation}
where $\bar f(n)$ is the sequence of moves $(f(0), \dots, f(n-1))$. A similar statement holds for the second player in closed games.

We call a game a $\Sigma^0_1$ game or a \emph{recursively enumerable} game if the payoff set $S$ is recursively enumerable i.e., if it is a $\Sigma^0_1$ set in the product topology, or equivalently, if the predicate $P$ in \eqref{open_predicate} exists and is recursively enumerable. Similarly, a game is called a $\Pi^0_1$ game if $S$ is a $\Pi^0_1$ set. Note that all $\Sigma^0_1$ games are open games, while all $\Pi^0_1$ games are closed, and that these two types of games are equivalent by switching the roles of player~1 and player~2. We will refer to the player with the $\Sigma^0_1$ payoff set as the \emph{open player}, while the player with the $\Pi^0_1$ payoff set will be called the \emph{closed player}.

After fixing some encoding of chess moves as natural numbers, any infinite chess position gives rise to some Gale-Stewart-like game. However, it is not actually a Gale-Stewart game, for chess allows draws, play does not always continue infinitely, and the list of available moves changes from turn to turn. We remedy the first of these by considering draws as part of Black's payoff set; in our positions Black is always satisfied with a draw while White never is. The other two are lesser concerns, and can be remedied by declaring numbers encoding illegal moves as an instant loss for the respective player, and allowing any number as a move after the actual chess game has ended. Once these changes are made, any chess position gives rise to some Gale-Stewart game. Note that considering draws as wins for Black is not as restrictive as it may initially seem, for by also considering the game where draws lie in White's payoff set one can determine the correct result of the original chess game with no such assumptions.

As checkmate in chess always occurs in finite time if it occurs, the Gale-Stewart game associated with a chess position is necessarily open. As draws are as good as wins for Black, White will be the open player under this convention. If our chess position is further given as a recursive finite list of pieces, then the associated Gale-Stewart game is necessarily a $\Sigma^0_1$ game for White. This is simply because after finitely many moves on the corresponding chessboard one can always decide if White has won yet by some finite computation, and this gives the needed predicate.

In the context of Gale-Stewart games, a \emph{strategy} for a player is a function $\tau: \mathbb N^{<\omega} \to \mathbb N$ mapping finite sequences of natural numbers to natural numbers. If a player playing according to $\tau$ wins the game against all possible strategies of his opponent, then $\tau$ is a \emph{winning strategy} for that player. For White, the open player in our formulation of infinite chess, this notion agrees with the usual notion of a winning strategy. From Black's perspective, however, the corresponding chess game is naturally viewed as a $\Pi^0_1$ game with Black as the first player. Since under our convention Black is satisfied with either a win or a draw in the chess game, we therefore call a winning strategy for Black in the corresponding $\Pi^0_1$ game a \emph{drawing strategy} for the chess game.

For $\Sigma^0_1$ games the recursively enumerable predicate $P$ in \eqref{open_predicate} can in fact be assumed to be recursive, as we will see in the proof of Theorem~\ref{thm:main} in Section~\ref{sec:results}. This means one can always computably test whether the current move history contains a certified payoff witness and end the chess game, if so. Contrasting this to $\Delta^0_1$ games, where such recursive predicates exist for the payoff sets of both players, it is natural to expect that play as the closed player Black is in general more difficult than that of the open player White, which we will make more precise in terms of the complexities of winning and drawing strategies in Section~\ref{sec:results}.

Further, because infinite chess is an open game, the theory of ordinal \emph{game values} applies, which are inductively defined for positions as follows: If Black is in checkmate, the position has game value $0$. Otherwise, if Black is to move and all available moves lead to a position with an assigned game value, then the position has game value equal to the ordinal supremum of the game values of all these options. Finally, if White is to move and can move to at least one position with a game value, then the current position has a game value equal to the minimum of all available game values plus one.

If a position has a finite game value $n$, then this notion agrees with the notion of mate-in-$n$ common to chess puzzles. As in the finite board case, if the starting position has some game value assigned to it, then White can win by always choosing some move leading to a position with smaller game value. The fundamental observation of game values is that the positions having an ordinal game value are precisely the positions that are winning for White. Since infinite chess positions with finitely many pieces are computable, it is known that their game values are bounded above by $\omega_1^{\text{CK}}$ \cite{evans2013transfinite}.

\subsection{Halting Games on Minsky Machines with Input}
\label{sec:halting-minsky}
In order to prove Theorem~\ref{thm:main}, we require some model of computation simple enough to simulate in chess but strong enough to simulate any $\Sigma^0_1$ game. A \emph{Minsky machine} as defined in \cite{MinskyBook1967} is a primitive type of counter machine consisting of finitely many unbounded registers capable of holding a single non-negative integer each, a finite list of labeled states of type $\operatorname{INC}(r,z)$, $\operatorname{JZDEC}(r, z_{0}, z_{>0})$, or $\operatorname{HALT}$, and a pointer to the machine's current state. In operation, if the Minsky machine's current state is of type $\operatorname{INC}(r,z)$, then the machine increments register $r$ by $1$, and sets its current state to $z$. Otherwise, if the current state is of type $\operatorname{JZDEC}(r, z_{0}, z_{>0})$, the machine jumps to state $z_{0}$ if register $r$ reads $0$ and otherwise decrements $r$ by $1$ and jumps to state $z_{>0}$. Operation continues in this manner until a $\operatorname{HALT}$ state is reached. This specific counter machine is very interesting because with enough registers it was shown to be Turing complete, despite being extremely simple \cite{MinskyBook1967}.

To be able to simulate games with potentially infinitely many options each turn, we must go beyond mere Minsky machines and allow our players to occasionally write arbitrary values to a register. Therefore we introduce two new state types to our Minsky machine, namely $\operatorname{WHITE}(z)$, which lets White increment the first register by an arbitrary positive integer, and $\operatorname{BLACK}(z)$, which lets Black write an arbitrary value to the first register, and then has the machine jump to state $z$. We call such augmented machines \emph{Minsky machines with input}:

\begin{definition}
\label{def:Minsky-machine-with-input}
    A \emph{Minsky machine with input} $\mathcal{M}$ is a counter machine consisting of finitely many unbounded registers $r_1, \ldots, r_n$ capable of holding a single non-negative integer each, a finite list of labeled states $z_1, \ldots, z_k$, a pointer to the machine's current state and two oracles, called White and Black. The states may have the following types:
    \begin{enumerate}[label=(\roman*)]
        \item $\operatorname{INC}(r,z)$: Increment the content of register $r$ by $1$ and set the pointer to state $z$.
        \item $\operatorname{JZDEC}(r, z_{0}, z_{>0})$: If register $r$ contains $0$, set the pointer to state $z_{0}$, else decrement the content of register $r$ by $1$ and set the pointer to state $z_{>0}$.
        \item $\operatorname{WHITE}(z)$: The white oracle chooses a positive integer $x$. Increment the content of register $r_1$ by $x$ and set the pointer to state $z$.
        \item $\operatorname{BLACK}(z)$: The black oracle chooses a non-negative integer $x$. Set the content of register $r_1$ to $x$ and set the pointer to state $z$.
        \item HALT: Stop the machine.
    \end{enumerate}
    The machine is initialized with some starting values in the contents of its registers and with the pointer set to some initial state. Then it runs until a HALT state is reached, if ever.
\end{definition}

Given such machines, we define the following two-player game:

\begin{definition}
\label{def:halting-game}
    Given a Minsky machine with input $\mathcal{M}$, the \emph{halting game} $H_\mathcal{M}$ is the following game played between two players, White and Black. The Minsky machine with input is executed and the two players take the roles of their respective eponymous oracles, such that White names a positive integer whenever the machine reaches a WHITE state and Black names a non-negative integer whenever the machine reaches a BLACK state. White wins this game if and only if the machine ever halts, otherwise Black wins the game.
\end{definition}

It is known that Minsky machines (without input) with at least two registers are Turing complete, and further that for any partial recursive function $f$ of one variable, there exists a Minsky machine with three registers such that when the registers are initialized with $(n,0,0)$ the machine outputs $(f(n),0,0)$ when it halts \cite{Schroeppel1972}. From this we see that simulating arbitrary halting games for Minsky machines with two registers would be enough to show that the question of who wins a game of infinite chess is undecidable. In order to simulate arbitrary $\Sigma^0_1$ games via halting games, we claim that it suffices to simulate Minsky machines with input having just three registers, which will be proven in Section~\ref{sec:results}. Therefore, in order to establish Theorem~\ref{thm:main}, it suffices to show we can simulate in chess arbitrary instances of such halting games using a bounded number of pieces.

\section{Chess Minsky Machine with Input}
\label{sec:chess-minsky-machine-with-input}
In order to simulate halting games (Definition~\ref{def:halting-game}) and prove Theorem~\ref{thm:main}, we must devise some way of storing at least three arbitrarily large natural numbers on a chessboard, some way to track states and transition between them appropriately, and some way to execute each of the five instructions required for a Minsky machine with input (Definition~\ref{def:Minsky-machine-with-input}). In the rest of this section we will demonstrate exactly how to achieve that with three registers.

We briefly clarify our conventions concerning draw rules in infinite chess. Throughout this section, we disregard the threefold repetition rule. We also disregard, unless explicitly stated otherwise, the fifty-move rule, under which a player may claim a draw if no pawn move or capture has occurred during the preceding fifty moves by each player \cite{FIDE50}. This rule, meant to prevent finite chess players from wasting their opponent's finite time, is typically ignored on the infinite chessboard where long maneuvers are commonplace. We return to the fifty-move rule in Section~\ref{sec:fifty}.

\subsection{Register Mechanism}
\label{sec:register-mechanism}
In this section, we describe the layout of the machine and a plan for the registers. The current state of our Minsky machine will be represented on the chessboard by the position of a white queen, called the \emph{state queen}. The values of three registers will be encoded by the positions of three black queens, the \emph{register queens}. During normal play, the state queen will be forced along a narrow path through the machine. While doing this, she makes threats Black must constantly respond to, at some point forcing Black to modify the positions of those black queens representing the registers. Eventually, according to the machine's program and the current values in the registers, the white state queen will arrive at the start of the next state and the process will repeat. Meanwhile the black king will be held vulnerable to queen attacks in the portion of the board representing the halt state. In this way White will promptly achieve victory if the relevant Minsky machine with input ever halts, corresponding to the state queen reaching the black king.

\begin{figure}[!ht]
    \centering
    \includegraphics{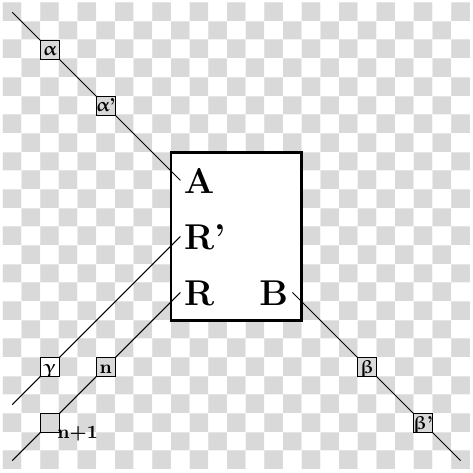}
    \caption{Sketch of a single register diagonal \emph{R} holding a register queen. Increment operation: $R \rightarrow B \rightarrow R' \rightarrow A \rightarrow R$. Decrement operation: $R \rightarrow A \rightarrow R' \rightarrow B \rightarrow R$.}
    \label{fig:Outside}
\end{figure}

The value of a given register is encoded as the position of a black register queen along a predefined \emph{register diagonal} on the chessboard. Figure~\ref{fig:Outside} is a sketch of the most basic functionalities of a single register. The box in the middle of the chessboard is not to scale; it is just a placeholder for the part of the machine which will eventually contain the state information. For now, it is just important that diagonal \emph{A} points out of the black box toward the top left, diagonal \emph{B} toward the bottom right, while diagonals \emph{R} and \emph{R'} point toward the bottom left. When the register value is not being modified, the black register queen will be somewhere outside the black box on the \emph{register diagonal R} during play, where her distance from the black box encodes a natural number.

We now indicate how incrementing a register value will work. In Figure~\ref{fig:Outside}, suppose that a black register queen starts out on square $n$ of the diagonal $R$. Suppose now that on her journey through the machine the white state queen makes a threat on diagonal $B$ which can only be countered by this register queen. The black queen is then forced to move to square $\beta$, the single immediately available square along diagonal $B$. White next makes a similar threat along diagonal $R'$ forcing the black queen to square $\gamma$. Next White makes a threat along diagonal $A$ which forces the black queen to square $\alpha$. Finally, White makes a threat along diagonal $R$ which forces the black queen to square $n+1$. This concludes the increment operation. Note that this sequence forced the black queen to increase her distance from the black box along $R$ by a fixed constant, namely the horizontal distance $d$ between the $R$ and $R'$ diagonals. Every $d$ squares that a register queen is moved along her diagonal should be interpreted as a change to the corresponding register by one. In the current picture, $d$ is $3$, but by spacing $R$ and $R'$ further apart it is possible to choose any other value of $d$. In practice, the exact value of $d$ will be dictated by the number of black register diagonals we require and the interior mechanism of the machine.

The decrement operation is implemented similarly to the increment operation in the case that the register does not read $0$. Suppose that the black register queen starts out on square $n+1$. Then a series of threats by White along diagonals $A, R', B, R$ in order will force the black queen to move to squares $\alpha, \gamma, \beta, n$ in order, ultimately reducing her register value by one.

We have established a design for a register supporting increment and decrement operations. A Minsky machine also needs to be able to make a conditional jump if a register value reads $0$, and must be able to handle several registers. Furthermore, a Minsky machine with input needs to allow both White and Black to occasionally write arbitrary values to some register. We now show how to add these other functionalities to our design.

\begin{figure}[!ht]
    \centering
    \includegraphics[width=\linewidth]{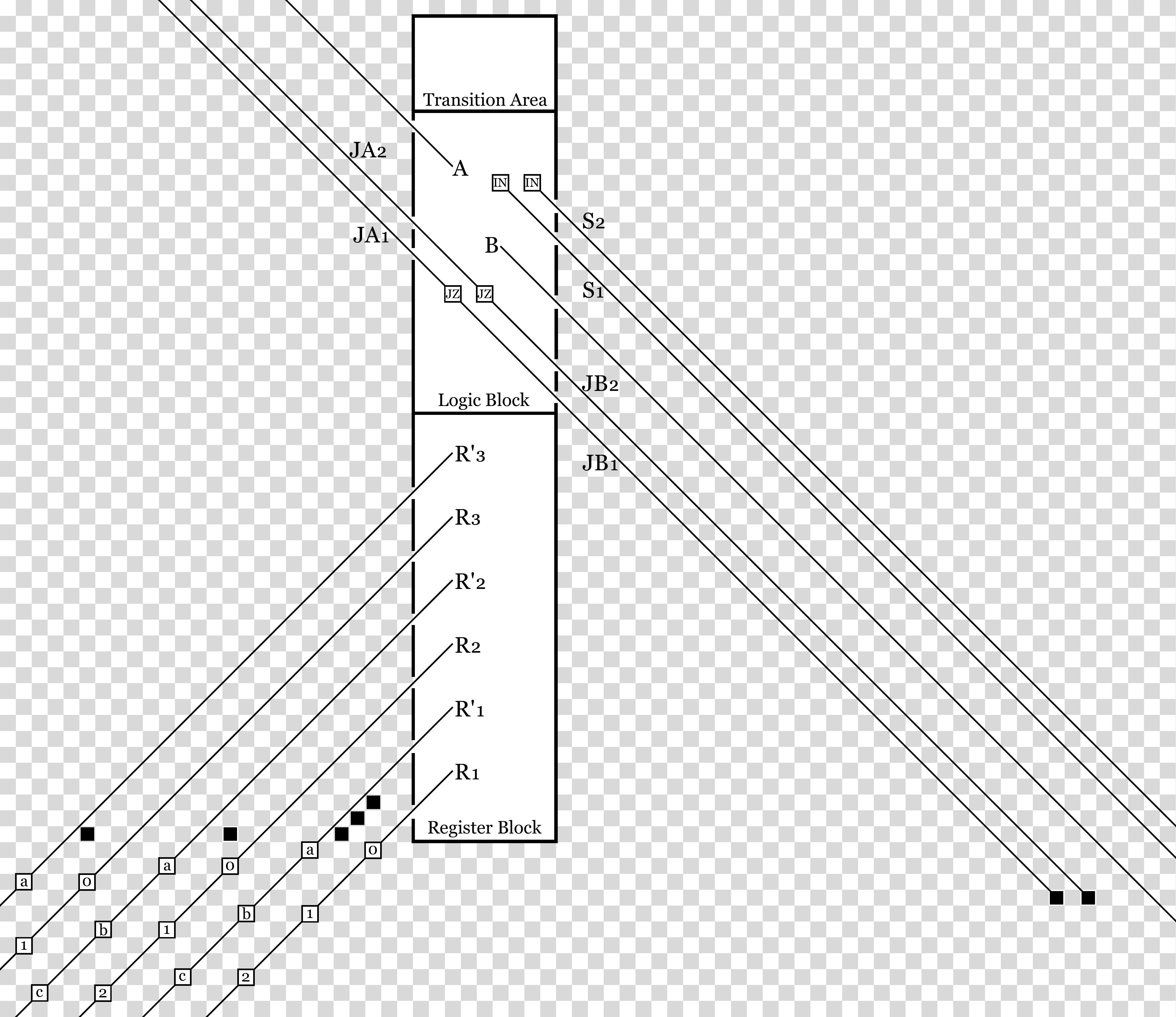}
    \caption{Sketch of a three-register Minsky machine with input on the chessboard.}
    \label{fig:OutsideDetail}
\end{figure}

Figure~\ref{fig:OutsideDetail} depicts a three-register Minsky machine with input in which the positions of the black register queens on diagonals $R_1$, $R_2$, and $R_3$ encode the values of registers $r_1$, $r_2$, and $r_3$, respectively. Naturally, this sketch is also not to scale.

The machine contains the white state queen and all state data, and is subdivided into three distinct areas, namely the \emph{transition area}, the \emph{logic block}, and the \emph{register block}. In the main line, the white state queen starts in the transition area, with her horizontal position encoding the current state of the Minsky machine, while the three black register queens start on the exterior of the machine along the $R_i$ diagonals. The white state queen will be forced to move up and down through the register and logic blocks, occasionally threatening critical squares on the diagonals passing through these blocks and thus manipulating the black register queens in the manner dictated by the type of the current state. We will see that the logic block contains specialized constructions which force the white queen along a different path if the relevant register reads $0$, as well as constructions enabling the players to write to registers. The threats in the register block are arranged to keep the other register queens busy, so that Black can only defend the threats in the logic block with the register queen required by the program. At the end of a given state's operation, the white state queen will again enter the transition area, a location utterly impenetrable to the black register queens. Here she will be forced to travel to the start of the next state, and the process will begin again.

\begin{figure}[!ht]
    \centering
    \includegraphics[width=\textwidth]{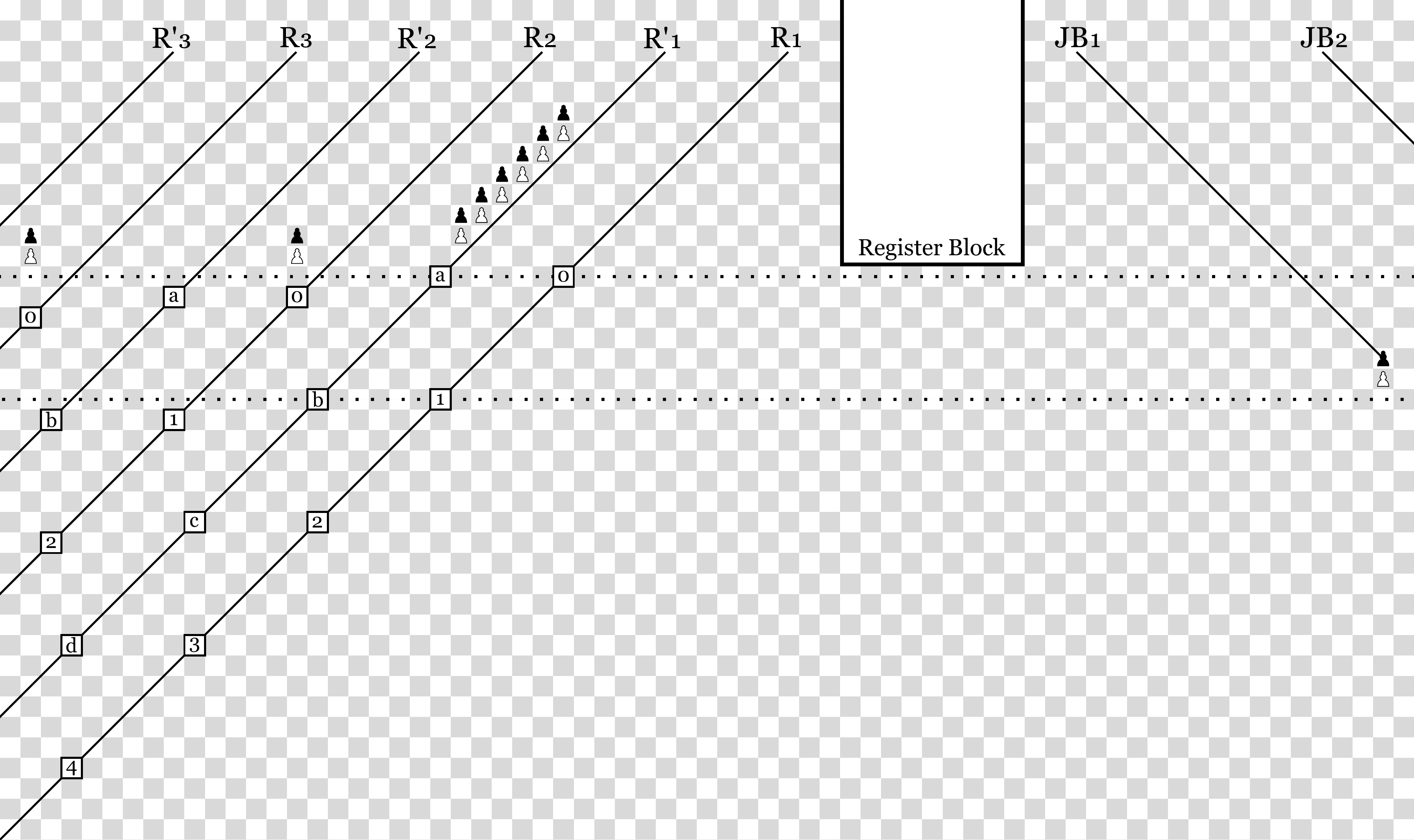}
    \caption{Explicit to-scale illustration of register diagonals and barriers on the machine's exterior for $d=6$. All $JA$ barriers are pictured. For each $JB$ diagonal to the right, there is a further $JB$ barrier obstructing it at exactly the same height as the one obstructing $JB_1$.}
    \label{fig:queen_diagonals_detail}
\end{figure}

The blacked-out squares on the exterior of the machine are \emph{barriers} which cannot be traversed --- in practice a barrier will be implemented by placing an obstruction along the corresponding direction. These will be critical for determining if a register reads $0$, and their precise implementation will be shown and further analyzed in the discussion surrounding Figure~\ref{fig:queen_diagonals_detail}.

Where drawn, the borders of the three blocks are given by impregnable solid walls of immobilized pieces. Vertically, they are only interrupted with narrow gaps that allow the pictured diagonals to pass through them unobstructed, where indicated. Horizontally, there are occasional gates between the transition area and the logic block, as well as between the logic block and the register block, which can only be traversed by the white state queen during the normal operation of the machine. All this is to ensure that Black can only defend threats along the diagonals we have left open. These walls, together with everything they enclose, are designated as the \emph{interior} of the machine, while everything on the outside is called the \emph{exterior} of the machine. The only pieces located on the exterior are the three black register queens and the pieces facilitating the barriers --- everything else is placed in the interior. The walls separating the machine's blocks from each other and the interior from the exterior are analyzed in detail in Section~\ref{sec:main_components}.

With multiple registers one needs to ensure that only the active register is manipulated at a time and that no other register queen can answer the threats by White. This is achieved via a constant barrage of threats along all the inactive register diagonals $R_i$. For example, the state $\operatorname{INC}(r_1,z)$ is implemented in the following way: White first makes simultaneous threats along the diagonals $\{B,R_2,R_3\}$, followed by simultaneous threats along the sets of diagonals $\{R_1',R_2,R_3\}$, $\{A,R_2,R_3\}$, $\{R_1,R_2,R_3\}$ in that order. This will force the queen of register $1$ to increment her value with the aforementioned procedure while the second and third register queens never get a chance to make a move, since the $R_2$ and $R_3$ diagonals have to remain guarded at all times. Finally, the white state queen will enter the transition area where she will be forced to enter state $z$ next. The INC state is analyzed in detail in Section~\ref{sec:inc_state}.

The $\operatorname{JZDEC}(r_1, z_{0}, z_{>0})$ state works in the following way: First, White sets up an impending threat in a JZ block, which lies inside the logic block of the machine, as seen in Figure~\ref{fig:OutsideDetail}. In this example, let's assume that the threat is in the leftmost JZ block. In practice, different JZ blocks will correspond to different $\operatorname{JZDEC}$ states, of which there can be an arbitrary number. Black now has a tempo to answer that threat in the JZ block in question with the register $1$ queen. It can be neutralized from either of the two indicated diagonals pointing out of the JZ block, namely either ${JA}_1$ or ${JB}_1$. Now, the function of the barriers outside the machine reveals itself: The black register queen can only guard the threat from the $JB$ diagonal if her register value is zero and she can only guard the threat from the $JA$ diagonal if her register value is nonzero. This is because the $JB$ diagonals terminate in barriers between register values $0$ and $1$, while every register queen has a barrier above square $0$ on her respective register diagonal preventing her from accessing $JA$.

Depending on how Black answers the threat in the JZ block, the white state queen will be forced down one of two paths, allowing for the machine to behave differently when a register is equal to zero. On both paths, the white queen will immediately threaten the $R_2$ and $R_3$ diagonals without giving Black an extra tempo to ensure that Black used the correct queen to answer the threat in the JZ block. On the path corresponding to the zero case the white state queen will then threaten the $\{R_1,R_2,R_3\}$ diagonals so as to force the active black queen back to $R_1$ with the register value unchanged, and then the state finishes with the white queen transitioning to the state $z_0$. In the nonzero case she will instead threaten the diagonals $\{R_1',R_2,R_3\}$, $\{B,R_2,R_3\}$, $\{R_1,R_2,R_3\}$ in that order, forcing the first register queen to decrement her value according to the procedure outlined above. Then the white state queen will transition to the state $z_{>0}$. The JZDEC state is analyzed in detail in Section~\ref{sec:jzdec}.

The state $\operatorname{BLACK}(z)$ allows Black to write an arbitrary value to the register $r_1$ in the following way: First White makes a threat in a black input block (labeled as `IN' in Figure~\ref{fig:OutsideDetail}) in such a way that the black register queen on $R_1$ is forced to move onto the corresponding $S$ diagonal to guard it and then to enter the IN block along the $S$ diagonal on the next move. Next, the black queen is threatened and forced to exit the block again by moving away an arbitrary number of squares along the $S$ diagonal. This arbitrary choice corresponds exactly to Black writing a value of his choice to the first register. Next, White will immediately threaten $R_2$ and $R_3$ without giving Black any spare tempi to defend them in order to ensure that the $R_1$ queen was moved instead of any other register queen in the preceding maneuver. Next, White threatens all register diagonals $\{R_1,R_2,R_3\}$, which Black can only guard by moving his first register queen from $S$ to $R_1$. The state concludes with a transition to state $z$. The BLACK state is analyzed in detail in Section~\ref{sec:input}.

The state $\operatorname{WHITE}(z)$ allows White to increment the register $r_1$ by any desired positive value. This is achieved by building a regular $\operatorname{INC}(r_1,z)$ state in the logic block and register block, and giving White the option to repeat the same state when reaching the transition area instead of continuing to state $z$. Thus, White will be able to repeat that state as often as he wishes before resuming, incrementing the value to arbitrary heights. In our positions White is the player aiming to win, so White eventually will halt this loop in order to avoid a draw by infinite play. The WHITE state is analyzed in detail in the discussion of the transition area in Sections~\ref{sec:transition} and \ref{sec:transition_components}.

Finally, the $\operatorname{HALT}$ state contains a prison for both players' kings, constructed in such a way that White is able to checkmate Black (or in the misère case, force checkmate of the white king) if the state queen ever reaches it. It is shown in Section~\ref{sec:transition_components}.

From now on, we will reference diagonals by the type of block that they belong to. All diagonals of the type $R,R'$ will be called \emph{register diagonals} while all diagonals of the type $A,B,JA,JB,S$ will be called \emph{logic diagonals}. Note that if a queen is on a register diagonal and wishes to move to some logic diagonal, the walls of the machine are such that there is at most one way to do this. The same holds for movement from a logic diagonal to a register diagonal.

Moving on, we now explicitly discuss the initial placement of all pieces on the exterior of the machine. This is shown in Figure~\ref{fig:queen_diagonals_detail} for the example of a machine with distance $d=6$ between adjacent register diagonals. Black register queens may be located on any numbered square along their respective register diagonal in the initial position. The interior of the machine is not to scale, but the exterior is.

We observe that we could choose the initial locations of the black register queens along their diagonals in such a way that the remainders of their $x$- and $y$-coordinates modulo $d$ are different. As these coordinates change by $d$ for every change by $1$ to the register value, this ensures that a black register queen will never be obstructed by another when moving horizontally or vertically.

The pictured barriers on the exterior facilitate the correct functionality of the JZDEC states, which need to distinguish between zero and nonzero register values. A few squares above the indicated $0$ register value of every register diagonal lies a pair of pawns blocking each other. These so-called $JA$ barriers prevent queens encoding register value $0$ from moving to a $JA$ diagonal. Further, every $JB$ diagonal is obstructed by a pair of pawns to the right such that only queens encoding register value $0$ can move onto a $JB$ diagonal. There are three $JA$ barriers in total, while the number of $JB$ barriers corresponds to the number of JZDEC states in the machine's interior.

Crucially, the $JA$ barrier for the first register queen is longer than the others, namely it consists of $d$ pawn pairs instead of just one. The reason for that is the BLACK state, which allows the first register queen to make an arbitrarily long move of Black's choice along the $S$ diagonal towards the bottom right of the machine before moving back to $R_1$. In principle, this allows Black to choose the new remainder of that queen's coordinates modulo $d$ in any adversarial way. However, we show that this cannot ever be to Black's advantage. First, if the move along $S$ was not long enough to allow the queen to move back to $R_1$ below the machine on her next move, then Black will not be able to cover a threat in time and will lose the game, as will be discussed in Section~\ref{sec:input}. Thus, Black's move to the bottom right along $S$ has to be at least long enough to reach the height of the upper horizontal dashed line in Figure~\ref{fig:queen_diagonals_detail}. This corresponds exactly to moving back to square \textbf{0} on the $R_1$ diagonal next. Now, the longer $JA$ barrier leads to the observation that also the next $d-1$ squares to the bottom left along $R_1$ are obstructed in the direction of the $JA$ diagonals to the north. The first square unobstructed in that direction is square \textbf{1}, which, however, cannot access the $JB$ diagonals. Thus, there is no square along $R_1$ which can access both $JA$ and $JB$ diagonals at once.

All in all, the only state in the machine's interior needing to distinguish between different register values is the JZDEC state, which only needs to differentiate between zero and nonzero in a register. This is encoded as the ability of the register queens to access the $JA$ and $JB$ diagonals from their positions on their register diagonals. Every square along a register diagonal in the main line has the feature that it is only unobstructed in the direction of at most one of these two diagonals --- the choice of which determines whether that square corresponds to a zero or nonzero value. Specifically, every square below the machine along diagonal $R_i$ which cannot access diagonal $JA$ corresponds to a register value of $0$. All other register values along the diagonals follow by extension, as every $d$ squares that a register queen is moved along her diagonal to the bottom left is interpreted as an increase to the corresponding register by one.

Now we discuss two classes of squares along $R_1$ that we designate as \emph{defective}, and which are potentially detrimental for Black to step on.

First, note that a BLACK state enables Black to choose the remainders of the first register queen's coordinates modulo $d$ in such a way that they match those of another queen on a different register diagonal. However, this only leads to the two black queens potentially obstructing each other when required to make a horizontal or vertical move outside the machine, or the first register queen getting obstructed by another queen's $JA$ barrier. This kind of horizontal or vertical line-up of two black queens outside the machine can never lead to an advantage for Black, as we will see in later sections, and we call squares along $R_1$ with a coordinate remainder modulo $d$ subject to this potential obstruction defective.

Second, in the presence of JZDEC states, there are some further squares along $R_1$ which can access neither the $JA$ nor the $JB$ diagonals, but which can eventually be visited by the first black register queen after changing her coordinate remainder modulo $d$. In Figure~\ref{fig:queen_diagonals_detail}, these are the two squares along $R_1$ above the lower dashed line, which are blocked both by the $JA$ and the $JB$ pawn barriers. Landing on one of these two squares during the normal execution of the machine can only disadvantage Black, because the first black register queen not being able to access either $JA$ or $JB$ leads to Black losing when a $\operatorname{JZDEC}(r_1)$ state is visited, as will be shown in Section~\ref{sec:jzdec}. For the purposes of mapping squares to register values, these two squares will also be designated as defective squares, encoding $0$, as they cannot access $JA$ diagonals. Naturally, all translations of these two defective squares along $R_1$ by multiples of $d$ are also designated as defective squares. 

Crucially, the first black register queen is initially placed on a non-defective square, with the understanding that actually landing on a defective square during the game is only to Black's disadvantage but can be entirely avoided by him.

The barriers are not robust against an onslaught of black queens, as Black can simply capture the white pawns with his register queens and then start moving the black pawns. However, we will show in the analysis of the later sections that every single move by White is threatening to win the game via a forcing sequence in the machine, and thus Black will never have enough tempi to destroy the barriers. Also, since the black barrier pawns move downwards and are to the sides of the machine, they cannot possibly influence play in the interior of the machine.

Naturally, the choice of $d=6$ in Figure~\ref{fig:queen_diagonals_detail} was an example, and the value of $d$ can be increased arbitrarily, while keeping the overall structure intact. We will have $d\geq 38$ in the real construction, for reasons explained in the discussion in Section~\ref{sec:main_components}.

To sum up, Figures~\ref{fig:Outside}, \ref{fig:OutsideDetail} and \ref{fig:queen_diagonals_detail} demonstrate a scheme to interpret the location of three black queens on the machine's exterior as values in registers, and the location of a white queen in the machine's interior as the current state of the Minsky machine. We have demonstrated how alternating threats between register and logic diagonals, together with a few specialized components, can lead to the desired register manipulation behavior in each of the five required types of states. What remains is to design the interior of the machine and prove that it works as claimed, namely that White is forced to navigate the machine and make threats in the manner described in this section, and that Black must defend against the resulting threats as described.

\subsection{Global Logic and Local Requirements}
\label{sec:global-logic}
In this section, we will give a first broad overview of the logic dictating the interior of the machine. In order to simplify the analysis of the positions, we have opted to design the machine in a modular way, such that the modules are easily analyzed locally and can easily be attached to one another. We ensure that the local analysis of any given component remains valid when it is part of a larger machine by preventing any pieces except the aforementioned white state queen and three black register queens from ever traveling between components. In particular, neither side is capable of using its queens to free some other piece unless the other side blunders.

During play, both sides will be compelled to move according to the main line within and between the various components. We will prevent Black from ever deviating by having every single move by White threaten the subsequent release of an army of queens. This is achieved by strategically placing trapped hordes of white queens throughout the machine's interior such that the liberation of any such horde will result in White being able to fight his way through the rest of the machine, in the process releasing more and more such hordes of queens. The interior of the machine is designed so that if White is ever able to start such an avalanche, the queens can easily break their way through each component without substantial resistance, reaching the halt state and victory in some bounded number of moves.

\begin{figure}[!ht]
    \centering
    \includegraphics{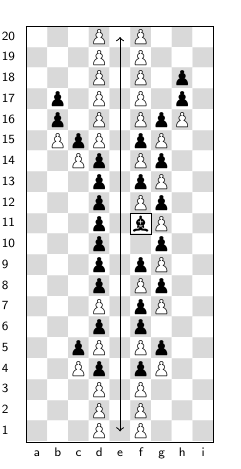}
    \caption{Bishop lock, as placed in the transition area. The marked black bishop can permanently block the vertical passage of the white queen in a single move.}
    \label{fig:early-bishop-lock}
\end{figure}

In turn, the white state queen inside the machine is best advised to keep making such threats every move and never deviate. In fact, White cannot waste any time --- if Black ever has a single move where he need not move a register queen or a piece within the component being analyzed, he can safely make a move in a so-called \emph{bishop lock} in the transition area, as shown in Figure~\ref{fig:early-bishop-lock}. Activating such a lock by moving the black bishop by one square in that component places a guarded obstacle in the vertical path of the white state queen. In the final construction these locks are placed so that Black only ever needs a single free tempo to activate a lock and permanently prevent White's queen from ever progressing inside the machine and thus force a draw. This will be discussed further in Sections~\ref{sec:transition} and \ref{sec:transition_components}. For now, we simply assume their existence as well as the inability of the black register queens to interfere with them.

\begin{figure}[!ht]
    \centering
    \includegraphics{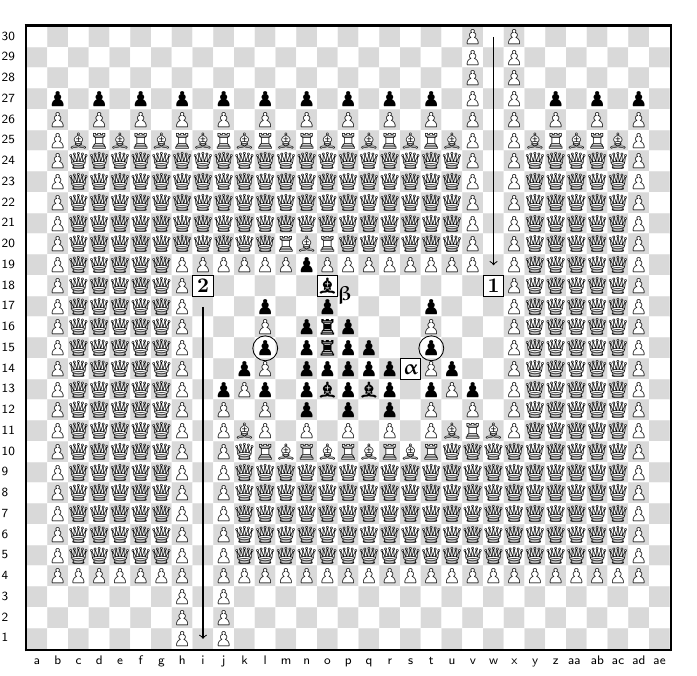}
    \caption{Top-to-bottom gate: The white queen can enter from the top and exit through the bottom, but she cannot enter from the bottom and exit through the top. Main line: 1.\ Q\textbf{1} B\textbf{\textalpha} 2.\ Q\textbf{2} B\textbf{\textbeta}.}
    \label{fig:Top-to-Bottom-Gate}
\end{figure}

We now discuss the first actual component of the machine, a \emph{one-way gate}, while introducing several motifs common to the analysis of most components. The purpose of the one-way gate is to push the white state queen along her intended path through the machine without giving either player any way to deviate. An example of a one-way gate is pictured in Figure~\ref{fig:Top-to-Bottom-Gate}.

The depicted one-way gate is called a top-to-bottom gate because in the main line of the game the white queen can only traverse it from the top to the bottom and not the other way around, as we will explain below.

Let us first analyze how the main line works locally: Under typical play, the white queen will enter from the top and land on square \textbf{1}, threatening the circled black pawn on t15. If Black ignores this threat, then White will be able to liberate the trapped white queens below after capturing the circled pawn. For instance, after Qxt15, the sequence of white moves Qu15, t15, Qxu14, Qxv13, Qu14, v13 cannot be prevented by Black but only slightly delayed with a pointless bishop sacrifice, all in all allowing White to push his rook, bishops and queens below. To prevent this sequence, after Q\textbf{1} Black must move his local bishop from square \textbf{\textbeta} to square \textbf{\textalpha}, the only immediately available square guarding the critical pawn. This frees the path for the white queen to move to square \textbf{2}, threatening the left circled black pawn on l15. If Black ignores this threat, White may capture the pawn and follow a similar sequence to release the trapped white queens below, thus forcing Black to return his bishop to square \textbf{\textbeta} to prevent this. The white queen has been cut off from the entrance, but is now able to leave through the bottom of the gate. Meanwhile, the gate has been restored to its original configuration and is ready to be reused. Observe that during this sequence neither player has gained any tempi to spare anywhere else on the board, and the sequence began and ended with White to move.

We now check that White cannot locally deviate from the described move sequence in any meaningful way. For this, one should keep in mind that any non-forcing move by White that allows Black to play somewhere else in the machine will destroy White's hopes of winning because of the bishop locks, as we will discuss in Section~\ref{sec:transition}. Furthermore, White's queen is quite confined. Locally Black's plan is to always move his bishop to square \textbf{\textalpha} when t15 is threatened and \textbf{\textbeta} when l15 is threatened, so these pawns can never be captured by White as no square threatens them simultaneously. For instance, if White plays 1.\ Qw15, Black can answer with 1...\ B\textbf{\textalpha}, and White has no forcing follow-up move. Although the black pawns on l17 and t17 are unguarded, their capture does nothing to free any of the trapped queens nor does it interrupt Black's ability to defend the crucial pawns under his local plan. Indeed, the sole reason for these pawns' presence is to restrict the movement of the black bishop. All other black pieces in the local position are guarded in such a way that if White sacrifices his queen for them he loses his single mobile queen, without freeing any useful new pieces or pawns. Taken altogether, these arguments imply that all White deviations will either get the queen captured or fail to make a threat on some move, allowing Black to force a draw.

Note that if the white queen enters the gate from below via the i-file, then she will find it to be impassable. The crucial circled black pawn on l15 is already guarded by the local black bishop and all paths to square \textbf{1} have guarded black pieces in the way. Thus, the gate is completely unidirectional for White, justifying the one-way gate moniker.

Black cannot ever free any black pieces from the gate or move a register queen safely into the interior of the gate. Recall that there are only three black register queens in the entire position, and that Black has no other pieces which are not locally trapped like the bishop in the gate. The gate is constructed explicitly with the danger of these three black register queens in mind: It is surrounded by a wall of white queens of thickness five such that the outer layer of the gate as well as all entrance squares on the i- and w-files are guarded at least five times by white queens and pawns, while the columns adjacent to the entrance squares only contain at most a black pawn each. As such, not even a sacrifice of all three register queens can penetrate an entrance square or break through the wall, and any such attempt leads to a release of the queens and Black's certain demise. Thus, Black cannot ever hope to influence the events inside the gate from the outside without losing and he can also never hope to release his handful of trapped pieces from inside the gate.

Black cannot deviate from the main line without allowing White to liberate numerous queens. His free local bishop is quite constrained and cannot even reach squares \textbf{1} or \textbf{2} or slow down the white queen while she moves through the gate. Any bishop sacrifice will only lead to the release of numerous white queens. Any move with the n19 pawn is completely detrimental for Black since this wastes a tempo (meaning in particular that Black has ignored a severe threat by White somewhere on the board), while leaving the local black bishop unguarded while on square \textbf{\textbeta}, destroying its ability to safely defend the critical pawns. Finally, as moves by Black outside of the gate cannot interfere with the interior, such moves while the white state queen is inside will simply allow White to capture a critical pawn.

In fact, all components in the register and logic blocks will be surrounded by thick walls of white queens so as to be impregnable to an attack by the black register queens and so as to permanently blockade or trap all other black pieces in the position. Further, the entire transition area is surrounded by such a wall, meaning no black register queen can even approach the delicate components within. This means we can do most of our analysis without worries about possible interference by the black register queens. To ensure that the register queens are the only issue we must deal with, we make it so Black can never free any other pieces anywhere in the position, no matter how many tempi or queens he wastes to that end.

Moving on, note that this gate is completely susceptible to two white queens from the inside. While we have shown that the black bishop guards against one white queen, the same is not true for two white queens that enter the gate. One can simply sacrifice herself for the local black bishop, and then the other can release at least a dozen queens. This is a crucial property which we will use to guarantee that all lines where White frees extra queens are indeed winning. Also, importantly, note that while Black only has three register queens, the white queen walls are five layers thick, with many queens guarding the same squares. This redundancy allows White to leave enough queens in place to keep the remaining local black pieces confined throughout the queen release and afterward, even if all three black register queens intervene.

All components are designed in such a way that they are vulnerable to multiple white queens from the inside, in the same way as the top-to-bottom gate. Also as in the top-to-bottom gate, every such component in the machine will be equipped with dozens of white queens waiting to be liberated by a pair of white queens. Thus, as soon as White ever liberates a second queen, his advantage will snowball out of control for Black, and White will be able to keep on liberating more and more queens while moving through the components at his own leisure. Since Black only controls three black queens himself with no hope of acquiring more, he is powerless to blockade White, who can simply give up a few queens to remove any register queen which has interfered. Eventually, the white queen army will reach the transition area, from where it can reach the halt state and win, as will be shown in Section~\ref{sec:transition_components}.

To sum up, every single component in the machine's interior that the white queen steps into when following the main line satisfies the following requirements, in this exact form or in some slightly adapted form, as we shall see in the chess analysis of the following sections:

\begin{definition}[Local Requirements]
\label{def:local-requirements}
A component satisfies the local requirements if it has the following properties:
\begin{enumerate}[label=(\roman*)]
    \item \emph{Unidirectionality}: The component is unidirectional for White. After traversing it according to the main line, the white state queen cannot forcibly backtrack through it. In fact, any move inside the component by White after the end of the main line either results in the white state queen's compensationless capture or can safely be ignored by Black who is able to make a move somewhere else on the chessboard --- for example, in some bishop lock.
    \item \emph{Reusability}: The component is infinitely reusable. After the main line, all pieces of the component (not including the white state queen or the black register queens) are restored to their original squares.
    \item \emph{Locality}: All black pieces belonging to the component are permanently confined to it. In particular, the component is robust against the three black register queens in the sense that Black cannot force the release of any other black pieces from it.
    \item \emph{Forcedness}: If Black deviates from the main line while the white state queen is inside the component, then White can guarantee the release of a dozen white queens in a bounded number of moves. If White first deviates from the main line while the white state queen is inside the component, then Black can either safely capture the white queen or safely close some bishop lock.
    \item \emph{Vulnerability}: If two white queens enter the component along any ray where the state queen enters or exits in the main line, then White can guarantee the release of at least a dozen local white queens within a bounded number of moves. White can do so in such a way that the component continues to satisfy requirement~(iii) throughout the release and afterward.
\end{enumerate}
\end{definition}

In particular, as analyzed above, the top-to-bottom gate presented in this section already satisfies the local requirements, so we have proven the following lemma:

\begin{lemma}
\label{lem:top-to-bottom-gate}
The top-to-bottom gate of Figure~\ref{fig:Top-to-Bottom-Gate} satisfies the local requirements of Definition~\ref{def:local-requirements} with the main line as stated in the figure caption.
\end{lemma}

\subsection{Main Local Components}
\label{sec:main_components}
We will now give a broad overview of the interior components of the machine, and in particular, those in the logic and register blocks. After that, we will dive deeper into the move sequences comprising the aforementioned INC, JZDEC, BLACK and WHITE states in the next sections. 

\begin{figure}[!ht]
    \centering
    \includegraphics{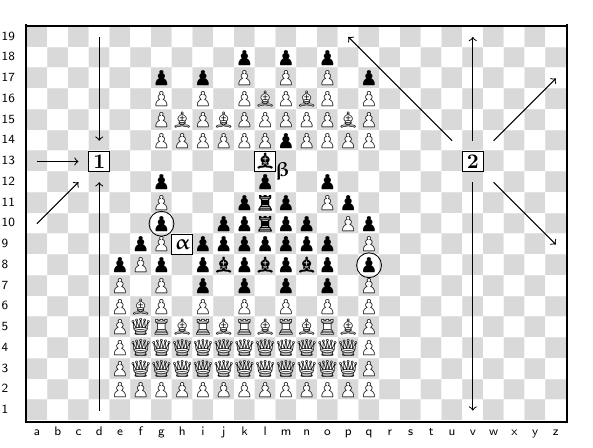}
    \caption{Universal gate blueprint. Main line: 1.\ Q\textbf{1} B\textbf{\textalpha} 2.\ Q\textbf{2} B\textbf{\textbeta}.}
    \label{fig:Universal-Gate}
\end{figure}

The previous section just showcased one very specific example of a top-to-bottom gate. A more general construction blueprint for a one-way gate is pictured in Figure~\ref{fig:Universal-Gate}, where the white queen can enter along any number of paths to square \textbf{1}, move to square \textbf{2} and exit in any of the indicated directions. Once again, the general layout is unidirectional and infinitely reusable. According to the needs of the position, the exact implementation can look any number of different ways and the component will be surrounded by white queen walls, in general. The direction of the entrance line does not need to coincide with the direction of the exit of the white queen, which means that these gates can also be used to change the direction of travel of the white queen without incurring a tempo loss for either player. In particular, these gates will also be very useful for constructing U-turns for the white queen, which will allow her to completely reverse her direction of travel without losing a tempo.

\begin{figure}[!ht]
    \centering
    \includegraphics{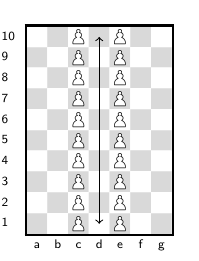}
    \caption{Pipe, traversed vertically along the d-file by the white state queen without stopping in the main line.}
    \label{fig:pipe}
\end{figure}

In the register and logic blocks, the one-way gates that force the white queen to move forward without the option of ever backtracking are connected by simple vertical travel paths through the machine, which we call \emph{pipes} (see Figure~\ref{fig:pipe}). A pipe consists of two parallel columns of white pawns forcing the white state queen to travel along the predetermined path without gaining any advantage from stopping along the way. While the white pawns in the pipes are unguarded in principle, Black does not gain any advantage from capturing them, because this does not allow him to free any of his blockaded pieces in the position. On the contrary, these white pawns serve the singular purpose of constraining the white state queen in her movement options. In effect, the white queen will mostly be traveling upwards and downwards through such pipes in the logic and register blocks of the machine, and this vertical travel will only be interrupted by unidirectional components, such as the one-way gates shown above, which ensure that backtracking is never an option.

\begin{figure}[!ht]
    \centering
    \includegraphics[scale=0.9]{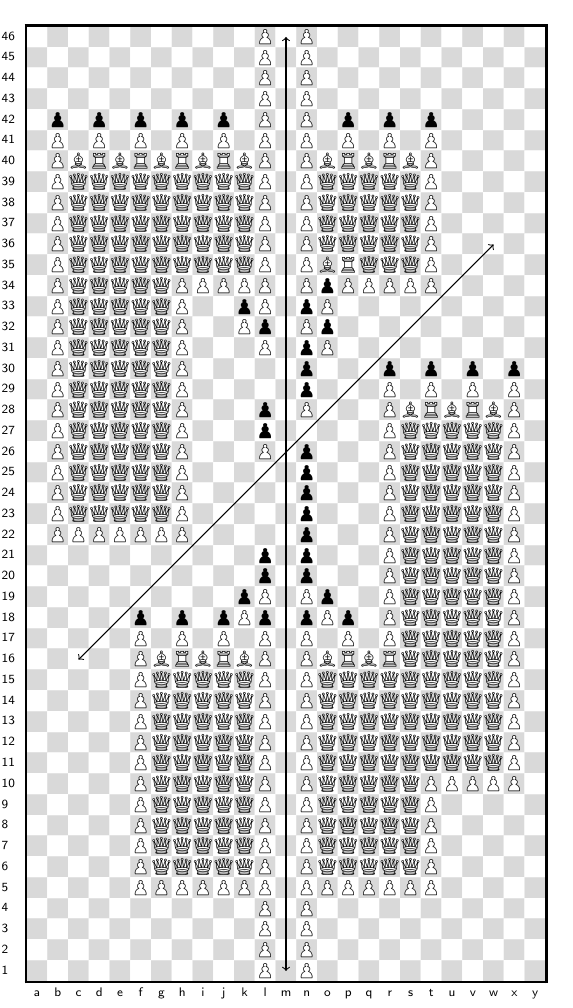}
    \caption{Safe pipe crossing, traversed vertically by the white state queen without stopping in the main line.}
    \label{fig:safe-pipe-crossing}
\end{figure}

Most of the interior of the machine consists of empty space allowing the logic and register diagonals to penetrate it and pass through all the pipes unobstructed. This is achieved with safe pipe crossings, as shown in Figure~\ref{fig:safe-pipe-crossing}. They serve the singular purpose of allowing a diagonal to cross a pipe unobstructed while still keeping the white state queen constrained and not allowing her to leave the pipe.

\begin{lemma}
\label{lem:safe-pipe-crossing}
The safe pipe crossing of Figure~\ref{fig:safe-pipe-crossing} satisfies local requirements (ii) through (iv) of Definition~\ref{def:local-requirements} with the white state queen never stopping on a square of the crossing in the main line.
\end{lemma}
\begin{proof}
    The component features large blocks of trapped white queens which fully blockade all local black pawns, with Black having no local moves available. In particular, even if Black were to capture all unguarded white pawns and sacrifice his three register queens, the volume of white queens at the bottom comfortably outnumbers all of Black's pawns in the component and can easily prevent the release of any pawns.

    Further, we ensure that the white state queen cannot deviate from the main line. If the queen stops on any square from m19 to m31, then she can be immediately captured by a black pawn. At best, this might locally release some white pawns inside the component. If Black captures white pawns with his own pawns whenever possible, he can ensure that no white pawn can be released on the m-file and, instead, all white pawns will either be captured or get stuck on White's own pieces eventually. If the white state queen stops on any other square along the m-file, then this can be safely ignored by Black. Notably, Black passes up capturing on m32 and m17. If the white queen then sacrifices herself for some black pawn, she can immediately be recaptured and, as before, this does not release any pieces for White if Black simply captures pawns whenever possible.
\end{proof}

\begin{figure}[!ht]
    \centering
    \includegraphics{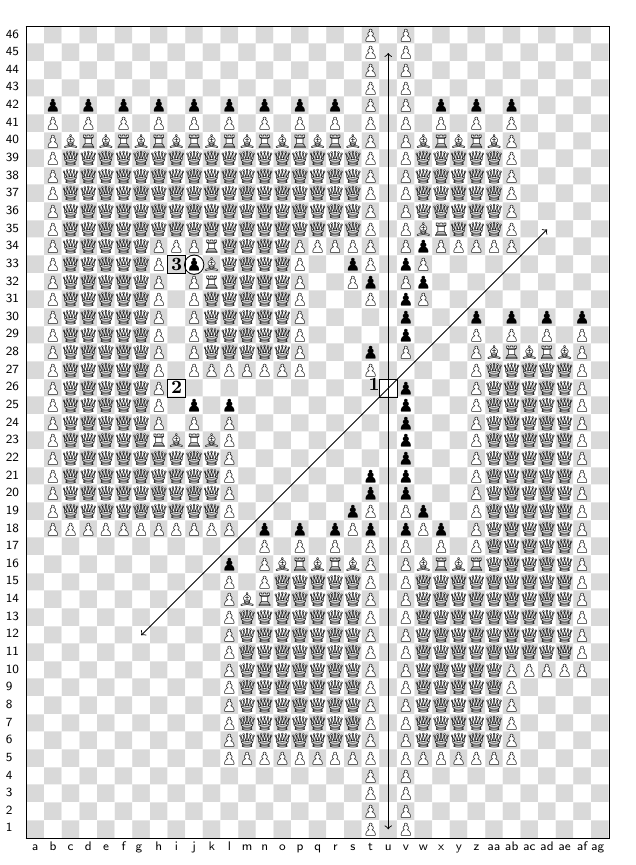}
    \caption{Critical pipe crossing, traversed vertically by the white state queen without stopping in the main line. If Black leaves the critical square \textbf{1} unguarded instead, then White can release a horde of white queens with the moves 1.\ Q\textbf{1} 2.\ Q\textbf{2} 3.\ Q\textbf{3} 4.\ Qxj33.}
    \label{fig:critical-pipe-crossing}
\end{figure}

As mentioned in Section~\ref{sec:register-mechanism}, it is critical for the functionality of the machine that White occasionally makes threats on the logic and register diagonals in order to force Black to move his register queens in a controlled way. This is achieved via so-called critical pipe crossings, as shown in Figure~\ref{fig:critical-pipe-crossing}. These do not just allow a diagonal to cross a pipe unobstructed but they contain an undefended square (marked as \textbf{1}) along the pipe. This poses a severe threat to Black requiring an immediate response with one of his register queens, because if White is allowed to safely step onto that critical square, he will be able to release a horde of white queens and win the game, as we now show.

\begin{lemma}
\label{lem:critical-pipe-crossing}
The critical pipe crossing of Figure~\ref{fig:critical-pipe-crossing} satisfies local requirements (ii) through (iv) of Definition~\ref{def:local-requirements} with the white state queen never stopping on a square of the crossing in the main line if square \textbf{1} is guarded by a black queen. However, if the white state queen can move onto square \textbf{1} of this component in its pristine state without immediately being captured, then White can force the release of at least a dozen local white queens.
\end{lemma}
\begin{proof}
    If square \textbf{1} is guarded by Black, then this component functions essentially in the same way as the safe pipe crossing, with Black capturing should White's queen stop on \textbf{1}, and indeed anywhere from u19 to u31. Likewise, Black is not able to release any pawns from this component by the same analysis as in the proof of Lemma~\ref{lem:safe-pipe-crossing}.

    However, if square \textbf{1} is unguarded and the component is pristine in the sense that no local piece has moved and no other black pieces are inside this component, then White can guarantee a release of a white queen horde. After White moves the state queen to square \textbf{1}, Black has no possibility of preventing White from moving to square \textbf{2} next, as he cannot capture the queen and has no pieces which can interfere with White's move to \textbf{2} by assumption. Now even if the white state queen were to get captured or blockaded along the i-file, White could simply recapture with a pawn from the h-file which would lead to the release of a white queen horde. Thus, the threat of moving to square \textbf{3} followed by capturing the circled pawn on j33 and releasing numerous white queens is unstoppable.
\end{proof}

This is just one of the many ways in which White will be able to win the game by releasing a horde of white queens if Black neglects to answer a threat. Threats in critical pipe crossings by White can only be answered with black register queen moves and, thus, they serve as the centerpiece of the register manipulation mechanism. A bit further down in our description of the INC state in Section~\ref{sec:inc_state} around Figure~\ref{fig:inc_state}, we will showcase the exact placement of these pipes and pipe crossings in greater detail. Finally, note that the height of the pipe crossings dictates a minimum distance $d$ between the $R$ and $R'$ diagonals that has to be at least $38$ such that two vertically adjacent pipe crossings do not overlap.

\begin{figure}[!ht]
    \centering
    \includegraphics{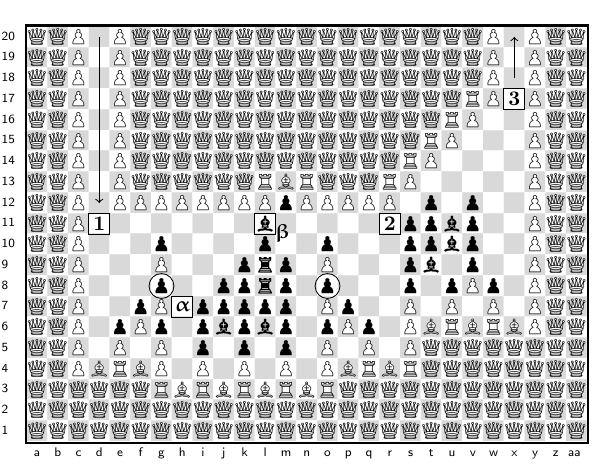}
    \caption{Tempo-losing U-turn gate. Main line: 1.\ Q\textbf{1} B\textbf{\textalpha} 2.\ Q\textbf{2} B\textbf{\textbeta} 3.\ Q\textbf{3}.}
    \label{fig:Tempo-Loss-Turn}
\end{figure}

Every now and then, White needs to give Black an extra tempo while moving through the gates such that Black can defend an upcoming threat in a critical pipe crossing from the outside by moving a register queen. Such a one-way gate providing Black with a tempo for a queen move is pictured in Figure~\ref{fig:Tempo-Loss-Turn}. It is designed with the following main line in mind. White enters the gate from the top, moving to squares \textbf{1} and \textbf{2}, forcing an immediate response by the local black bishop both times. However, when White continues by moving his queen to square \textbf{3}, there is no local threat in that gate anymore. Instead the white queen is staring up a pipe with an undefended critical pipe crossing. Now Black can use that tempo to defend the threat just in time with a register queen before the white queen moves on through the pipe and continues her path through the machine. Note that this particular tempo-losing gate is just an example that can be modified or extended in many different ways. For instance, we can also easily mirror it, turn it on its head to make a top U-turn instead of a bottom U-turn, increase the distance between the entrance and exit pipes, or we can even place multiple consecutive one-way gates in such a U-turn component. Examples of such modifications can be found in Appendix~\ref{sec:appendix-showcase} in Figures~\ref{fig:App_Tempo_Losing_Top_Turn}, \ref{fig:App_Tempo_Losing_Bottom_Turn}, \ref{fig:App_Tempo_Losing_Bottom_Turn_5_Tempi} and \ref{fig:App_Tempo_Losing_Bottom_Turn_7_Tempi}.

\begin{lemma}
\label{lem:tempo-loss-turn}
The tempo-losing U-turn of Figure~\ref{fig:Tempo-Loss-Turn} satisfies the local requirements of Definition~\ref{def:local-requirements} with the main line as stated in the figure caption, assuming that Black is forced to move his queen as a response to White's last move.
\end{lemma}

\begin{proof}
     After 2...\ B\textbf{\textbeta} all important black pieces are guarded and White has no means of egress save the x-file. Thus, no third move by White except 3.\ Q\textbf{3} can be a threat to Black, and the forcedness requirement is satisfied for this move. As this component is a simple modification of the standard one-way gate, the first two moves of the main line are forced and all other requirements are satisfied by essentially the same reasoning as for the gate from Lemma~\ref{lem:top-to-bottom-gate}.
\end{proof}

\begin{figure}[!ht]
    \centering
    \begin{subfigure}{0.6\textwidth}
        \centering
        \includegraphics{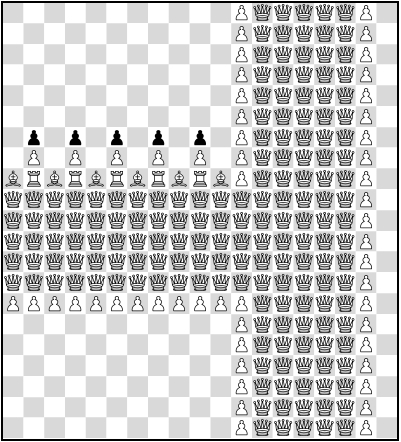}
        \subcaption{Wall}
        \label{fig:Wall}
    \end{subfigure}
    \begin{subfigure}{0.3\textwidth}
        \centering
        \includegraphics{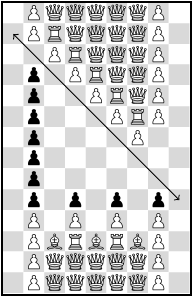}
        \subcaption{Wall hole}
        \label{fig:Wall-Hole}
    \end{subfigure}
    \caption{Wall component examples.}
    \label{fig:Wall-components}
\end{figure}

As already referenced in the discussion of Figure~\ref{fig:OutsideDetail}, the entire machine is surrounded by walls. Specifically, the transition area, logic block and register block are all surrounded by white queen walls, so that there can be no unintended interactions between them or with the outside of the machine. According to the general building paradigm of the machine, these walls have a thickness of five white queens so that Black cannot ever hope to penetrate such a solid wall with his three free register queens. One place where a horizontal and a vertical wall meet is pictured as an example in Figure~\ref{fig:Wall}. Besides the multitude of white pieces, these walls only contain unguarded black pawns whose only role is to hold back the white queen armies below them, and which are otherwise immobile and unguarded.

The walls have occasional narrow holes at locations where a logic or register diagonal needs to penetrate them, as sketched in Figure~\ref{fig:OutsideDetail}. This is because threats to the logic and register diagonals by the white state queen in the interior of the machine will be answered by black queen moves on the outside of the machine. To enable this interaction while preserving the integrity of the enclosure, the wall is therefore punctured by carefully positioned holes, one of which is illustrated in Figure~\ref{fig:Wall-Hole}.

Furthermore, it will be necessary for the white state queen to move between the three main areas of the machine that are separated by horizontal walls, namely the register block, the logic block and the transition area. These horizontal walls were indicated by horizontal lines in Figure~\ref{fig:OutsideDetail}. They can be equipped with one-way gates passing through them, which is achieved by using the one-way gate construction of Figure~\ref{fig:Top-to-Bottom-Gate} and letting a horizontal wall merge with it at the height of rows $19$ through $27$ from the left and right. Examples of such components embedded into horizontal walls (with and without White incurring a tempo loss) are shown in Figures~\ref{fig:App_Top_To_Bot_Gate_Set}, \ref{fig:App_Top_To_Bot_Tempo_Losing_Gate} and \ref{fig:App_Bot_To_Top_Wall_Gate} in Appendix~\ref{sec:appendix-showcase}. This allows the white queen to cross a horizontal wall, without letting the black register queens do the same. This is crucial for separating the pipes in the logic and register blocks from each other and for separating the delicate interior of the transition area from the outside.

Finally, a pair of mutually protecting White queens approaching from above a wide enough such wall can organize either a trade of some black register queen for themselves or the release of a dozen white queens from the underside of the wall. They simply must capture one of the blockading black pawns, and then the previously blockaded pieces within the wall can crawl up the board until a pawn on the bottom of the wall can move and release queens below. Importantly, this can be done without ever making the wall fewer than three queens thick, still too thick for the three black register queens to force their way through. This ability to cross walls from above to below is important for White's victory march if he ever manages to free a white queen horde, as will be more thoroughly analyzed in Section~\ref{sec:assembly}.

\subsection{INC State}
\label{sec:inc_state}

Having analyzed various components and methods of combining and adapting them, we will now discuss a concrete example of what an assembled state looks like on the actual chessboard. To that end, we analyze the large-scale structure of an $\operatorname{INC}(r,z)$ state, whose role is to increment the register $r$ by $1$.

\begin{figure}[!ht]
    \centering
    \includegraphics[scale=0.13]{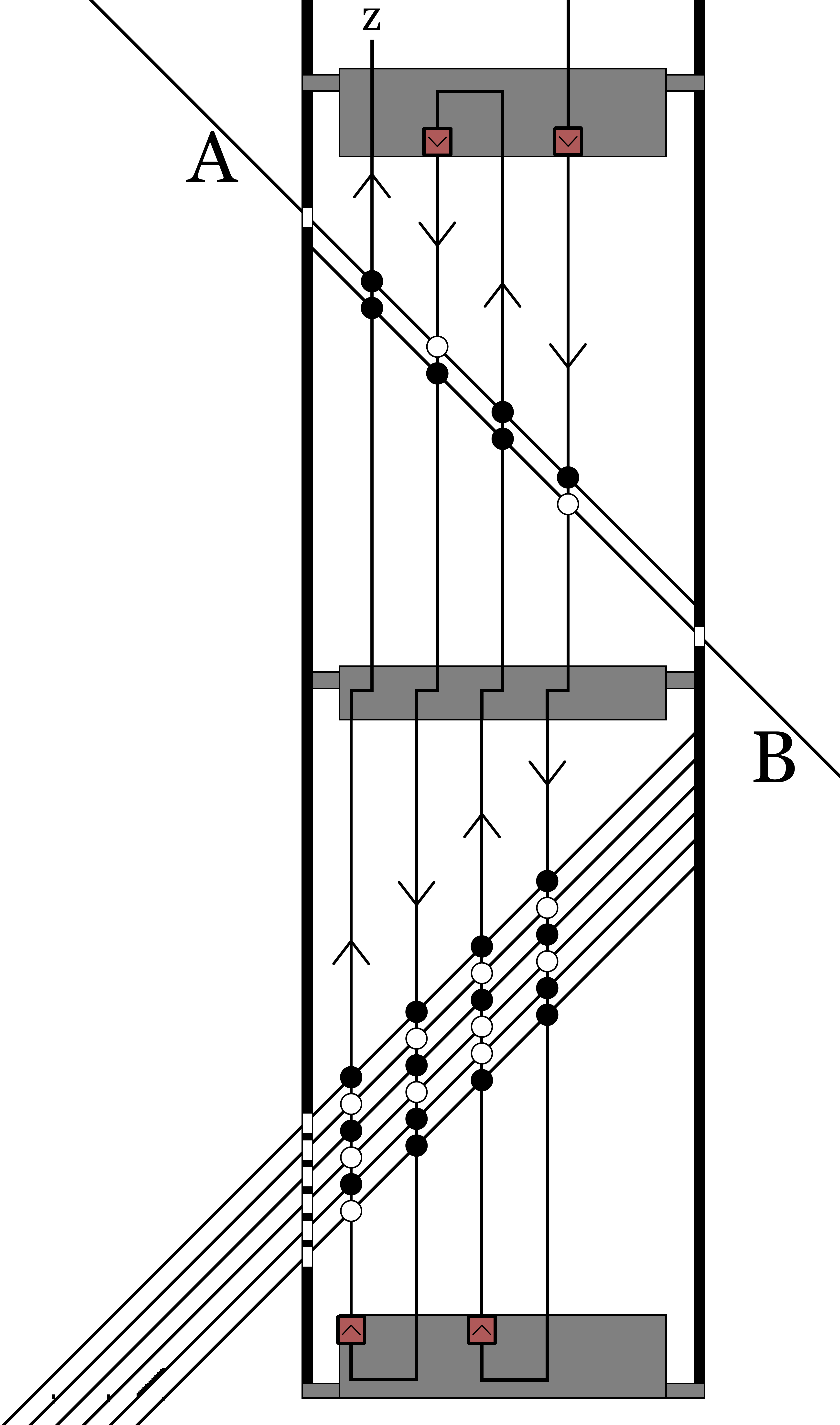}
    \caption{INC($r_1,z$) state. The black circles indicate safe pipe crossings as shown in Figure~\ref{fig:safe-pipe-crossing}, while the white circles indicate critical pipe crossings as shown in Figure~\ref{fig:critical-pipe-crossing}.}
    \label{fig:inc_state}
\end{figure}

Figure~\ref{fig:inc_state} shows the logic block and the register block for a machine containing a single $\operatorname{INC}(r_1,z)$ state. From top to bottom, the pictured diagonals passing through the machine are $A$, $B$, $R_3'$, $R_3$, $R_2'$, $R_2$, $R_1'$, $R_1$, as previously indicated in Figure~\ref{fig:OutsideDetail}. The logic and register blocks are almost completely isolated from both each other and the outside by walls. The white queen is granted passage through the wall separating the two blocks via embedded one-way gates (Figure~\ref{fig:App_Bot_To_Top_Wall_Gate}), indicated by the gray paths through the central wall in Figure~\ref{fig:inc_state}. Notably, there is no passage for a black queen to directly travel between the logic and register blocks despite the presence of these gates. There are also holes for the diagonals to pass through in the side walls of the state (Figure~\ref{fig:Wall-Hole}), indicated by white rectangles in Figure~\ref{fig:inc_state}. The absence of such a rectangle at a wall indicates that the diagonal terminates at the wall. Note that in chess machines with more than one state, the states will be horizontally arranged next to each other and the $A$, $B$ diagonals can be used for multiple states --- the reader can look ahead to Figure~\ref{fig:nice_machine_small} for a diagram with multiple states.

Moving on, the winding black line with arrows indicates the movement of the white state queen through this machine. We observe that she enters on the top right and exits on the top left, and do not yet concern ourselves with what happens in the transition area north of the figure. Whenever the path of the white queen passes through a gray block, this symbolizes the use of one or several one-way gates. Additionally, the occasional red squares with an arrow indicate tempo losses for the white queen in that particular one-way gate or U-turn, implemented with a gate of the type we showed in Figure~\ref{fig:Tempo-Loss-Turn} (as well as Figures~\ref{fig:App_Tempo_Losing_Top_Turn}, \ref{fig:App_Tempo_Losing_Bottom_Turn}, \ref{fig:App_Tempo_Losing_Bottom_Turn_5_Tempi}, \ref{fig:App_Tempo_Losing_Bottom_Turn_7_Tempi} and \ref{fig:App_Top_To_Bot_Tempo_Losing_Gate}). Since one-way gates can be used to let the white queen pass through walls and change her direction with or without losing a tempo, we are free to place them in this particular configuration, which forces the white queen along the depicted path with the needed tempo losses provided she can do nothing on the paths between gates.

Whenever the queen path passes through the machine on a white background, the white state queen is moving through a vertical pipe, of the type shown in Figure~\ref{fig:pipe}. The circles on the lines indicate an intersection with a logic or register diagonal. The black circles indicate safe pipe crossings as shown in Figure~\ref{fig:safe-pipe-crossing}, while the white circles indicate critical pipe crossings as shown in Figure~\ref{fig:critical-pipe-crossing}. Thus, the pattern of black and white circles on every vertical line encodes the distribution of threats along every pipe.

We now trace the movement of the queens during one iteration of the $\operatorname{INC}(r_1,z)$ state. The white state queen leaves the transition area and enters the figure from the top right, while all the black queens are initially stationed on their respective register diagonals $R_i$. The white queen first goes through some one-way gates, indicated by the path through the gray block, and suffers a tempo loss in the end as indicated by the red square with the arrow (Figure~\ref{fig:App_Top_To_Bot_Tempo_Losing_Gate}). She is now staring down a pipe in the logic block, threatening a critical square in the critical pipe crossing belonging to the $B$ diagonal. This forces a black queen to move from her register diagonal to the $B$ diagonal on the bottom right of the machine, for this is the only move which defends the critical square. The white queen now traverses the logic block via the pipe and goes through a one-way gate in the center of the machine in order to enter the register block. Without losing a tempo, she traverses the next pipe in the register block. This pipe contains critical pipe crossings for the diagonals $R_2$ and $R_3$. Had Black moved a queen other than the one stationed on $R_1$ to guard the $B$ diagonal, this would allow White to move to an unguarded critical pipe crossing square and free a horde of queens.

Moving on, White makes a U-turn at the bottom of the machine via a one-way gate with a tempo loss in the end. White now threatens critical pipe crossings in the $R_1'$ diagonal as well as in the $R_2$ and $R_3$ diagonals again, with the one on $R_1'$ being currently unguarded. Crucially, no black queen can safely move onto the pipe itself to obstruct the path of the white queen towards one of these critical squares, as the black queen on the $B$ diagonal has no moves into the register block, while the other black queens can only move onto unguarded critical pipe crossing squares where they will be immediately captured, allowing White to free queens in that critical pipe crossing. Thus, Black must move a register queen onto the $R_1'$ diagonal, and in order to not leave any other critical pipe crossings unguarded Black must move specifically the queen on the $B$ diagonal.

Now the white state queen will traverse the register block, a one-way gate and the logic block in a similar fashion and make another tempo-losing U-turn at the top of the logic block. As before, this forces the active black queen from $R_1'$ to the $A$ diagonal on the top left because of the new unguarded critical pipe crossing. The white state queen traverses the machine again and her path through the register block passes through critical pipe crossings with $R_2$ and $R_3$ again, ensuring that Black moved the correct queen to the logic diagonal $A$. Finally, after the last tempo-losing U-turn on the bottom, the same argument holds as before and the black register queen on diagonal $A$ is forced to return to the $R_1$ diagonal in order to cover the last unguarded critical pipe crossing. This completes the increment operation for $r_1$, as already outlined in Section~\ref{sec:register-mechanism}. Having finished the INC state, the white state queen now enters the transition area through one-way gates on the top left where she will be guided to the start of the next state, as will be shown in Section~\ref{sec:transition}.

Note that the net movement of the first black register queen has been to move further down diagonal $R_1$ by a fixed number of squares corresponding to the distance $d$ between $R_1$ and $R_1'$, while the other two register queens did not make a single move. The choice of register to increment can be modified by changing the pattern of critical pipe crossings in the register blocks. For instance, an $\operatorname{INC}(r_2,z)$ state can be constructed by changing the roles of $\{R_1,R_1'\}$ and $\{R_2,R_2'\}$ in the analysis above.

Having explained the main line of the INC state, we are now ready to prove the following lemma:
\begin{lemma}
\label{lem:inc_state}
The INC state of Figure~\ref{fig:inc_state} satisfies the local requirements of Definition~\ref{def:local-requirements} with the main line as stated above. If all black register queens stand on non-defective squares, a traversal of such an INC($r_i,z$) state from its entrance to its exit by the white state queen restores all other pieces in the chess position to their prior location, except for the $i$th black register queen, which has incremented her encoded value along $R_i$ by $1$.
\end{lemma}

\begin{proof}
In the main line, the white state queen only ever steps onto squares contained within components that satisfy the local requirements of Definition~\ref{def:local-requirements}. As such, we have already argued deviations within any such component are not possible and it only remains to show that the global logic of the assembled state is sound and that it satisfies the requirements as a whole.

White can never stop between components safely in the main line, as this will result in either the state queen's capture or at best allow Black a free move. Further, while White can in principle reverse moves through pipes, this never creates new threats and can always safely be ignored by Black, because all local one-way gates satisfy the local requirements and consecutive pipes along the white state queen's path are separated by at least one one-way gate. As such, the state as a whole is unidirectional. It remains to ensure that every threat of White's not internal to some previously discussed component truly is a threat, and must be responded to in the manner described. These threats are precisely the four threats along pipes White makes upon apparently losing a tempo.

To that end, the separation of the logic and register blocks combined with the alternating nature of threats to logic and register diagonals is crucial. Guarding moves from the outside of the machine are the only option for Black, if he wishes to prevent White from stepping onto a critical pipe crossing square. In particular, Black cannot guard a threat to a critical square from inside the machine by moving a queen onto a different critical square because in that case White can simply capture that undefended queen. Similarly, Black cannot move a register queen onto a safe pipe crossing square in the newest pipe threatened by White, because the alternating nature of the threats means White is always making threats in pipes with only unguarded safe pipe crossing squares. Finally, the geometry of the critical squares (see Figure~\ref{fig:critical-pipe-crossing}) in combination with the fact that all diagonals of the register or logic block respectively are parallel to each other completely prevents the possibility of forks between different critical squares from the inside or outside of the machine.

All other requirements for the INC state follow from the forcedness of the main line in conjunction with the fact that the entire state only consists of white pawns, pipe crossings satisfying Lemmas~\ref{lem:safe-pipe-crossing} and \ref{lem:critical-pipe-crossing}, and components satisfying the local requirements of Definition~\ref{def:local-requirements}, without any further black pieces. Thus, any attempts by Black to deviate by freeing black pieces from the interior of the INC state with his queens are fruitless. Naturally, the register manipulation logic works for any choice of active register and results in the above-mentioned manipulation of the black register queens.
\end{proof}

\subsection{JZDEC State}
\label{sec:jzdec}
Having finished the discussion of the INC state, we will now turn our attention to the JZDEC state. It requires an additional component to function, namely the so-called \emph{JZ block}, which serves as the centerpiece of the $\operatorname{JZDEC}(r_i,z_0,z_{>0})$ state and leads to two different outcomes depending on the current value of the register $r_i$. Its main function is to ensure that the machine recognizes if the register $r_i$ has value $0$, in which case it leads the white queen down a different path from a normal decrement state.

\begin{figure}[!ht]
    \centering
    \includegraphics[width=\textwidth]{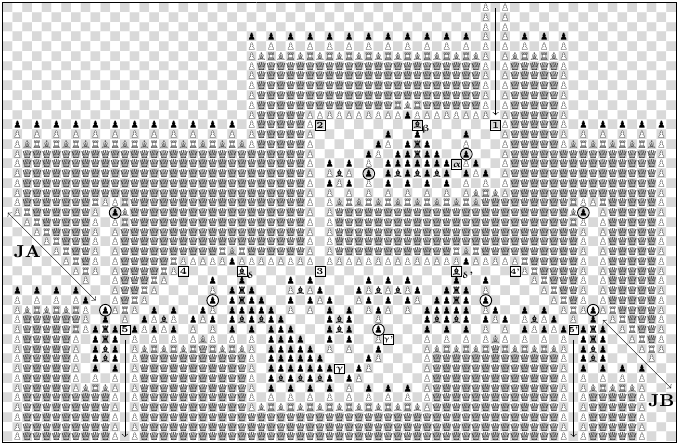}
    \caption{Main part of the JZ block. The dual gate in the middle is shown in greater detail in Figure~\ref{fig:Dual_Gate_of_JZ_Block} while the left interface with the $JA$ diagonal is shown in greater detail in Figure~\ref{fig:JA_Diagonal_Threat_In_JZ_Block}. Main line: 1.\ Q\textbf{1} B\textbf{\textalpha} 2.\ Q\textbf{2} B\textbf{\textbeta} 3.\ Q\textbf{3} leading to either 3.\ ...\ B\textbf{\textgamma} 4.\ Q\textbf{4} B\textbf{\textdelta} 5.\ Q\textbf{5} Q$R_k\rightarrow JA$ or 3.\ ...\ B\textbf{\textgamma'} 4.\ Q\textbf{4'} B\textbf{\textdelta'} 5.\ Q\textbf{5'} Q$R_k\rightarrow JB$.}
    \label{fig:JZ_Block}
\end{figure}

\begin{figure}[!ht]
    \centering
    \includegraphics[scale=0.8]{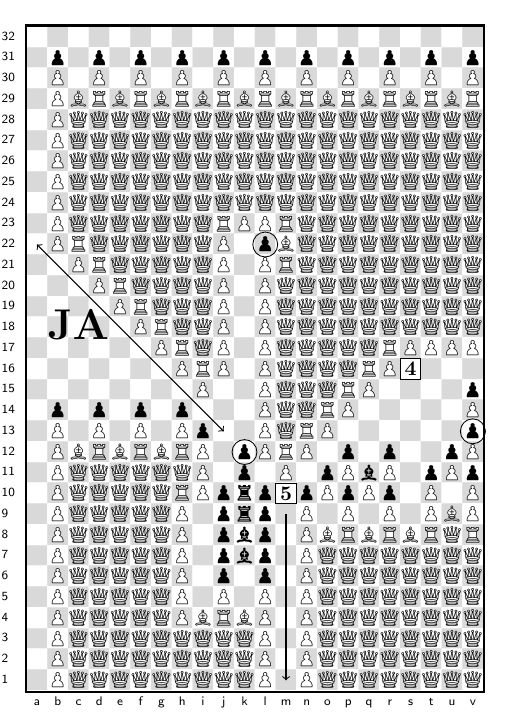}
    \caption{Interface of the JZ block with the $JA$ diagonal. When the white state queen moves to square \textbf{5} in the main line, she threatens to capture the circled pawn on k12, move to k22, and subsequently capture the circled pawn on l22, releasing a horde of white queens.}
    \label{fig:JA_Diagonal_Threat_In_JZ_Block}
\end{figure}

This JZ block is placed in the logic block of the machine such that it intercepts its corresponding $JA$ and $JB$ diagonals, which are unique for every such block. It consists of several parts in order, namely a one-way gate on top serving as the entrance for the white state queen, a dual gate with two black bishops serving as a fork in the road, interfaces with the $JA$ and $JB$ diagonals, as well as two pairs of gates at the bottom serving as the white queen's respective exits. Everything but the latter part is shown in Figure~\ref{fig:JZ_Block}, because the exits are constructed in exactly the same way as all other familiar one-way gates. For the sake of completeness, the full JZ block including the exit gates is shown in Figure~\ref{fig:App_Full_JZ_Block} in Appendix~\ref{sec:appendix-showcase}. Finally, Figures~\ref{fig:Dual_Gate_of_JZ_Block} and \ref{fig:JA_Diagonal_Threat_In_JZ_Block} simply show enlarged images of the component's main parts for convenience.

\begin{figure}[!ht]
    \centering
    \includegraphics[width=\textwidth]{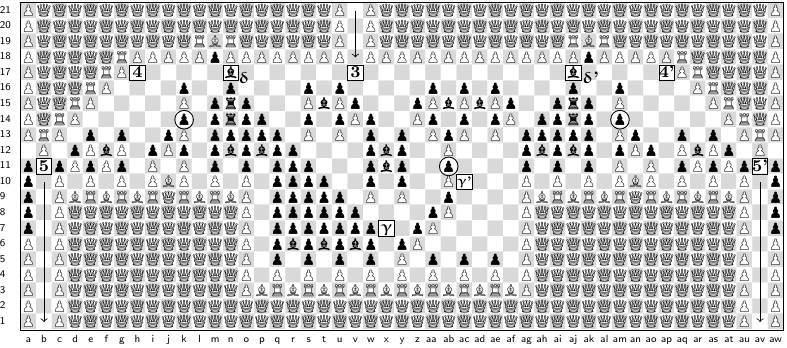}
    \caption{Dual gate component of the JZ block. When the white state queen moves to square \textbf{3} in the main line, Black must defend the critical pawn on ab11 with either B\textbf{\textgamma} or B\textbf{\textgamma'}.}
    \label{fig:Dual_Gate_of_JZ_Block}
\end{figure}

Before checking the local requirements, we explain the main line. First, the white state queen enters the component through the pipe at the top and crosses the first top-to-bottom gate with the familiar maneuver 1.\ Q\textbf{1} B\textbf{\textalpha} 2.\ Q\textbf{2} B\textbf{\textbeta}, which has already been explained in detail in Section~\ref{sec:global-logic}. Next, the white queen moves to square \textbf{3} in Figure~\ref{fig:Dual_Gate_of_JZ_Block} and threatens the circled black pawn to her bottom right. If White is able to capture it safely, his queen can then navigate along the indefensible dark squares to capture the weak pawn on ae5, releasing the queen army below. As such, Black must guard the circled pawn somehow.

This subcomponent in Figure~\ref{fig:Dual_Gate_of_JZ_Block} can be understood as a special dual gate, since Black now has exactly two ways of defending the pawn: either by moving the left-hand local bishop from square \textbf{\textdelta} to \textbf{\textgamma} or by moving the right-hand local bishop from square \textbf{\textdelta'} to square \textbf{\textgamma'}. Depending on which bishop moved, White can now either proceed to square \textbf{4} on the left or to square \textbf{4'} on the right, which forces Black to revert his previous bishop move as in a normal one-way gate. When assembling the entire JZDEC state, we will ensure that this is not a free choice by Black and that in fact he must move his left bishop if the value of register $r_i$ is nonzero and that he must move his right bishop if the value of the register $r_i$ is zero.

Assuming that Black moved the left bishop, White will now proceed by moving to square \textbf{5}, shown in Figure~\ref{fig:JA_Diagonal_Threat_In_JZ_Block}. From here, the white queen threatens the critical black pawn to her top left on k12, which is located on the $JA$ diagonal of the JZ block. If White manages to capture it while it is undefended, he can maneuver via k22 to capture the circled black pawn on l22 and liberate an army of white queens. Since every square between k12 and k22 is guarded by a white pawn holding back an army of white queens, Black must prevent even the capture of the pawn on k12. Thus, Black must use his response to 5.\ Q\textbf{5} to guard the pawn with a register queen moving to diagonal $JA$. Assuming Black defends the threat, the game continues with White moving his queen further down through a series of one-way gates and subsequently exiting the JZ block through a vertical pipe.

The other branch of the JZ block works analogously. When the white state queen moves to square \textbf{5'}, she threatens the critical black pawn to her top right, which can only be guarded by a black register queen moving onto diagonal $JB$. Afterwards, the white queen moves on through a series of gates below, exiting the JZ block through a different pipe than in the previous case. Whether Black actually has an available register queen to guard the $JA$ or $JB$ diagonals will depend on the layout of the entire JZDEC state in question and the current value of the register $r_i$, and indeed these will be the determining factors in whether Black should have moved the left or right bishop on move three.

We now show the local requirements are met.
\begin{lemma}
\label{lem:JZ-Block}
Assume no register queen is on the diagonals marked $JA$ or $JB$. The JZ block component of Figure~\ref{fig:JZ_Block} then satisfies the local requirements of Definition~\ref{def:local-requirements} with the main line as stated in the figure caption. In particular, if Black is unable to guard the respective pawn on the $JA$ or $JB$ diagonal on his fifth move, White will be able to release at least a dozen white queens.
\end{lemma}
\begin{proof}
    As the block is bookended by the standard top-to-bottom gates and the main line restores each local piece to its starting square, the unidirectionality and reusability requirements are automatic. Vulnerability is also easy, as extra white queens can always sacrifice themselves for the bishops as in the one-way gates.

    For locality, we observe that the queen walls prevent Black's register queens from breaking through the side or entering through the usual entrances and exits of the block. Further, even after White captures a critical pawn on the $JA$ or $JB$ diagonal, thus creating a new opening on the side, the entrance squares behind the newly created openings are still guarded at least five times by white pawns and queens, thus rendering the three black register queens unable to penetrate the component's interior.

    For forcedness, we have already argued that if Black deviates from the procedure described above in any way, this will allow White to capture one of the circled pawns and start freeing his queens. This includes scenarios where Black is unable to move a register queen onto an appropriate logic diagonal and so must deviate instead. To see that White has no useful deviations, observe that no queen sacrifice frees any piece from the component, and what pawns White can free locally cannot do anything but get stuck, and do not interfere with Black's part of the main line.
\end{proof}

\begin{figure}[!ht]
    \centering
    \includegraphics[scale=0.13]{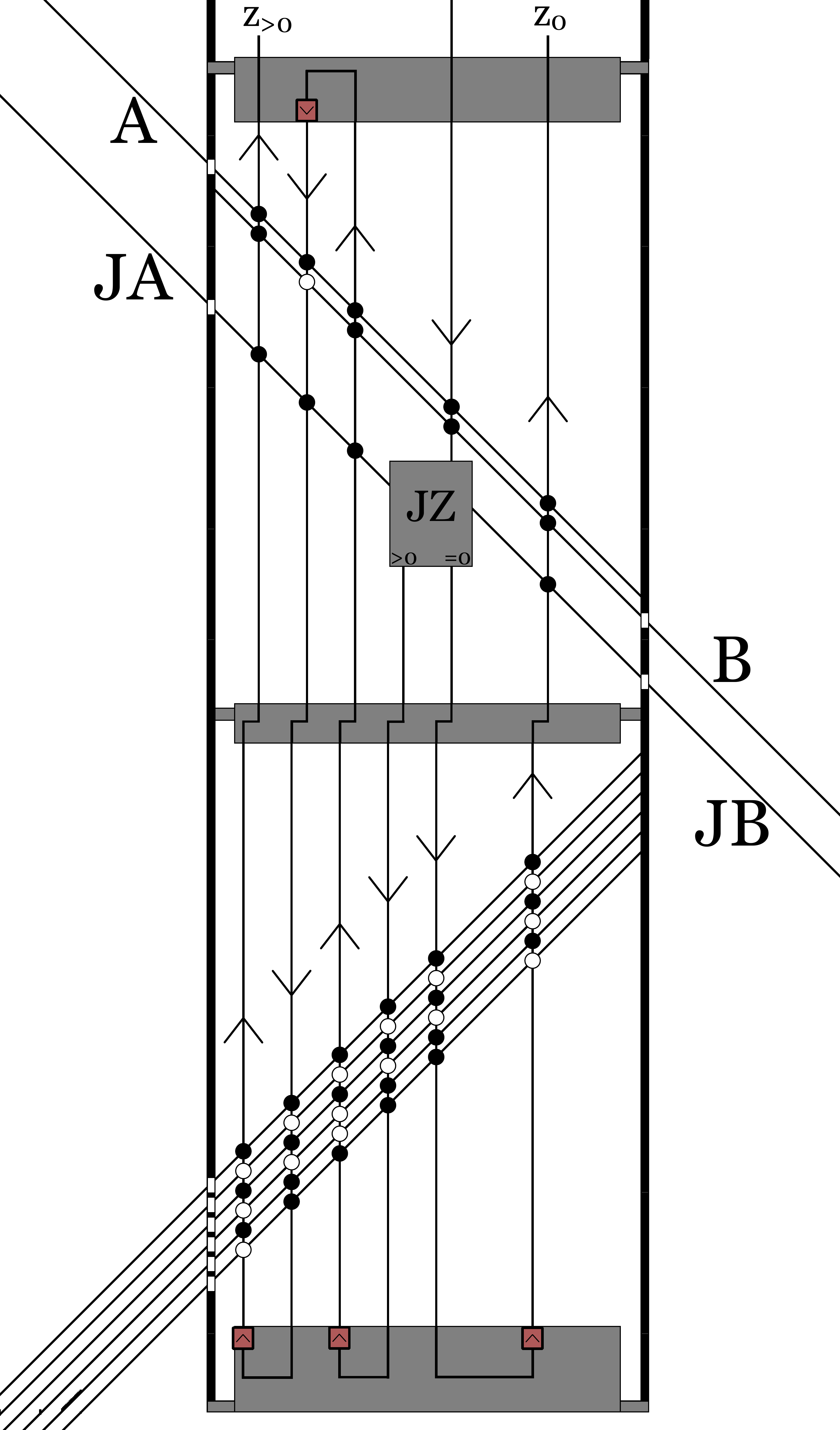}
    \caption{$\operatorname{JZDEC}(r_1,z_0,z_{>0})$ state. The component marked as `JZ' is the JZ block analyzed in this section.}
    \label{fig:dec_state}
\end{figure}

We are now ready to discuss the large-scale structure of a single $\operatorname{JZDEC}(r_1,z_0,z_{>0})$ state as depicted in Figure~\ref{fig:dec_state}. All arguments from the analysis of the INC state can be applied to this state as well. It contains an additional pair of $JA, JB$ diagonals which are unique for each JZDEC state and are pointing out of the state's unique JZ block to the top left and bottom right respectively. All other diagonals and structures are analogous to the ones discussed for Figure~\ref{fig:inc_state}, albeit they are in a slightly different configuration here and the state has a larger width and two different exits. Once again, the register diagonals passing through the machine are $R_3'$, $R_3$, $R_2'$, $R_2$, $R_1'$, $R_1$, from top to bottom. Black circles indicate safe pipe crossings as shown in Figure~\ref{fig:safe-pipe-crossing}, and white circles indicate critical pipe crossings as shown in Figure~\ref{fig:critical-pipe-crossing}.

\begin{lemma}
\label{lem:dec_state}
The JZDEC state of Figure~\ref{fig:dec_state} satisfies the local requirements of Definition~\ref{def:local-requirements}. If the $R_i$ queen currently encodes $0$ and all black register queens stand on non-defective squares, a traversal of such a $\operatorname{JZDEC}(r_i,z_0,z_{>0})$ state by the white state queen restores all other pieces in the chess position to their prior location, and causes the white queen to exit along the $z_0$ path. Otherwise, if the $R_i$ queen currently encodes at least $1$ and all black register queens stand on non-defective squares, a traversal of the state restores all pieces except for the $R_i$ queen and the state queen. The $R_i$ queen will now have the number she encodes decremented by $1$, while the state queen will exit along the $z_{>0}$ path.
\end{lemma}

Before we prove the lemma, we discuss the movement of the state and register queens during one iteration of the $\operatorname{JZDEC}(r_1,z_0,z_{>0})$ state. The white state queen first enters the state from the top (Figure~\ref{fig:App_Top_To_Bot_Gate_Set}), passes through a pair of gates without losing tempi and then travels through a pipe immediately into the JZ block. Here, Black is given a tempo to move a register queen either onto the $JA$ or onto the $JB$ diagonal, as explained above. As analyzed in Section~\ref{sec:register-mechanism} surrounding the discussion of Figure~\ref{fig:queen_diagonals_detail}, barriers at the machine's exterior are placed in such a way that the $JA$ and $A$ diagonals are blocked for queens with a register value equal to zero while the $JB$ diagonal is blocked for queens with a nonzero register value (or for queens on a defective square).

Now, if the first register reads zero, Black will be forced to move the right-hand bishop in the dual gate of the JZ block, then the corresponding register queen will be forced to move onto the $JB$ diagonal, and finally the white state queen will exit the JZ block in the bottom right. If Black had moved the left-hand bishop in the dual gate instead, then he would be unable to guard the critical pawn on the $JA$ diagonal with his first register queen, as explained in detail above. The white state queen will now traverse the rest of the logic block via a pipe, go through a central one-way gate and traverse the register block which contains suitable critical pipe crossings at $R_2$ and $R_3$ guaranteeing that Black previously moved the correct queen belonging to the first register. After a tempo-losing U-turn for White, Black will now be forced to move his first register queen back to $R_1$ because of the next set of critical pipe crossings. Then the white queen will traverse the machine again, passing through the register block, another one-way gate and the logic block. In the end, she passes through the northern wall via a pair of gates to enter the transition area on the top right, where she would be guided to the $z_0$ state.

Conversely, for a nonzero register value, Black will move his first register queen onto the $JA$ diagonal and the white queen will exit the JZ block on the bottom left. She will now traverse the machine vertically four times. Once again, similarly to the discussion of the INC state, the critical pipe crossings and tempo-losing U-turns are distributed in such a way that the first black register queen is forced to move from $JA$ to $R_1'$ to $B$ and, finally, to $R_1$, while all other register queens have to stay immobile to guard the critical squares along their diagonals. The mechanism is completely analogous to the INC state with a slightly different distribution of critical pipe crossings, encoding the correct black queen movement. In the end, the white state queen will exit the state and enter the transition area on the top left, where she can be guided to the $z_{>0}$ state.

We now conclude the proof of Lemma~\ref{lem:dec_state}.

\begin{proof}
    In the main line, the white state queen only ever steps onto squares contained within components that satisfy the local requirements of Definition~\ref{def:local-requirements}. The nature of the threats along pipes in the JZDEC state is exactly analogous to the INC state. Thus, all arguments from the proof of Lemma~\ref{lem:inc_state} can be reused.
    
    It only remains to check that the global behavior of the JZ block works as intended. This is guaranteed since the barriers shown in Figure~\ref{fig:queen_diagonals_detail} block the register diagonals appropriately. In particular, for any register value, a given black register queen only ever has exactly one move to cover exactly one of the two critical pawns in the JZ block from the outside (or no move if Black chose the remainder of the coordinates of the first register queen modulo $d$ such that the queen has landed on a defective square). There is no register position from which a queen can access both the $JA$ and $JB$ diagonals simultaneously, as analyzed in Section~\ref{sec:register-mechanism}. Removing the barriers would cost Black at least one tempo, which he cannot spare in the main line of the JZDEC state without allowing White to release a horde of white queens. Thus, the main line inside a JZ block proceeds as outlined in Lemma~\ref{lem:JZ-Block}.
\end{proof}

\subsection{Black and White Input States}
\label{sec:input}
In a Minsky machine, INC and JZDEC states are sufficient to simulate arbitrary Turing machines. However, we wish to simulate arbitrary $\Sigma^0_1$ games, so we need to construct the special player input states as introduced in Definition~\ref{def:Minsky-machine-with-input} in Section~\ref{sec:halting-minsky}.

\begin{figure}[!ht]
    \centering
    \includegraphics[width=\textwidth]{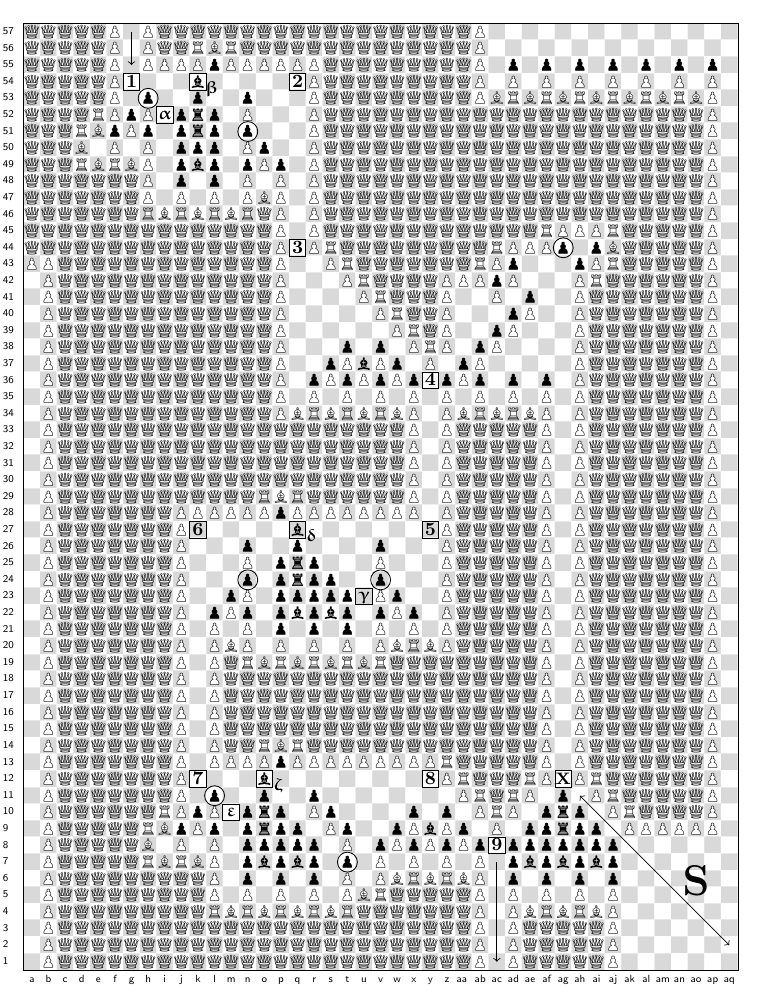}
    \caption{Black input block. Main line: 1.\ Q\textbf{1} B\textbf{\textalpha} 2.\ Q\textbf{2} B\textbf{\textbeta} 3.\ Q\textbf{3} Q$R_1\rightarrow S$ 4.\ Q\textbf{4} Q$S\rightarrow$ \textbf{X} 5.\ Q\textbf{5} B\textbf{\textgamma} 6.\ Q\textbf{6} B\textbf{\textdelta} 7.\ Q\textbf{7} B\textbf{\textepsilon} 8.\ Q\textbf{8} B\textbf{\textzeta} 9.\ Q\textbf{9} Q\textbf{X}$\rightarrow S$.}
    \label{fig:Black-input-Block}
\end{figure}

We first turn our attention to the $\operatorname{BLACK}(z)$ state, whose purpose is to allow the black queen of the first register to choose an arbitrary value for said register. For this, we will need an extra component, the black input block. It is placed in the logic block of the machine and it comes with a corresponding $S$ diagonal that stretches from the black input block towards the southeast. Each BLACK state in the machine is equipped with its own black input block and $S$ diagonal. The important parts of the component are shown in Figure~\ref{fig:Black-input-Block}. Similarly to the JZ block, standard one-way gates at the top and at the bottom of the figure are omitted. For the sake of completeness, the full black input block including the entrance and exit gates is shown in Figure~\ref{fig:App_Full_Black_Input_Block} in Appendix~\ref{sec:appendix-showcase}.

We now show the main line is forced in this component. There is a small hurdle in that Black's ninth move admits some alternate local defenses for Black, which we will delay refuting until we have assembled and explained the entire state.

We first argue forcedness while explaining the main line. The white state queen enters from the top, just having passed through a top-to-bottom gate. She passes through squares \textbf{1} and \textbf{2} without losing a tempo since the local gate bishop needs to answer White's threats. White's fastest means of progressing through the component is now via squares \textbf{3} and then \textbf{4}, after which he threatens the critical black pawn to the top right on square ag44. As the capture of this pawn would immediately allow White to capture the pawn on ai44, move to ah44 and release a horde of queens, Black must use his third and fourth moves to prevent this. As the only square guarding ag44 that Black has access to is square \textbf{X}, these moves must be to move a black register queen first onto the corresponding $S$ diagonal of this black input block, and then move her onto square \textbf{X} of this block, just in time to defend the critical pawn. In fact, these moves have to be performed with the $R_1$ queen as we will see once the full state is assembled. Note that the pawn on ag44 is like many other ostensibly mobile black pawns in the position in that pushing it triggers its immediate capture and a white queen release and, thus, Black is best advised to never push that pawn.

Continuing with normal play, the white queen can now do nothing but move further through the black input block, namely through squares \textbf{5}, \textbf{6}, \textbf{7} and \textbf{8}, forcing an immediate local bishop move as a response by Black every time. As always, due to the nature of one-way gates, this path of the white state queen is unidirectional, and any attempts at queen sacrifices for pieces in the walls lead to immediate recapture and free no pieces from the component.

The white queen finally reaches square \textbf{9}, from which she threatens to capture the black queen on square \textbf{X}, followed by capturing the pawn on ag44. Black cannot capture the white state queen as she is defended, and this would lead to the immediate release of a white queen horde. We will eventually see that the best choice for Black to prevent this is to retreat along the diagonal $S$ from which his queen entered the component. Crucially, the exact length of the retreating black queen move is entirely up to Black --- this is the mechanism which allows Black’s input choice.

With only the knowledge of Figure~\ref{fig:Black-input-Block} we also must worry about some alternative moves by Black on his ninth move. For instance, Black can sacrifice his queen by moving her from square \textbf{X} to square af11. Unlike most pointless queen sacrifices in this construction, this one cannot be locally refuted, because capturing the black queen displaces White's queen for a move without leading to the local release of a white queen horde from the black input block. However, White can simply ignore that sacrifice by Black and continue with the main line inside the component. We will see in the discussion of the global logic of the BLACK state that Black will lose the game from here, since his queen inside the black input block will not be able to cover the threats to some critical pipe crossing in time.

Alternatively, Black can prevent his queen on square \textbf{X} from being captured by moving a different register queen from her $R_i$ diagonal onto the $S$ diagonal to guard the queen. Once again, White can continue the main line unimpeded, and our later analysis of the entire state will reveal that Black is losing in the same manner. Any other ninth move by Black can also either safely be ignored by White in the same way, or it will lead to the immediate local release of a horde of white queens by either giving up ag44 or letting White capture with a pawn that is holding back queens.

Finally, if Black follows the main line and retreats his queen along the $S$ diagonal, the white state queen is left with no alternative way of forcing Black's responses but to keep moving forward through the component. She moves through the next set of one-way gates by exiting the figure towards the south, and then continues through the rest of the state after leaving the black input block.

\begin{lemma}
\label{lem:Black-Input-Block}
Assume no register queens are on the diagonal marked $S$. Then the black input component of Figure~\ref{fig:Black-input-Block} satisfies the local requirements of Definition~\ref{def:local-requirements} with the main line as in the caption of Figure~\ref{fig:Black-input-Block}, except for perhaps a deviation on Black's ninth move. On Black's ninth move, he may either move the queen on square \textbf{X} to any square along the $S$ diagonal, move a second queen onto the $S$ diagonal, or he may deviate by playing some move leaving the queen on \textbf{X} inside the component.
\end{lemma}
\begin{proof}

In the discussion above, we have already argued forcedness. The remaining local requirements are mostly routine. Unidirectionality and Vulnerability are easily verified as the gate is essentially just a series of one-way gates glued together, and the same analysis for those applies here. Reusability can be verified directly from the main line. To verify locality, we need only check that the entrance into the component along the $S$ diagonal has not allowed any new ways for Black to free pieces, as the other ways into the component are the one-way gates we have already analyzed. Observe that Black has access neither through square \textbf{9} nor through any square along the ag-file, which are all guarded at least five times each. Thus Black cannot hope to release any pieces from this component, and locality still holds. 

\end{proof}

\begin{figure}[!ht]
    \centering
    \includegraphics[scale=0.13]{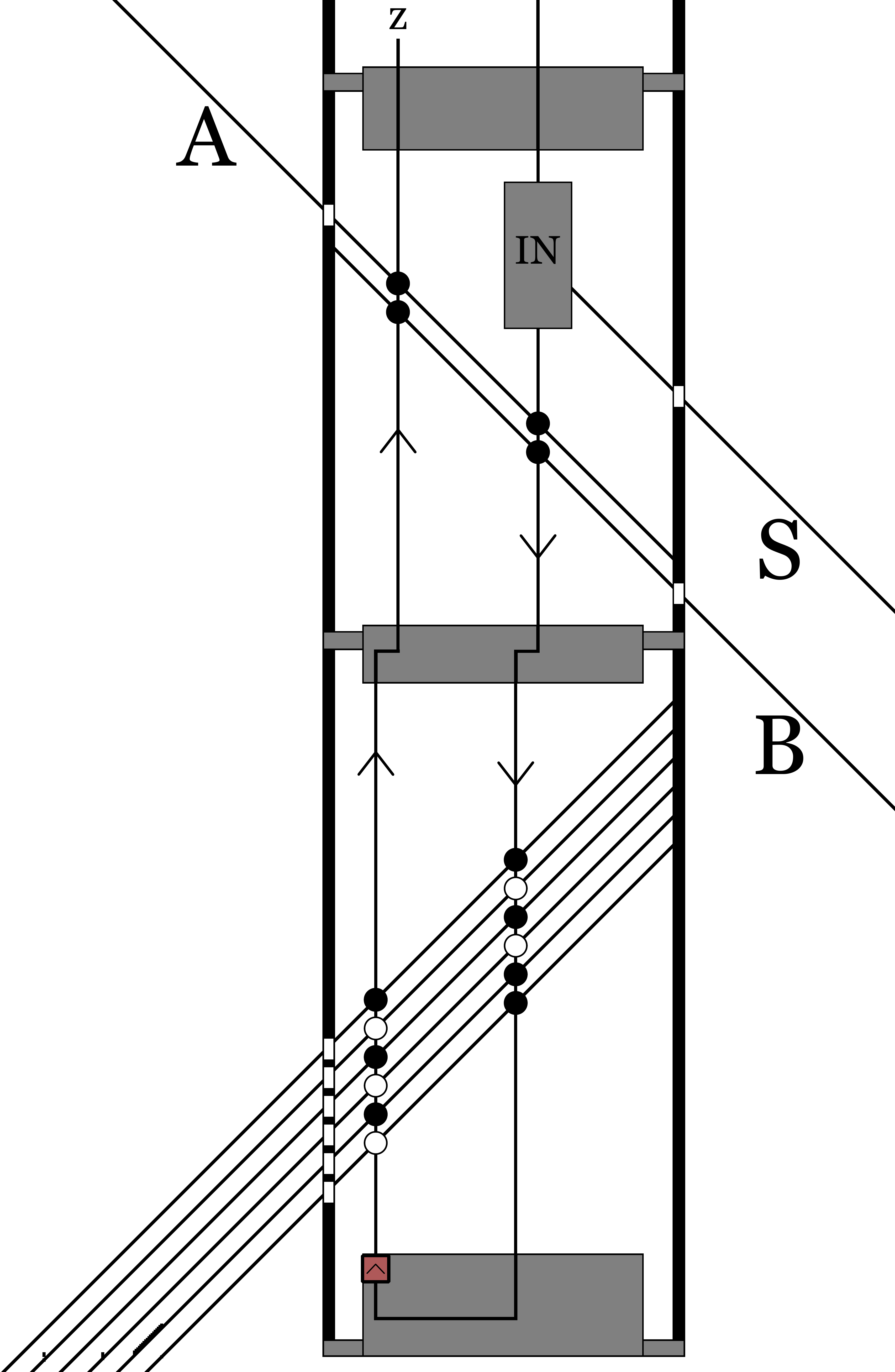}
    \caption{$\operatorname{BLACK}(z)$ state. The component marked as `IN' is the black input block analyzed in this section.}
    \label{fig:black_state}
\end{figure}

We are now ready to discuss the large-scale structure of a $\operatorname{BLACK}(z)$ state as depicted in Figure~\ref{fig:black_state}. The state is equipped with its own $S$ diagonal pointing out of the black input block to the bottom right, which is unique to the state. All other diagonals and building blocks of the position are the same as usual. Once again, the register diagonals passing through the machine are $R_3'$, $R_3$, $R_2'$, $R_2$, $R_1'$, $R_1$, from top to bottom. Black circles indicate safe pipe crossings as shown in Figure~\ref{fig:safe-pipe-crossing}, and white circles indicate critical pipe crossings as shown in Figure~\ref{fig:critical-pipe-crossing}.

We now state the functionality of the BLACK state overall.
\begin{lemma}
\label{lem:black_io_state}
The BLACK state of Figure~\ref{fig:black_state} satisfies the local requirements of Definition~\ref{def:local-requirements}. If all black register queens stand on non-defective squares, a traversal of such a state by the white state queen restores all pieces except for the white state queen and the $R_1$ register queen to their prior location. The state queen will exit along the path marked $z$, while the $R_1$ queen returns to the $R_1$ diagonal in a position encoding a natural number of Black's choice.
\end{lemma} 
Let us first analyze the main line of the BLACK state globally. After entering the logic block (Figure~\ref{fig:App_Top_To_Bot_Gate_Set}), the white queen immediately enters the black input block through a pipe, forcing some register queen onto the $S$ diagonal, and then into the block. Then, according to the main line, the black queen is expelled from the black input block and may choose any square along the $S$ diagonal to move to. The white state queen then traverses the remaining one-way gates of the black input block, travels down the pipe in the logic block and traverses the one-way gate separating the logic and register blocks. White now moves down through the pipe in the register block, where the critical pipe crossings are located at the $R_2$ and $R_3$ diagonals. Thus, if Black had moved any of these two queens off their diagonals up to now, White would be able to release a horde of white queens. This ensures that Black was forced to cover the threat to the pawn on ag44 in the black input block with his first register queen.

Moving on, White passes through a tempo-losing U-turn at the bottom and threatens critical pipe crossings in all three register diagonals. This gives Black enough time to move his first register queen back to the $R_1$ diagonal to cover all threats, if he is able to. If Black is unable to do so --- for instance, because he previously moved his first register queen in such a way that she is still inside the logic block or in some other way unable to move from the $S$ diagonal to the $R_1$ diagonal with a horizontal move south of the machine --- then White can release a horde of white queens at one of these crossings.

White now travels through the pipe in the register block, passes through a one-way gate, travels through the logic block and leaves the state through the top left towards the transition area.

As noted in the discussion of the black input block above, Black had several options to deviate locally from the main line inside the black input block. However, in all of these deviations, White can simply keep following the main line as just analyzed. This results in Black not being able to defend all critical pipe crossings in time, because the $R_2$ and $R_3$ diagonals must remain guarded while the first register queen returns from $S$ to $R_1$.

We note that this input state only works with the $R_1$ queen due to the nature of our encoding of values along register diagonals and the nature of the barriers used for the JZDEC states. An issue that must be addressed is that when moving arbitrarily far along the $S$ diagonal, Black is not forced to choose the remainder of the queen's coordinates modulo $d$ in the same way as before, where $d$ is the distance between the $R_1$ and $R_1'$ diagonals. As already noted in the discussion in Section~\ref{sec:register-mechanism}, Black needs to be careful so that the choice of square modulo $d$ does not interfere with his other register queens or the various barriers. At no point so far would it ever have been beneficial for Black if two of his register queens were horizontally or vertically obstructing each other, because this would at most lead to Black not being able to address some threat in a critical pipe crossing in time. Further, Black cannot choose this residue in such a way as to avoid or abuse the $JA$ and $JB$ barriers intended for his queen, as no reachable square along the $R_1$ diagonal can ever access both the $JA$ and $JB$ diagonals at once, as discussed below Figure~\ref{fig:queen_diagonals_detail}.

We are now ready to finish the proof of Lemma~\ref{lem:black_io_state}.
\begin{proof}
    In the main line, the white state queen only ever steps onto squares contained within components that satisfy the local requirements of Definition~\ref{def:local-requirements}. The nature of the threats along pipes in the BLACK state is exactly analogous to the INC and JZDEC states. Thus, all arguments from the proofs of Lemmas~\ref{lem:inc_state} and \ref{lem:dec_state} can be reused and the statement of the lemma follows from the analysis of the global behavior of the BLACK state above.
\end{proof}

Moving on, the $\operatorname{WHITE}(z)$ state looks exactly like an $\operatorname{INC}(r_1,z)$ state in the logic and register blocks, as already shown in Figure~\ref{fig:inc_state}. Its only difference from the corresponding INC state is some different wiring in the transition area that allows White to repeat that state as often as he wishes, thus allowing him to increment the value of $r_1$ by an arbitrary positive integer. Since White is the player who is not satisfied with a draw but needs to reach the halt state in order to checkmate Black and win, it is not in White's interest to execute the WHITE state infinitely often since infinite play is defined as a draw. The nature of the wiring of the WHITE state in the transition area will be analyzed in the next sections.

Finally, the halt state of the Minsky machine contains both kings, allows White to checkmate Black upon reaching it and can only be accessed from the transition area. It will also be discussed in the next sections.

\subsection{Structure of the Transition Area}
\label{sec:transition}
Up to now, we have shown how each state of the machine works individually and is assembled in the logic and register blocks. However, an actual machine will consist of potentially many states, which are all arranged horizontally next to each other, as will be discussed in Section~\ref{sec:assembly}. Thus, the next crucial step is wiring the components together in the transition area in order to ensure that the white state queen enters the correct next state upon finishing the previous state, which is the subject of this section.

\begin{figure}[!ht]
    \centering
    \includegraphics[width=\textwidth]{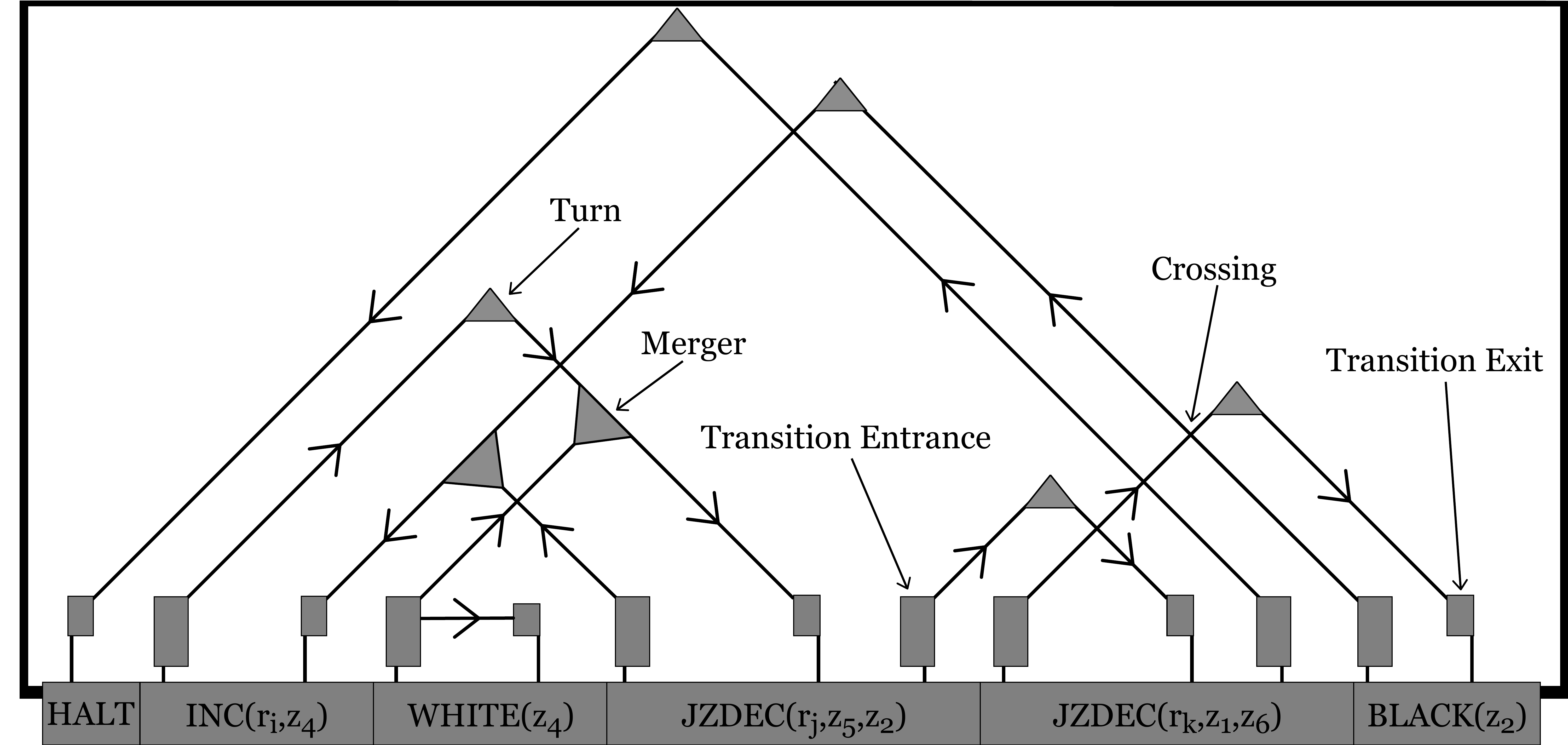}
    \caption{Transition area of a $6$-state Minsky machine with input. The states are numbered from left to right with the indices $z_1$ through $z_6$ and labeled with their types.}
    \label{fig:transition_area}
\end{figure}

The transition area is completely surrounded by a white queen wall of thickness five as sketched in Figure~\ref{fig:OutsideDetail} and outlined above. It has the sole purpose of guiding the white state queen from one state to the next target state. Because the entire transition area is surrounded by walls and can only be accessed through one-way gates on its bottom, the components inside the transition area do not need to be as robust as in the logic and register blocks. In particular, they can never be threatened by the black register queens, which makes their construction a lot simpler. Thus, from here on, whenever we say that components inside the transition area satisfy the local requirements of Definition~\ref{def:local-requirements} and in particular the Locality requirement, it is understood that they are naturally robust against the black register queens, since these can never even come near the components in the entire area.

Inside the transition area, White is forced along a path towards the start of the next state and cannot make any deviating choices. The sole exception to that principle is the white input state $\operatorname{WHITE}(z)$ where White is given the binary choice of repeating an increment state after completing it and before moving on to the next state. The large-scale structure of the transition area is shown for the example of a $6$-state machine in Figure~\ref{fig:transition_area}.

On the bottom of the figure, the top part of the various states of the machine is displayed. It consists of the white queen wall with occasional one-way gates embedded into it (such as those in Figures~\ref{fig:App_Top_To_Bot_Gate_Set} and \ref{fig:App_Top_To_Bot_Tempo_Losing_Gate}), allowing the white state queen to enter and leave the transition area before and after completing a state. Above that are the so-called \emph{transition entrances} (denoted by large rectangles), through which the queen enters the transition area, and \emph{transition exits} (denoted by small rectangles), through which the white queen leaves the area and continues with the next state. The entrances and exits are connected by the indicated diagonal paths, along which the white queen is forced to travel. After moving through a transition entrance, the queen travels up a diagonal path until it terminates in a \emph{turn} or \emph{merger} (both pictured by triangles). These turns and mergers act as $90^{\circ}$ turns and force the white state queen to continue her travel downwards towards a transition exit. INC states and BLACK states each have a transition entrance and an exit on top, while JZDEC states have two transition entrances and a single exit. A WHITE state is similar to an INC state except for an additional horizontal path connecting its transition entrance with its exit, allowing for a repetition of the state. Finally, the HALT state has no transition entrance since it is the final state of the machine. We will analyze all these components below, including the crossings between the diagonal paths.

\begin{figure}[!ht]
    \centering
    \includegraphics{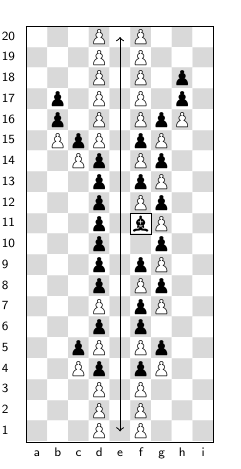}
    \caption{Bishop lock, traversed vertically by the white state queen without stopping in the main line. Such a lock is placed below every transition entrance and transition exit. The marked black bishop can permanently block the pipe for the white state queen in a single move.}
    \label{fig:Bishop-lock}
\end{figure}

The \emph{bishop locks}, as shown in Figure~\ref{fig:Bishop-lock} and already referenced in Section~\ref{sec:global-logic}, are a crucial part of the transition area. They are embedded into the usual pipes consisting of white pawns, which connect the gates in the bottom wall of the transition area with the transition entrances and exits above. When the white state queen moves from the end of a state to a transition entrance or from a transition exit to the start of the next state, she travels vertically along the e-file of Figure~\ref{fig:Bishop-lock} between the components. Thus, the white state queen always passes through such a bishop lock when entering or leaving the transition area.

In its pictured state, the bishop lock is open. However, if Black moves his trapped bishop in the lock just a single time, then the lock becomes permanently closed for White, and the white state queen cannot pass through the pipe anymore, since it is blocked. Thus, if Black ever gains just a single tempo where he does not need to answer an immediate threat somewhere else in the machine, he can close such a bishop lock.

In fact, there is always a unique bishop lock next in line in the white queen's path, which Black threatens to close. While the white queen is moving through a state in the logic and register blocks, Black threatens to close the bishop lock below the upcoming transition entrance of that state. Similarly, while the queen is moving through the transition area, Black threatens to close the bishop lock below the transition exit of the next state. All in all, the bishop lock mechanism provides a very strong and immediate threat to permanently lock White in the current state if he ever makes a non-forcing move.

Conversely, such a bishop lock can easily be disarmed by at most three white queens in the pipe and is thus vulnerable to a multitude of white queens --- similarly to all other components and one-way gates. Finally, the bishop lock is vulnerable to a single white queen from the side. A white queen approaching from outside the pipe from the left, for instance, can capture the black pawns on the sixth rank and keep moving further right.

\begin{lemma}
\label{lem:bishop-lock}
The bishop lock of Figure~\ref{fig:Bishop-lock} satisfies local requirements (ii) and (iii) of Definition~\ref{def:local-requirements} with the white state queen never stopping on a square of the bishop lock in the main line. If White first deviates from the main line by stepping into the bishop lock, then Black can either safely capture the white queen or safely close this or some other bishop lock. If the bishop lock is already closed in the sense of the black bishop having moved onto the e-file, then a white queen in the pipe above or below cannot cross the bishop lock or liberate any white pawns from it. However, if White has at least three queens in the pipe, then White can guarantee that at least one of these queens can escape the bishop lock to the a6 or i6 squares without allowing any black pieces to escape from the component. Finally, if White starts with a queen on a6 or i6, then he can freely move that queen between these two squares without allowing any black pieces to escape from the component.
\end{lemma}
\begin{proof}
    Reusability follows immediately from the main line, while locality follows from the aforementioned fact that all components in the transition area are isolated from the black register queens.

    As for deviations by White, if the white state queen stops on any square from e5 to e14, she can be safely captured by a black pawn without releasing any white piece. A stop on any square below e5 poses no local threat and can be met with Be12, that is, by Black closing the bishop lock directly above the white queen. A stop above e14 can be locally ignored by Black and met with the closure of some other bishop lock.

    If the bishop lock is already closed, it is straightforward to see that it cannot be safely crossed by White and that any attempt at a single queen sacrifice will not lead to the release of any white pawns. However, if White is in possession of three or more queens in the pipe, he can either sacrifice them for the bishop in the case of a closed lock, or send them to square e6 in the case of an open lock. In either case, White will be able to capture an undefended black pawn to the side of his choice after at most two recaptures, and escape to a6 or i6. Finally, note that capturing the undefended black pawns on the sixth rank of the component does not allow Black to free any pieces from the component, allowing White to freely move between a6 and i6 at his leisure.
\end{proof}

\begin{figure}[!ht]
    \centering
    \begin{subfigure}{0.49\textwidth}
        \centering
        \includegraphics{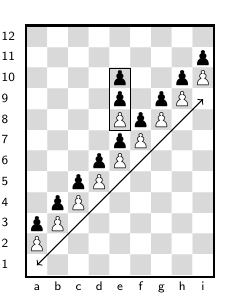}
        \subcaption{Diagonal path}
        \label{fig:Diagonal}
    \end{subfigure}
    \begin{subfigure}{0.49\textwidth}
        \centering
        \includegraphics{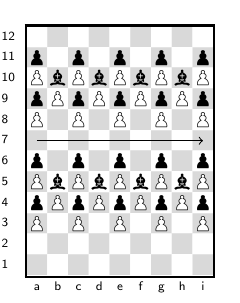}
        \subcaption{Horizontal corridor in WHITE state}
        \label{fig:Horizontal-White-Input-Connector}
    \end{subfigure}
    \caption{Paths of the white state queen through the transition area.}
    \label{fig:paths_transition}
\end{figure}

The components inside the transition area are connected with each other through diagonal and horizontal paths. The diagonal paths are shown in Figure~\ref{fig:Diagonal}. The white queen is forced to move along the indicated diagonal without stopping lest she be captured. The marked pawns on the e-file above the diagonal are only placed there for illustrative purposes. Such pawns can play the role of pawn catchers in the sense that they prevent the release of a white pawn in the case of a white queen sacrifice. If the white queen stops at square c3, for example, Black can capture her and White will not be able to free a pawn, because after 1.\ Qc3 bxc3 2.\ b4 cxb4 3.\ c5 dxc5 4.\ d6 exd6 5.\ e7 fxe7 6.\ f8 exf8 7.\ e9, White's pawn advances are stopped. Such pawn catchers will be a recurring motif of all components in the transition area in order to ensure that no white queen sacrifice can ever lead to the release of even a single white pawn inside the transition area or the destabilization of some component by a series of rogue white pawns advancing up such a pawn chain. Thus, all components along diagonals will feature these or similar pawn catcher mechanisms at the diagonals above and below them.

Further, horizontal paths are used in WHITE states, and they are shown in Figure~\ref{fig:Horizontal-White-Input-Connector}. In the main line, the white queen traverses such a horizontal corridor from left to right i.e., from the transition entrance of a WHITE state to its transition exit. They consist of pawns and deadlocked black bishops which discourage any sacrifice of the white queen for a pawn.

\subsection{Components of the Transition Area}
\label{sec:transition_components}
\begin{figure}[!ht]
    \centering
    \includegraphics[scale=0.96]{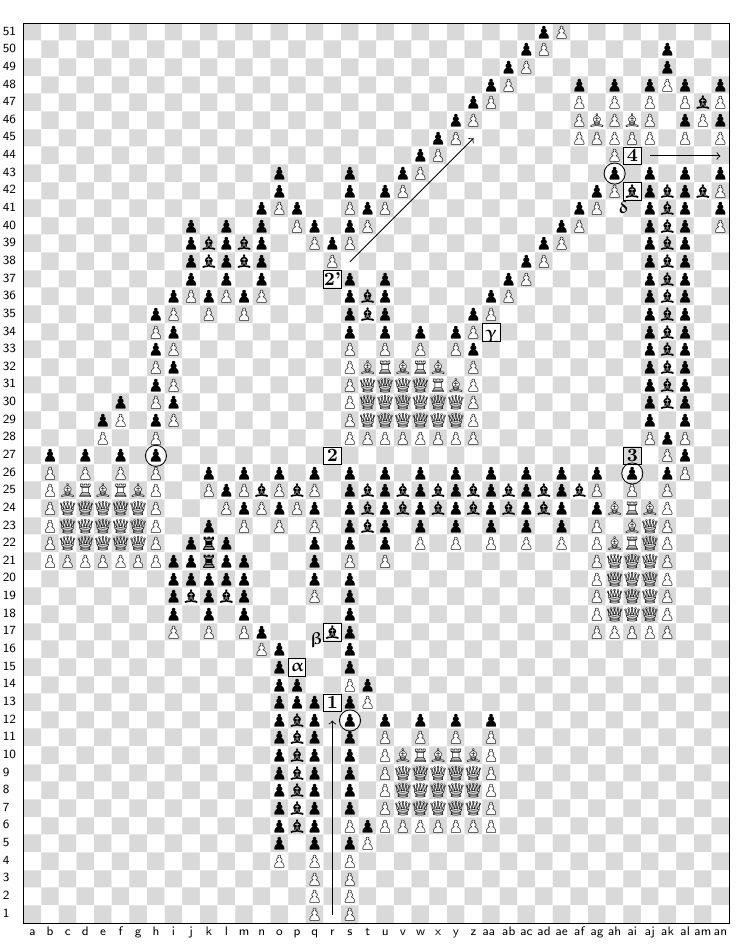}
    \caption{Transition entrance component with horizontal white input corridor on the right. Main line: 1.\ Q\textbf{1} B\textbf{\textalpha} leading to either 2.\ Q\textbf{2'} B\textbf{\textbeta} or 2.\ Q\textbf{2} B\textbf{\textbeta} 3.\ Q\textbf{3} B\textbf{\textgamma} 4.\ Q\textbf{4} B\textbf{\textdelta}.}
    \label{fig:Transition-Entrance}
\end{figure}

We start the analysis of the transition area components with the transition entrance, which is the first component that the white state queen enters after finishing a state, passing through the wall separating the transition area from the logic block via a one-way gate, and then moving north through a pipe with a bishop lock. It is pictured in Figure~\ref{fig:Transition-Entrance}. The component welcomes the white queen into the transition area and guides her either towards a north-pointing diagonal path or along an east-pointing horizontal path in the case of a WHITE state. The diagonal path in this particular figure points in the top right direction. If the next state lies on the left of the current transition entrance, this diagonal path on the top is mirrored and points in the top left direction instead. The horizontal path to the right can simply be blocked off and omitted in the case of a non-WHITE state. For the sake of completeness, such example variations of this component with and without the horizontal white input corridor to the right are shown in Figures~\ref{fig:App_Transition_Entrance_L_White_Input}, \ref{fig:App_Transition_Entrance_L} and \ref{fig:App_Transition_Entrance_R} in Appendix~\ref{sec:appendix-showcase}.

The entire component only contains two semi-mobile black bishops on squares \textbf{\textbeta} and \textbf{\textdelta}, which once again fulfill one-way gate functions. These bishops are completely trapped and cannot leave their small respective areas of influence without getting captured by a white pawn.

Typical play in the component will proceed as follows. The white state queen enters through the pipe from below and is forced to stop at the only safe square which forces a response from Black, namely square \textbf{1}. From here, she threatens the circled black pawn to her bottom right. If the threat is left unanswered, White will soon after release the trapped white queens on the bottom right with the maneuver Qxs12 Qxu12, which Black cannot counter in any way with his still-trapped local bishop. Thus, Black is forced to move his local bishop from square \textbf{\textbeta} to \textbf{\textalpha} in order to guard the pawn, which in turn threatens the white queen. White is now advised to move his queen immediately lest he lose her, and he can choose whether to move her to square \textbf{2'} or \textbf{2}. In both cases, this threatens the circled black pawn to the left, and Black has to guard it by moving his local bishop back to square \textbf{\textbeta}. Otherwise, White can capture it and soon after release a horde of white queens.

If White just moved his queen to square \textbf{2'}, he will be able to subsequently move her along the indicated diagonal to the top right and transition towards the next state.

The square \textbf{2} and the entire right-hand gate are only accessible in case this component belongs to a white input state, in which case this construction allows White to move towards the transition exit of the same state again, which lies to the right of this component. To that end, White moves from square \textbf{2} to square \textbf{3}, which threatens the critical pawn below, prompting Black to respond by moving his bishop to square \textbf{\textgamma}. Now White can proceed by moving his queen to square \textbf{4}, forcing the black bishop to return to square \textbf{\textdelta} in order to guard the circled critical pawn, thus blocking the gate behind the queen. If Black had deviated, then White could have liberated a number of white queens again after capturing the circled pawns. Finally, after having traversed this one-way gate the white queen can leave the component through the horizontal corridor on the right.

It is important to note that the white state queen is forced to commit to either square \textbf{2} or \textbf{2'} immediately on the second move. For one, the queen is threatened on square \textbf{1} after 1...\ B\textbf{\textalpha}, so she is forced to move. Further, if the queen wastes time by moving to any square inside the transition entrance other than \textbf{2} or \textbf{2'}, then Black can move his bishop back to \textbf{\textbeta} either way in order to preemptively guard the critical pawn --- and then, depending on White's next move, he can close the bishop lock of either the current or the next state's transition exit. Crucially, there is no unoccupied square inside the transition entrance that simultaneously lies both on the north-facing diagonal and on the horizontal entrance rank to the right-hand gate, so there is always a unique upcoming transition lock that can be closed in time by Black. The same holds when White first moves to square \textbf{2} and then to \textbf{2'}, for instance. Thus, White does not have time to change his mind and is forced to make the binary choice of whether to repeat the current WHITE state or not after 1.\ Q\textbf{1} B\textbf{\textalpha}. This observation will be used later in the proof of Lemma~\ref{lem:transition-area}.

We now show the local requirements for the transition entrance are met.
\begin{lemma}
\label{lem:transition-entrance}
The transition entrance of Figure~\ref{fig:Transition-Entrance} satisfies the local requirements of Definition~\ref{def:local-requirements} with the main line as stated in the figure caption.
\end{lemma}
\begin{proof}
    The locality property follows from a careful analysis of the movement options of the local pieces, where we can neglect the influence of the black register queens as they are permanently locked out of the transition area. The mobile black bishops are completely trapped, while White is also unable to sacrifice his queen in order to free any piece from the interior of the component. Here, we keep in mind that pawn catchers along diagonals as shown in Figure~\ref{fig:Diagonal} render sacrifices of the white state queen for a single white pawn fruitless. Finally, while the black pawn on square k26 is undefended, its capture is meaningless, since the white pawn on k25 is stopped no later than k34.

    All other properties are automatic and follow from the analysis above and the nature of the one-way gates used.
\end{proof}

\begin{figure}[!ht]
    \centering
    \includegraphics[width=\textwidth]{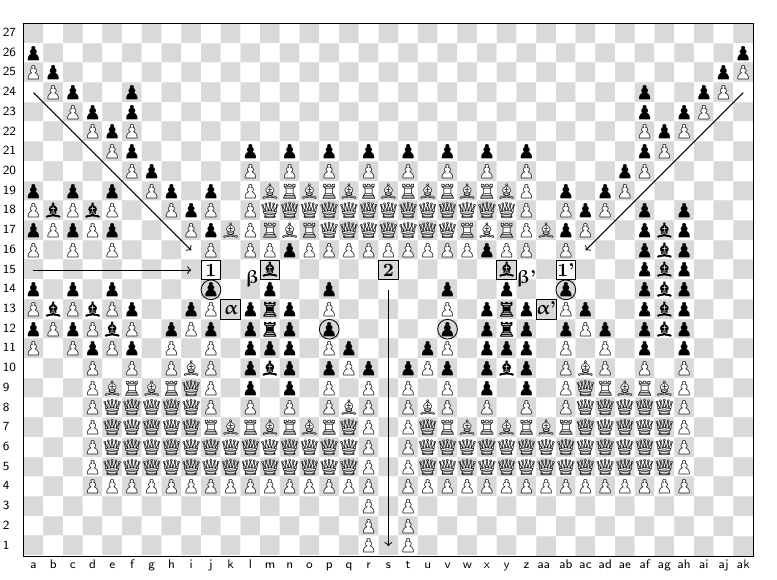}
    \caption{Transition exit component with horizontal white input corridor on the left. Main lines: 1.\ Q\textbf{1} B\textbf{\textalpha} 2.\ Q\textbf{2} B\textbf{\textbeta} and 1.\ Q\textbf{1'} B\textbf{\textalpha'} 2.\ Q\textbf{2} B\textbf{\textbeta'}. Note that a white state queen approaching from the horizontal white input corridor to the left may also move to squares i15 or k15 on her first move, instead, without affecting the rest of the line.}
    \label{fig:Transition-Exit}
\end{figure}

After being guided through the diagonals or horizontal white input corridors of the transition area, the white queen will leave the transition area and enter the next state through the transition exit component shown in Figure~\ref{fig:Transition-Exit}. It consists of two one-way gates and a bishop lock. Its role is to connect all top-to-bottom diagonal paths and the potential horizontal path from the left, and to funnel them into the start of the corresponding state below it through a pipe with a bishop lock. The pictured version includes a horizontal white input corridor to the left. For non-WHITE states, it is omitted, as shown in Figure~\ref{fig:App_Transition_Exit} in Appendix~\ref{sec:appendix-showcase}.

The main line plays out as follows. The white state queen moves into that component either from the left or top left onto square \textbf{1} or from the top right onto square \textbf{1'}. In either case, this forces a local bishop move in order to guard the respective circled black pawn on j14 or ab14. After that, the white queen moves to square \textbf{2} in either case, which forces Black to revert his previous bishop move. Now White may exit the component through the pipe below, passing by the bishop lock on the bottom.

White cannot deviate in this component in any way. In particular, he cannot meaningfully backtrack in any direction from squares \textbf{1} and \textbf{1'} because of the unidirectional nature of all transition entrances and diagonal turns and mergers, as will be shown later in this section. All other local requirements are also satisfied:
\begin{lemma}
\label{lem:transition-exit}
The transition exit of Figure~\ref{fig:Transition-Exit} satisfies the local requirements of Definition~\ref{def:local-requirements} with the main line as stated in the figure caption.
\end{lemma}
\begin{proof}
    The locality property once again follows from the observation that the locally trapped black and white pieces have no meaningful movement options, while the black register queens are locked out of the transition area. All other properties are automatic and follow from the nature of the one-way gates and the analysis above.
\end{proof}

\begin{figure}[!ht]
    \centering
    \includegraphics{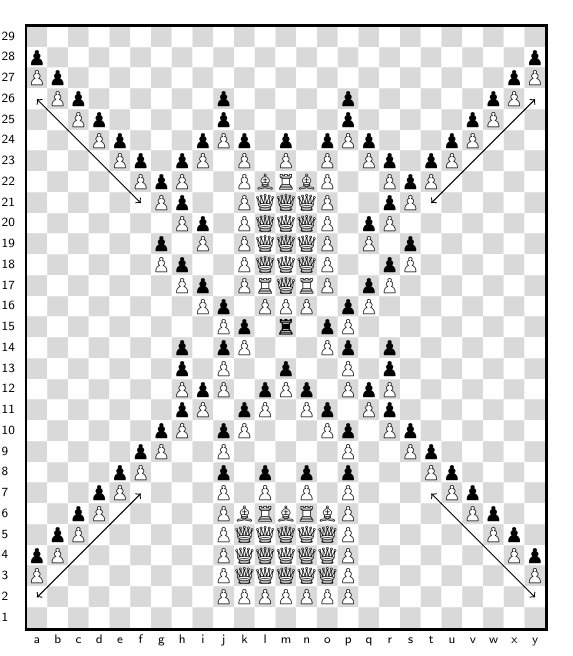}
    \caption{Crossing, traversed diagonally without stopping by the white state queen in the main line.}
    \label{fig:Crossing}
\end{figure}

\begin{figure}[!ht]
    \centering
    \includegraphics{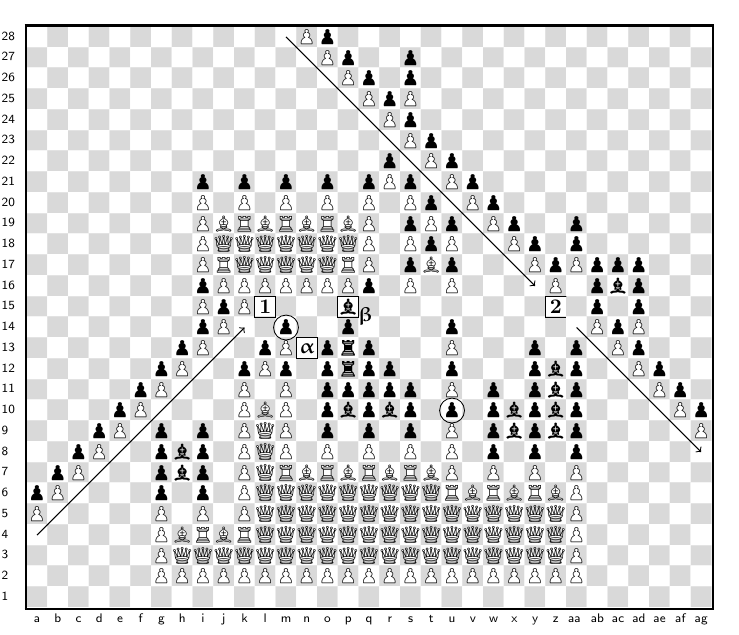}
    \caption{Diagonal merger. Main line: 1.\ Q\textbf{1} B\textbf{\textalpha} 2.\ Q\textbf{2} B\textbf{\textbeta}.}
    \label{fig:Diagonal-Merger}
\end{figure}

Finally, we discuss the diagonal paths that guide the white state queen through the transition area. These paths need to cross each other without interference, change direction, and merge where necessary, as shown in Figure~\ref{fig:transition_area}. This is facilitated with various components. A crossing between two diagonals is shown in Figure~\ref{fig:Crossing}, while a merger of two diagonals is shown in Figure~\ref{fig:Diagonal-Merger}.

Regarding the crossing in Figure~\ref{fig:Crossing}, the white state queen is intended to only ever pass through the component along the indicated diagonals without stopping at any square in the figure. All in all, this entire component ensures that the white state queen cannot change directions at a crossing of diagonal paths.

\begin{lemma}
\label{lem:crossing}
The crossing of Figure~\ref{fig:Crossing} satisfies local requirements (ii) through (v) of Definition~\ref{def:local-requirements} with the white state queen never stopping on a square of the crossing in the main line.
\end{lemma}
\begin{proof}
We first check that White cannot deviate from the main line. If the white state queen attempts to stop at a square adjacent to the black rook in order to change her direction of travel, she is simply captured by the black rook. Similarly, if she moves onto any square threatened by a black pawn, Black can capture her. Further, moving onto any square not threatened by a black piece (e.g., k12, l13 or k16) does not help White in any way, because this does not allow the queen to break out of the crossing or to move onto any other undefended square of the crossing diagonal. The crossing is sufficiently equipped with pawn catchers as analyzed in the discussion around Figure~\ref{fig:Diagonal}, so that any stop or sacrifice of the white queen along a diagonal below or inside the crossing does not lead to the release of any white pieces.

Black also has no local counterplay in the crossing. Specifically, his one unblocked piece, the rook in the middle, is quite restricted in its options. Capturing any of the white pawns on rank 16 simply leads to its immediate recapture and the release of a white queen army. Capturing any of the white pawns on k14 or o14 or moving onto l13 or n13 also leads to its immediate capture without releasing any black pieces or pawns along the way. Black cannot ever use his rook to block the crossing for a white queen, as all central squares in the path of the queen are unguarded by Black, while some are even guarded by a white pawn. All in all, if Black moves his rook in any way, he gains nothing locally and may instead even cause the release of a white queen army, either immediately or the next time the white state queen passes through the crossing. Further, all pristine crossings are completely susceptible to two white queens in the same way as all other components.
\end{proof}

Moving on, the component in Figure~\ref{fig:Diagonal-Merger} merges a diagonal pointing to the top right with a diagonal going from the top left to the bottom right. The white state queen moving along the latter diagonal simply moves through the component without stopping, whereas when the queen approaches from the bottom left diagonal, she is redirected towards the bottom right. Specifically, she will have to stop at square \textbf{1}, forcing the local black bishop to move to square \textbf{\textalpha}, and then she will move to square \textbf{2}, thus forcing the local black bishop to move back to square \textbf{\textbeta} in order to keep guarding the important critical pawns which blockade the white queens below. Having passed through a one-way gate, the white state queen can then leave the component in the bottom right direction, with any local deviation being easily refuted.

The diagonal merger can be adapted to form a simple $90^{\circ}$ turn for the white queen instead of a merger of two diagonals by blocking off the incoming long diagonal above the gate, as shown in Figure~\ref{fig:App_Diagonal_Turn_R} in Appendix~\ref{sec:appendix-showcase}. Once again, the component is impervious to sacrifices by either player and can be mirrored or adapted according to the needs of the position.

\begin{lemma}
\label{lem:diagonal-merger}
The diagonal merger of Figure~\ref{fig:Diagonal-Merger} satisfies the local requirements of Definition~\ref{def:local-requirements} with the main line as stated in the figure caption.
\end{lemma}

\begin{proof}
    The locality property once again follows from the observation that the locally trapped black and white pieces have no meaningful movement options. Note that the component is robust against a white queen sacrifice along the diagonals since it essentially has pawn catchers in both bottom directions. All other properties are automatic and follow from the nature of the one-way gates and the analysis above.
\end{proof}

\begin{figure}[!ht]
    \centering
    \includegraphics{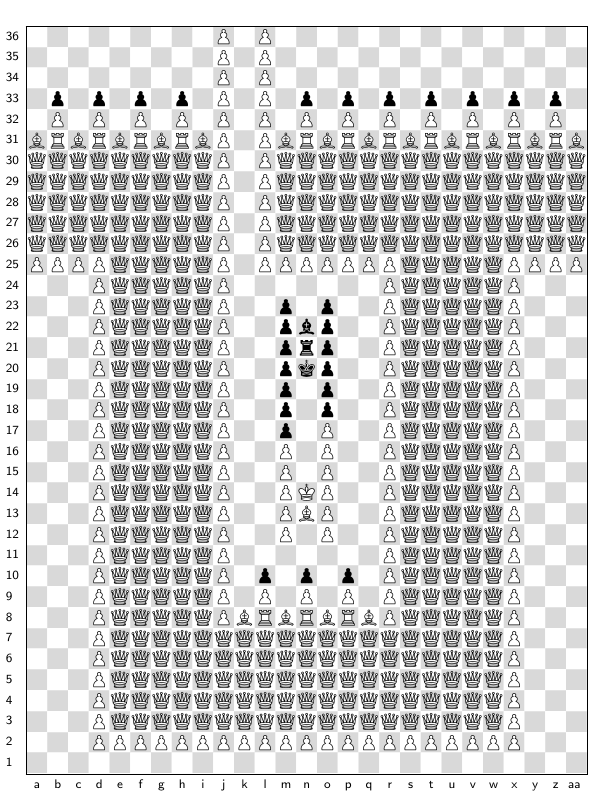}
    \caption{Halt state. The white state queen entering this component through the bishop lock of the transition exit above can end the game.}
    \label{fig:Halt-State}
\end{figure}

Finally, the ultimate goal of White in the position is reaching the halt state of the Minsky machine with his queen which is equivalent to him winning, as we show below. This is facilitated by inserting the configuration of Figure~\ref{fig:Halt-State} into the wall between the transition area and the logic block, just below the bishop lock under the transition exit of the halt state. The halt state does not have any further components or parts belonging to the logic or register blocks.

It is designed in such a way that White can force a win in a few moves when his queen reaches this position by capturing the black pawn on m17 and checkmating via Qn16\#. Conversely, Black cannot ever approach or threaten the halt state in any way, since it is safely guarded by the walls surrounding the transition area and is therefore accessible only by travel through one-way gates. Furthermore, note that both kings can move back and forth one square, which prevents any stalemate or zugzwang ideas from ever playing a role in the game.

Interestingly, the entire logic of the position can be inverted. The white queen is also free to sacrifice herself via Qxm19+ upon reaching the halt state, which forces the black king to capture her and checkmate White via ...Kxm19\#. Thus, if the entire chess position were a selfmate problem with the goal of each player being the checkmate of their own king, then the entire game in the machine would still play out in exactly the same way until the final two moves. White would still have the ultimate goal of reaching the halt state and Black would have the goal of preventing that at any cost. Thus, any results which we derive for the halting game are both valid for the standard chess checkmate problem and for the more unusual win condition of the chess selfmate problem.

All in all, in the current section we demonstrated how the components shown can be used to build any wiring out of the transition table of a Minsky machine with input. The ability to merge diagonals at will allows for enough flexibility to assemble all components as needed --- as long as they are spaced far enough apart. This will be discussed in greater detail in Section~\ref{sec:assembly}. For now, we conclude the discussion of the transition area with the following observation:

\begin{lemma}
\label{lem:transition-area}
Assuming that the components of the transition area can be arranged as described in this section and as shown for the example of Figure~\ref{fig:transition_area}, the transition area satisfies the local requirements of Definition~\ref{def:local-requirements}. The main line consists of the traversal of the transition area by the white state queen from a transition entrance to the unique transition exit of the next state and leads to the restoration of all other pieces in the chess position to their prior location. In the case of a WHITE state the white state queen has a binary choice between proceeding to the next state or returning to the transition exit of the same state by using its horizontal white input corridor. Any other deviation from the main line (which is not a queen sacrifice) by the white state queen inside the transition area can be punished by Black activating a bishop lock, which now allows Black to prevent the white state queen from ever reaching the next state. Further, any free tempo that Black gains while the white state queen is outside the transition area and deviates from the main line for the first time can be used by Black to activate the unique bishop lock corresponding to the upcoming transition entrance of the current state.
\end{lemma}
\begin{proof}
    In the main line, the white state queen only ever steps onto squares contained within components that satisfy the local requirements of Definition~\ref{def:local-requirements}. As such, no local deviations within any such component are possible. Further, White is never presented with any alternative ways of making threats or making progress with his white state queen and, as discussed, stopping his queen along a diagonal path, in a crossing or in a horizontal input corridor is not beneficial for White. This immediately implies that the main line for White within the transition area is uniquely determined and forced (up to equivalent local moves covered by the main line), with the sole exception of the above-mentioned binary choice in the transition entrance of a WHITE state.
    
    All other local requirements follow from the fact that the transition area is impenetrable to the black register queens along with the properties of the analyzed local components and the lemmas of this section. In particular, the white state queen always passes through several one-way gates on her way through the transition area, as well as immediately before and after traveling along a diagonal path or horizontal input corridor. This ensures that the transition area is also unidirectional as a whole.

    The uniqueness of White's main line along with the placement of the bishop locks of Figure~\ref{fig:Bishop-lock} below every transition entrance and exit implies that any deviation by White inside the transition area can be met with the activation of the bishop lock in the path of the main line of the white queen. The only nontrivial exception to this rule is the white state queen stopping in the vertical pipe between the transition entrance of a $\operatorname{WHITE}(z)$ state and its bishop lock below. However, in that case, Black can close the bishop lock of the transition exit of the upcoming state $z$, thus forcing a draw by not allowing White to proceed to any state beyond the current WHITE state. All in all, the closure of the appropriate bishop lock leads to the white state queen no longer being able to leave the designated transition exit of the next state and ending up trapped there after reaching it. This even works for WHITE states as discussed here and below Figure~\ref{fig:Transition-Entrance}, as White never has an opportunity of going beyond the binary choice presented to him.

    The converse also holds for deviations of White outside the transition area. The INC, BLACK and WHITE states each have a unique transition entrance with a bishop lock in the path of the white state queen while she is in the logic and register blocks of that state. That lock can be activated if White deviates from the main line such that Black gets a tempo to make a free move in the transition area. The JZDEC state has two transition entrances corresponding to the two possible state transitions after the state but, crucially, the choice of upcoming transition entrance is uniquely determined by the corresponding register value in the main line according to Lemma~\ref{lem:dec_state}. Thus, there always exists a unique game-critical upcoming bishop lock in the path of the white state queen in the main line.
\end{proof}

\subsection{Fifty-Move Rule}
\label{sec:fifty}
While the fifty-move rule may be a bit contentious in infinite chess, it is possible to straightforwardly adapt the construction at hand so that it takes the fifty-move rule into account and so that a pawn is moved exactly once every fifty moves in the main line. This is achieved through a careful enumeration of the number of tempi of each state in the main line, which can be found in the table below.

\begin{table}[th]
\centering
{\begin{tabular}{@{}lcc@{}}
\toprule
State & Number of Tempi & Extra Tempi to be Inserted \\
\midrule
INC & 32 & 12 \\
JZDEC if $>0$ & 40 & 4 \\
JZDEC if $0$ & 36 & 8 \\
BLACK & 40 & 4 \\
WHITE & 32 & 12 \\
\bottomrule
\end{tabular}}
\caption{Tempo count of each nonhalting state. The number in the second column indicates the exact number of moves that White needs in order to reach square \textbf{2} in the transition exit of the next state, when starting from square \textbf{2} in the transition exit of the state in the first column. The third column simply indicates the number of tempi still missing from that state to reach a total of $44$.}
\end{table}

The number of tempi of the INC state (see Figure~\ref{fig:inc_state}) is calculated as follows: the white state queen visits three squares for every tempo-losing U-turn (two squares for the gate and one square for the tempo loss), yielding a total of $9$ tempi (see Figure~\ref{fig:Tempo-Loss-Turn}). Entering the state on the top from the transition area is achieved via two one-way gates and a tempo loss, as shown in Figure~\ref{fig:App_Top_To_Bot_Tempo_Losing_Gate} in Appendix~\ref{sec:appendix-showcase}, yielding a total of $5$ tempi. Exiting the state is also done via a pair of one-way gates above the logic block, which adds another $4$ tempi to the count. There are four one-way gates between the logic and register blocks in total, yielding another $8$ tempi. Finally, the white queen needs $6$ tempi to cross the transition area, since she visits two squares in the transition entrance, diagonal merger/turn and transition exit respectively. Adding all those numbers together yields a total count of $32$ as shown in the table.

One can make similar counts for the other states, while adapting the tempo counts of some U-turns. The WHITE state is exactly analogous to the INC state with identical tempo counts in the state blocks and transition area, no matter if the white state queen repeats the state or not. The BLACK state turns out to be a total of $40$ moves long, which is calculated as follows. The entrance into the state via a pair of one-way gates costs $4$ tempi, as shown in Figure~\ref{fig:App_Top_To_Bot_Gate_Set} in Appendix~\ref{sec:appendix-showcase}. The black input block costs White $15$ tempi in total, as shown in Figure~\ref{fig:App_Full_Black_Input_Block} in Appendix~\ref{sec:appendix-showcase}, while the two one-way gates between the logic and register blocks cost $4$ tempi in total. Further, we can choose a length of $7$ tempi for the bottom tempo-losing U-turn, as shown in Figure~\ref{fig:App_Tempo_Losing_Bottom_Turn_7_Tempi} in Appendix~\ref{sec:appendix-showcase}. Finally, exiting the state through a pair of one-way gates and crossing the transition area costs another $10$ moves, which brings the total up to $40$ as stated. The numbers for the JZDEC state are calculated in a similar fashion, using the fact that the JZ block as shown in Figure~\ref{fig:App_Full_JZ_Block} in Appendix~\ref{sec:appendix-showcase} costs $9$ moves to cross, while the long tempo-losing U-turn of the $=0$ branch is adjusted to cost $9$ tempi in total. Note that the insertion of extra one-way gates into some bottom U-turns is only done for practical reasons in order to increase the total tempo count of each state to a multiple of $4$ lower than $44$ without increasing the total piece count of the position by much.

The overall conclusion is that every single state by itself always takes a constant number of moves for the white state queen to move through under optimal play in the main line. White cannot reduce this number by any means according to the discussion of the previous sections, and the main line does not include pawn pushes or captures. Also, quite crucially, every single one of these tempo counts is smaller than $50$, so we can put some of these spare tempi to good use.

The third column of the table indicates how many tempi are still missing from each state in order to achieve a tempo count of $44$. It is straightforward to insert the required number of otherwise useless double one-way gates into the last pipe of each state in the logic or register block so as to make the tempo count of every state be uniformly equal to $44$. For example, we can add an adapted version of Figure~\ref{fig:App_Bot_To_Top_Wall_Gate} to the end of every state as often as required. From here on, we will assume that this is always the case and that every single state takes exactly $44$ moves to complete under the main line until the queen reaches the beginning of the next state again and restarts the count.

\begin{figure}[!ht]
    \centering
    \includegraphics{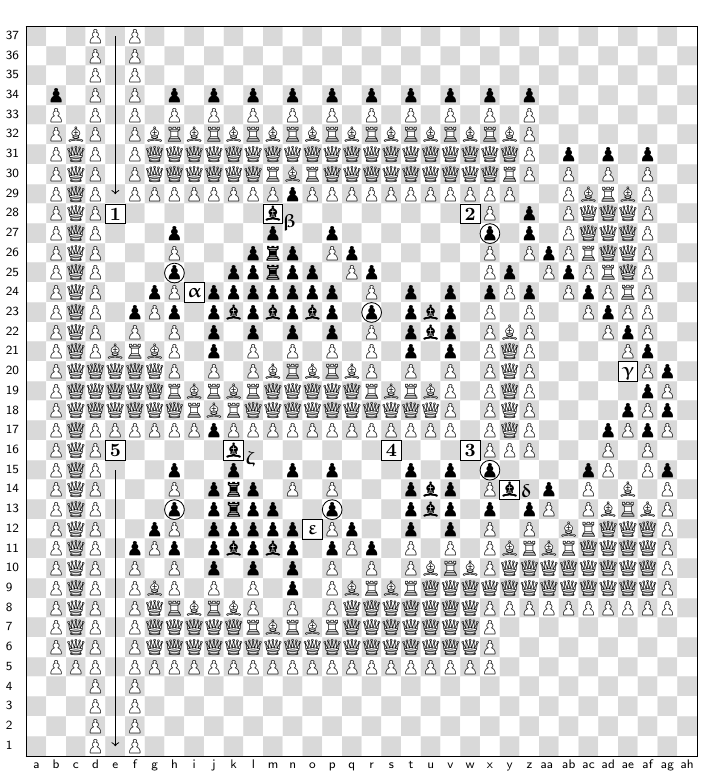}
    \caption{Fifty-move rule component. Main line: 1.\ Q\textbf{1} B\textbf{\textalpha} 2.\ pawn push B\textbf{\textgamma} 3.\ Q\textbf{2} B\textbf{\textbeta} 4.\ Q\textbf{3} B\textbf{\textdelta} 5.\ Q\textbf{4} B\textbf{\textepsilon} 6.\ Q\textbf{5} B\textbf{\textzeta}.}
    \label{fig:50-Move-Component}
\end{figure}

Now that every state (including the corresponding moves in the transition area) has an equal length measured in number of moves, we can insert a single white pawn at the very top right at the exterior of the machine. This pawn shall require being moved once every $50$ moves by White in order to prevent a draw. To achieve that, we add a new component to the transition area. We insert the so-called \emph{fifty-move rule component} below the bishop lock of every transition exit component inside the transition area such that the white state queen is forced to pass through it after leaving the transition exit but before crossing over to the logic block. This new component is shown in Figure~\ref{fig:50-Move-Component} and leverages the fact that White is the player actively playing for the win, which is achieved via reaching the halt state. Thus, he is the player who is constantly fighting for the continuation of the game and does not want $50$ moves to go by without a pawn push or capture, while Black is always more than happy to accept the draw because he has no winning chances anyway. This component will force White to move his free pawn exactly once every $50$ moves.

It works in the following way: on exactly the $49$th move according to the fifty-move rule counter White will move the queen from the top entrance onto square \textbf{1} of the component, which forces Black to move the local bishop to square \textbf{\textalpha} to defend the circled black pawn and prevent the release of a white queen horde. Without the fifty-move rule, White could now simply move his queen to square \textbf{2} which forks two critical circled black pawns (on r23 and x27), in which case Black is unable to defend them both in time, and several white queens will be released in any case. However, with the fifty-move rule enabled, Black is allowed to declare the position a draw after White's $50$th move to square \textbf{2} and a potential dummy move by Black, in which case White's ambitions of reaching the halt state successfully are crushed. Thus, White is forced to move his free white pawn on the top right of the machine instead, which gives Black the tempo he desperately needs in order to move the bishop on the right from square \textbf{\textdelta} to square \textbf{\textgamma} and guard the critical pawn. Now the game inside the component continues in a forced manner with 3.\ Q\textbf{2} B\textbf{\textbeta} 4.\ Q\textbf{3} B\textbf{\textdelta} 5.\ Q\textbf{4} B\textbf{\textepsilon} 6.\ Q\textbf{5} B\textbf{\textzeta} and the white queen leaves the component through the bottom, making $44$ moves in the next state and reaching square \textbf{1} of the next fifty-move rule component again on exactly her $49$th move. A simple way to count the tempi is to consider the fact that the queen visits $44$ squares in every state and that she visits $5$ squares in every fifty-move rule component, which brings the total number of queen moves in every cycle up to a total of $49$.

We now show the satisfaction of the local requirements for the fifty-move rule component.
\begin{lemma}
\label{lem:fifty-move-comp}
Assuming that the entrance of the white state queen into the fifty-move rule component of Figure~\ref{fig:50-Move-Component} raises the fifty-move rule counter to $49$ and that White has a mobile free pawn at the exterior of the machine, the component satisfies the local requirements of Definition~\ref{def:local-requirements} with the main line as stated in the figure caption.
\end{lemma}
\begin{proof}
    The locality property once again follows from the fact that the local black pieces are completely trapped within the component which itself is located within the transition area. Local deviations by White can be safely ignored by Black and may even lead to an immediate end of the game by draw, in fact. All other properties are automatic and follow from the local analysis above and the familiar nature of the one-way gates.
\end{proof}

The crucial free white pawn on the top right of the machine is completely safe from all the black register queens since their paths never cross it. Also, any deviation from normal gameplay by Black is catastrophic for him since almost all threats by White lead to pawn captures in one move, with the notable exception of threats along critical pipe crossings. However, recalling that White spends his last $11$ moves of every cycle with the state queen inside the transition area or in a one-way gate in the horizontal wall below it, these threats appear long before the $49$th move and lead to a pawn move or capture within at most four moves if left unguarded. Thus, Black cannot further use the fifty-move rule to his advantage at any other point in the game. Finally, if White ever succeeds in releasing the hordes of white queens in any component, it is easily possible for him to push a liberated white pawn inside a gate or capture a black pawn every few moves in order to prevent a draw. If one is not convinced of this, one can instead modify the position and add a huge number of free white pawns to the top right of the machine --- namely a number at least as large as the number of moves that White shall need to win the game after liberating an army of white queens. The details of White's victory march with his queen hordes will be discussed in the next section.

Note that while there are unguarded black pawns in most one-way gates that can potentially be captured at any time by White in order to reset the fifty-move rule counter, such a capture will lead to the permanent closure of a bishop lock and destroy White's hopes of ever reaching the next fifty-move rule component. After all, Black can simply lock the next transition entrance or exit in the path of the white state queen, as previously discussed. This justifies the placement of the fifty-move rule component directly beneath the bishop lock of the transition exit of every state. Finally, we emphasize again that the geometric arrangement of the components and the squares the white queen must visit along the main line forces White to make at least $49$ moves between successive visits to the entrance squares of the fifty-move components, without any way to reduce this number, and with any potential slight delay leading to a draw.

\subsection{Assembly of the Full Position}
\label{sec:assembly}
\begin{figure}
    \centering
    \includegraphics[width=\textwidth]{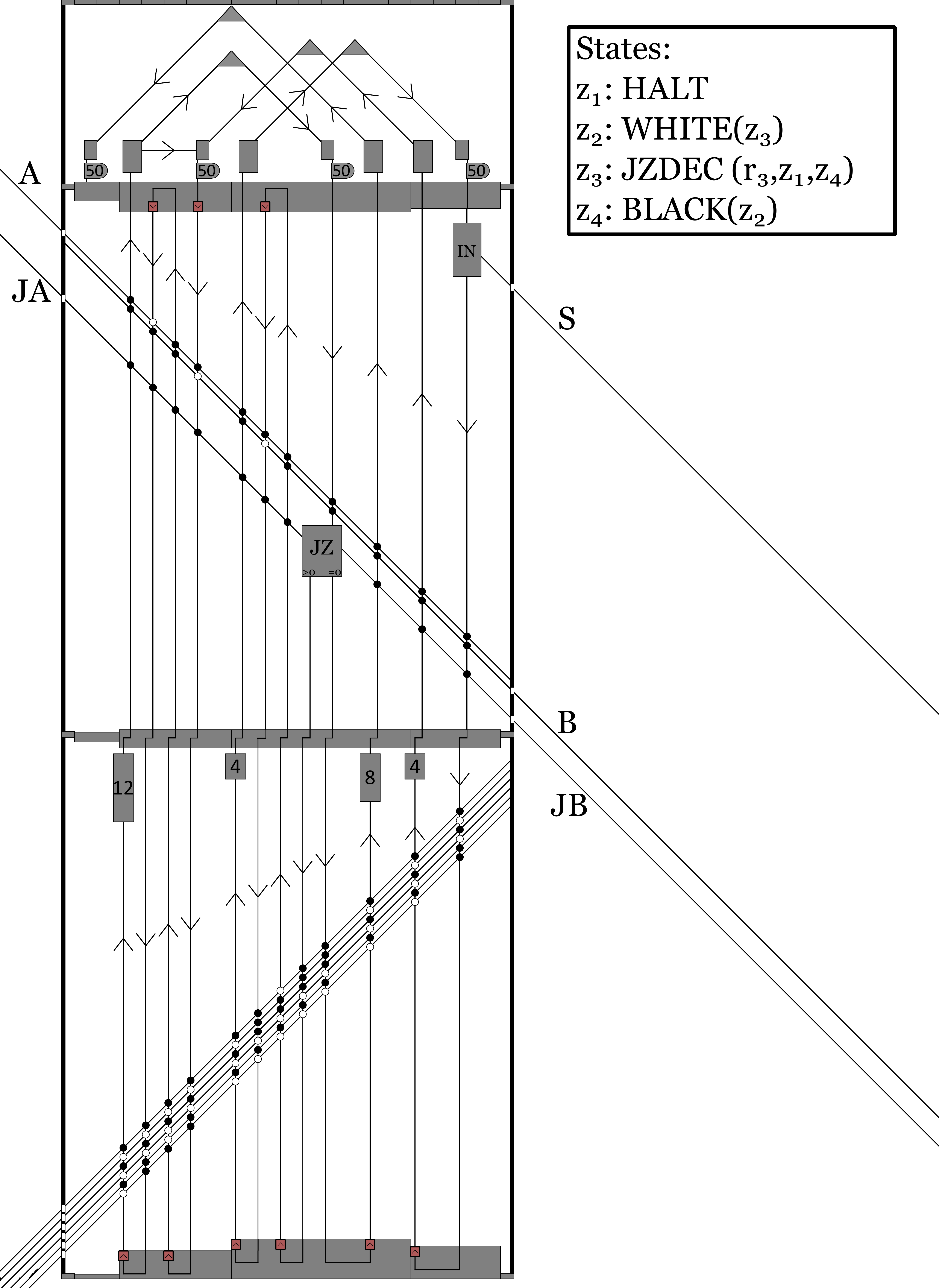}
    \caption{Example chess Minsky machine with four states under the fifty-move rule.}
    \label{fig:nice_machine_small}
\end{figure}

The full chess machine is assembled by horizontally arranging all states beside one another in the logic and register blocks, which are each surrounded by white queen walls, as discussed in Section~\ref{sec:main_components}. An example of a four-state machine is shown in Figure~\ref{fig:nice_machine_small}. Once again, the register diagonals passing through the machine are $R_3'$, $R_3$, $R_2'$, $R_2$, $R_1'$, $R_1$, from top to bottom. Black circles indicate safe pipe crossings as shown in Figure~\ref{fig:safe-pipe-crossing}, and white circles indicate critical pipe crossings as shown in Figure~\ref{fig:critical-pipe-crossing}.

Since the machine is built out of pipes and modular components, it can be assembled so that the components can be inserted as far apart from each other as necessary in order to fit everything into a finite area. In particular, the pipes can be vertically stretched in order to fit any number of $JA$, $JB$ and $S$ diagonals into the machine. Further, note that the distance between neighboring vertical pipes can be chosen to be larger than the width of the components introduced in the transition area, which enables us to assemble them in the given transition area.

The four-state machine in Figure~\ref{fig:nice_machine_small} respects the fifty-move rule. Fifty-move rule components are inserted below the bishop lock of every transition exit and marked with a `50', while each state is equipped with extra one-way gates along its last vertical pipe in the register block. These are labeled with the number of tempi necessary for their traversal. Finally, a single free white pawn is placed somewhere on the top right of the machine.

We now argue that all deviations by Black from optimal gameplay lead to victory for White in a bounded number of moves. Given that all components into which the white state queen steps satisfy the local requirements of Definition~\ref{def:local-requirements}, along with the nature of the pipe crossings proven in Lemmas~\ref{lem:safe-pipe-crossing} and \ref{lem:critical-pipe-crossing}, any deviation by Black will lead to White liberating an army of queens. Therefore, if Black does not follow the main line and White is able to start liberating queens, then White will be able to start fighting his way through the interior of the machine. After all, both the components that the white state queen steps into and the machine's various walls (see the discussion surrounding Figure~\ref{fig:Wall-components} in Section~\ref{sec:main_components}) are all vulnerable to a multitude of white queens, thus allowing White to freely overpower and liberate component after component in the machine's interior, while still keeping every liberated component robust against the onslaught of the black register queens. Note that the three black register queens certainly do not suffice to prevent a dozen white queens from traveling between components. Since Black does not have any other freely mobile pieces outside of the various components' interiors to interfere with White's victory march, he will find it to be unstoppable.

We expect White to have many equivalent options for bringing his victory march to fruition, but for concreteness' sake, let us discuss a specific example of how White can organize the march in a way Black cannot prevent. For instance, if White first liberates queens in some component in the logic block, then he can send them all together straight down towards the wall separating the logic and register blocks in order to break it open and start liberating queens from that wall. As long as the white queens keep protecting each other during that traversal of the logic block, Black can only ever interfere with them by sacrificing a register queen, only up to three times in total. Next, White may do the same with the wall below the register block to amass a queen army directly outside the machine. Afterwards, he can send the queen army to the top of the machine to carefully break the wall above the transition area without permitting Black's register queens to enter the area.

All in all, no matter where the deviation by Black occurred, the white queen army will eventually reach the bottom of the transition area in a bounded number of moves. This is because the entire described victory march by White takes place in a bounded area of the chessboard without White ever being forced to make moves arbitrarily far away from the interior of the machine, except perhaps up to three times in total in order to capture a black register queen. In the transition area, the white queens can now break some bishop lock below a transition entrance or exit, if needed. Once a single white queen is to the side of a bishop lock, she can start moving horizontally towards the halt state by breaking through the designated black pawns at the bottom of the bishop locks, by Lemma~\ref{lem:bishop-lock}. She will eventually reach the bishop lock above the halt state, enter the state and decide the game there. Meanwhile, the three black register queens are completely powerless against the might of the white queen walls and can never liberate a single black piece or hinder White's multi-queen victory march through the machine. All in all, there is a computable upper bound on the number of moves White needs to checkmate Black, if Black ever deviates and wastes a move.

At the beginning of the game in the case without the fifty-move rule, the white state queen is simply placed into the transition exit directly above the initial state of the Minsky machine. White thus has no option but to follow the predetermined path from the very first move, lest he allow Black to close some bishop lock and enforce a draw.

We are now ready to combine the analysis of all previous sections. First, we focus on the orthodox infinite chess rules without the fifty-move rule.
\begin{lemma}
\label{lem:main-chess}
    There is a computable algorithm which, given some three-register Minsky machine with input $\mathcal{M}$, computes an infinite chess position $p$ with finitely many pieces, having the following properties:
    \begin{enumerate}[label=(\roman*)]
        \item The number of pieces of the chess position $p$ only depends on the list of states of $\mathcal{M}$. In particular, the number of pieces of the position is independent of the starting values in the registers of $\mathcal{M}$ and the initial state that the pointer is set to.
        \item White can force a win from $p$ if and only if White can force a win in the halting game $H_\mathcal{M}$. Black can force a win or draw from $p$ if and only if Black can force a win in the halting game $H_\mathcal{M}$.
        \item For any winning strategy $\sigma$ in $p$ for White, there exists a $\Delta_1^{0,\sigma}$ winning strategy for White in $H_\mathcal{M}$ and vice versa. For any winning or drawing strategy $\tau$ in $p$ for Black, there exists a $\Delta_1^{0,\tau}$ winning strategy for Black in $H_\mathcal{M}$ and vice versa.
    \end{enumerate}
    We say that the chess position $p$ `simulates' the Minsky machine with input $\mathcal{M}$.
\end{lemma}
\begin{proof}
    Given a Minsky machine with input $\mathcal{M}$, we first construct the logic and register blocks of our chess machine as outlined in this section. Specifically, we choose some horizontal spacing between adjacent pipes that is sufficiently large as to make all components fit next to each other, and we choose some sufficiently large distance $d$ between adjacent register diagonals so that pipe crossings can be placed at every intersection of a pipe with a diagonal without interfering with each other. We also choose a sufficient length for the pipes in the logic and register blocks so that all necessary diagonals, JZ blocks and black input blocks fit into the machine without obstructing each other. In this way, we arrange all states horizontally adjacent to each other on the chessboard, as shown for the example of Figure~\ref{fig:nice_machine_small}. Next, we place the transition area at the top of the machine, which is possible given some sufficiently large horizontal spacing between pipes in the previous step. We now place the $JA$ and $JB$ pawn barriers outside the machine. Finally, we place the white state queen in the transition exit corresponding to the initial state of $\mathcal{M}$ and we place the three black register queens on the register diagonals according to the initial register values of $\mathcal{M}$. Given some initial register value $r_i$ in the $i$th register of $\mathcal{M}$, the corresponding black register queen will be placed on her corresponding register diagonal $R_i$ at Chebyshev distance $d\cdot r_i$ from the square near the machine encoding the value $0$. This yields the position $p$ in a constructive manner. Note that only the final step of placing the white state queen and the three black register queens depended on the initial values of the registers and the choice of initial state, thus proving statement \emph{(i)}.
    
    Lemmas~\ref{lem:inc_state}, \ref{lem:dec_state}, \ref{lem:black_io_state} and \ref{lem:transition-area} show that the required INC, JZDEC, BLACK and WHITE states as well as the transition area all individually satisfy the local requirements of Definition~\ref{def:local-requirements}. With similar arguments as in the proofs of said lemmas, it follows that the chess position as a whole satisfies the local requirements as well. In particular, the inability of Black to access or liberate any piece in any component in the interior of the machine as well as the nature of the threats of White along the pipes implies that Black cannot abuse the combination of multiple states in the same machine. As discussed in the proof for the JZDEC state, removing the pawn barriers outside the machine would cost Black at least one tempo, which he cannot spare in the main line. It still holds that no two critical pipe crossings can ever be forked from any square outside a pipe itself. Finally, White forcibly wins when reaching a halt state through the transition area, as analyzed in the discussion surrounding Figure~\ref{fig:Halt-State}. This concludes the proof of statement \emph{(ii)}.

    To prove statement \emph{(iii)}, we note that every single move in the position follows the main line, under threat of forfeiting the relevant game objective to the opponent. Once White deviates from the main line, Black can capture White's state queen or close an upcoming bishop lock according to Lemma~\ref{lem:transition-area}. Once Black deviates from the main line, White has a very simple computable winning strategy: keep releasing more and more hordes of white queens inside the local components of the machine until they can fight their way to the transition area, and from there to the halt state, as discussed in this section. There are only two types of non-trivial moves in the main line: the arbitrarily long black queen move along the $S$-diagonal during a BLACK state and the binary choice of White whether to repeat a WHITE state or not in its corresponding transition entrance.
    
    We can naturally identify these two types of moves with moves of the players in the halting game in the following way. Suppose White has a winning strategy in $H_\mathcal{M}$. Then, for every possible initial sequence of moves such that the machine reaches a WHITE state in the halting game, this strategy prescribes which positive integer White needs to choose next. Now, by our construction, this number exactly corresponds to the number of times that White needs to execute the current WHITE state in the chess game before moving on to the next state via a queen move in the transition entrance. Conversely, a winning strategy in the chess game prescribes for every possible series of moves by Black whether White needs to repeat a given WHITE state or not. Since the strategy is winning, it cannot lead to the WHITE state being repeated infinitely many times as this would be a draw by infinite play. Thus, knowledge of the entire strategy gives White the knowledge of when to stop repeating the WHITE state on the chessboard, thus yielding a winning strategy in the corresponding halting game. The correspondence for Black's strategies is even more direct as there is a direct computable correspondence between a move by Black in the halting game and the length of the queen move along the $S$-diagonal. This concludes the proof of statement \emph{(iii)}.
\end{proof}

The beginning of the game with the fifty-move rule enabled needs some special attention: it is crucial that the game starts immediately after a pawn push so that White reaches the next fifty-move rule component on his $49$th move. Reaching it any sooner would result in an immediate victory for White as explained in Section~\ref{sec:fifty}. Thus, the game is initialized with the white queen standing on square \textbf{1} of the fifty-move rule component (see Figure~\ref{fig:50-Move-Component}), while the black bishops are moved from \textbf{\textbeta} to \textbf{\textalpha} and from \textbf{\textdelta} to \textbf{\textgamma}. Thus, the first move of the game will be Q\textbf{2} B\textbf{\textbeta} and the fifty-move count works out as intended.

With this in mind, we also immediately obtain the following generalization of the lemma above:
\begin{lemma}
    \label{lem:second-chess}
    Lemma~\ref{lem:main-chess} holds for all the following rule combinations of infinite chess:
    \begin{enumerate}[label=(\roman*)]
        \item Infinite chess without the fifty-move rule,
        \item Infinite chess with the fifty-move rule,
        \item Misère infinite chess without the fifty-move rule and
        \item Misère infinite chess with the fifty-move rule.
    \end{enumerate}
\end{lemma}
\begin{proof}
    The fact that the halt state is impregnable for Black and that it allows White to freely choose which king to checkmate in any case immediately shows that the position constructed in Lemma~\ref{lem:main-chess} accommodates both the normal and the misère win condition.

    Moving on, in the case that the fifty-move rule is assumed, we have shown that the position $p$ needs to be modified by adding the fifty-move rule component (Figure~\ref{fig:50-Move-Component}) below the bishop lock of every transition exit, as well as adding some finite number of pawns in the free space on the top right of the position. We have shown in the chess constructions of this paper that each nonhalting state requires a number of moves that is a multiple of four less than $44$ in the main line, and that additional tempi can easily be added to every state through additional one-way gates in the pipes or U-turns of the state. Thus, the assumptions of Lemma~\ref{lem:fifty-move-comp} can be accommodated in the construction of the chess position and it follows that the main line of the entire position still works as intended under this modification. Finally, if Black deviates and White manages to start releasing queens in the machine's interior, his victory march will look essentially identical to that without the fifty-move rule, except that White has to ensure that he pushes a pawn or captures a piece at least every $50$ moves. Given the many white pawns and black pieces inside the components, the victory march should already offer ample opportunities for such pawn pushes or captures, but we can make the argument rigorous by placing a large number of white pawns in the top right of the position, as already mentioned in Section~\ref{sec:fifty}. That number of pawns should be larger than the number of moves White needs to execute the victory march from any starting location inside the machine. Then, whenever the fifty-move counter would otherwise expire, White can push such a pawn to reset it. As all of Black's interference attempts are only ever answered by piece captures, Black cannot hope to ever force the game to end with a draw by the fifty-move rule.

    All in all, the proof of Lemma~\ref{lem:main-chess} is almost identical for all four of these rule combinations and the claim follows. We note that the choice of initial state in the fifty-move rule component also influences the placement of some bishops inside said components, as discussed above, but it does not alter the piece count.
\end{proof}

\subsection{Limitations and Extensions}
\label{sec:extensions}
In this section, we discuss some general considerations and a possible extension of our construction. Currently, the position only allows for White to potentially win, because only White is able to access the kings in the halt state. Even if the program never terminates or even if we remove the white state queen entirely, Black has no way of ever breaking through the five-queen-thick walls and achieving anything substantial in the position. This is a notable asymmetry in the chess construction, and it stops us from fully answering Question~1 of our paper `Universality of infinite chess', and simulating Gale-Stewart games with draws \cite{bolan2026universality}. While it is possible to mirror the entire machine and invert the colors so that Black and White switch roles, we wish to discuss the possibility of allowing three separate potential outcomes (White win, Black win, draw) in a single finite-piece position. We limit ourselves to orthodox infinite chess rules without the fifty-move rule in the further analysis of this section.

First of all, we may include in the position a second modified halt state that contains no kings but is otherwise identical to the halt state. We call such a state the \emph{empty state}. If White ever reaches that state with his state queen, she will find herself trapped behind a bishop lock, and unable to make any further threats. In that case, Black will have as many tempi as he wishes to freely make moves in the machine's exterior. Note that because of the nature of the bishop locks and one-way gates, the white queen will never be able to generate an infinite sequence of forcing moves if the machine is forced to terminate in such an empty state.

\begin{figure}[!ht]
    \centering
    \includegraphics{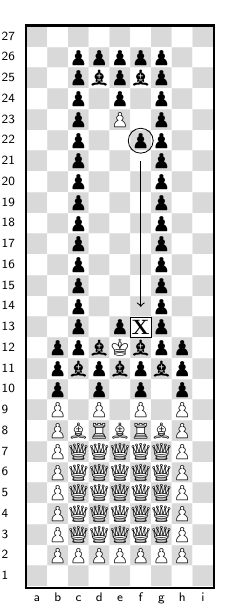}
    \caption{Variant: White king box. Black can checkmate White in a bounded number of moves.}
    \label{fig:White-King-Box}
\end{figure}

It is straightforward to give Black a victory condition in that case. To do this, the white king can be removed from the halt state and instead inserted into the construction shown in Figure~\ref{fig:White-King-Box}, which is placed in the empty space to the top right of the machine, where it does not hinder the movement of any other pieces.

This so-called \emph{white king box} is impenetrable for the three black register queens because all pieces are deadlocked by white pawns, each of which is guarded at least five times by White. The only progress that can ever be made in that position is Black slowly pushing the marked pawn forward to square \textbf{X}, which checkmates the trapped white king. Thus, if Black ever gets a sufficient number of tempi to make enough pawn pushes in the white king box, he will win the game. The key feature of the box is that it can be made arbitrarily long: while Black only needs nine tempi to win in the position shown in the figure, the box can be stretched vertically to any desired length so that Black needs $100$ or $10^{10^{100}}$ pawn moves to checkmate, for instance. Since there is a computable finite upper bound on the number of moves White needs at most to checkmate Black, if Black ever deviates from the main line in a given machine, one can simply choose to make the white king box longer than this upper bound. Thus, it will only ever affect the outcome of the game if the white state queen has been forced to enter the empty state and cannot make any more forcing moves.

In fact, the empty state together with the white king box almost completely solve the issue and yield the desired result of three possible outcomes in a large class of machines. In particular, it is possible to build a chess position simulating a universal Turing machine in the sense of Lemma~\ref{lem:main-chess}, and having three distinct outcomes depending on the result of the calculation. There is only one issue which prevents this construction from working universally for all machines: the white input state, $\operatorname{WHITE}(z)$. Recall that such a state effectively allows the white state queen to loop through an $\operatorname{INC}(r_1)$ state arbitrarily often in order to input any positive integer. Since infinite play is defined to be a draw, White can use such a WHITE state to force a draw if he ever enters it. While this was not a problem for the case where White was playing for a win and Black only for a draw, this is definitely a problem for the more general case.

In comparison, the black input state $\operatorname{BLACK}(z)$ does not have the same limitation. It is very conveniently constructed in such a way that entering any number $N$ only takes $\mathcal{O}(1)$ total moves, thus avoiding the issue of infinite loops in the machine's interior. However, the white input state requires $\mathcal{O}(N)$ moves for entering a number $N$. The reason is that the black input state leverages the unbounded nature of the chessboard and allows the black register queen to make a single arbitrarily long move along a specified diagonal, while the white input state requires White to slowly increment the register value one by one. Thus, it seems that the only way to fix the white input state so that it also takes $\mathcal{O}(1)$ moves would be to do the same as for the black input state: namely, let White input a number by making an arbitrarily long move.

We conjecture that this is possible. While a specific implementation of such an improved white input state would probably be rather involved, we believe that it is hard to rule out the existence of some component that allows a white piece to exit the machine by an arbitrarily long distance, making a threat along a certain line at an arbitrary distance from the machine, forcing Black to respond with a specific register queen and then forcing the white piece to re-enter the machine.

\section{Results}
\label{sec:results}
The Turing completeness of suitably encoded two-register Minsky machines has been well known for decades \cite{MinskyBook1967}. Three-register Minsky machines are even more powerful, as they are not reliant on any specific encoding scheme in their registers, which was shown by Richard Schroeppel in 1972 \cite{Schroeppel1972}. We can now use the strength of Minsky machines in combination with the infinite chess construction of Section~\ref{sec:chess-minsky-machine-with-input} in order to prove the main theorem of this paper for orthodox infinite chess without the fifty-move rule.

\mainthm*

\begin{proof}
First we show how to transform $\Sigma^0_1$ games into halting games in the sense of Definition~\ref{def:halting-game}. Given a $\Sigma^0_1$ game $G$ with payoff $S$, we know that there is some recursively enumerable predicate $P$ such that $f \in S \Leftrightarrow \exists n P(\bar f(n))$, where $\bar f(n)$ is the sequence of moves $(f(0), \dots, f(n-1))$. Our first task is to replace $P$ by a merely recursive predicate, without affecting the payoff set of $G$. Writing $P(x) = \exists m \phi(x, m)$ with $\phi$ recursive, we see that

\begin{equation}
    \begin{aligned}
        f \in S & \quad\Longleftrightarrow\quad \exists n \:\exists m \:\phi(\bar f(n), m) 
        \\& \quad\Longleftrightarrow\quad \exists n \:\exists (m \le n)\: \exists (n' \le n)\: \phi(\bar f(n'), m)
    \end{aligned}
\end{equation}

As $\exists (m \le x) \:\exists (n' \le x)\: \phi(y, m)$ is recursive in $x$ and $y$, and $n$ and $\bar f(n')$ are recursive in $\bar f(n)$, this gives the desired recursive predicate $P'$. Note that while it is true that $f \in S \Leftrightarrow \exists n P'(\bar f(n))$, the first player now may need to wait a few extra turns before the new predicate can confirm their victory.

Now that we can assume $P$ recursive, we shall construct a Minsky machine with input $\mathcal{M}$ which makes alternating calls to $\operatorname{WHITE}$ and $\operatorname{BLACK}$ states, appends the players' inputs to some list representing the current game state, and then halts if and only if $P$ is satisfied, granting White the win in the corresponding halting game $H_\mathcal{M}$. The fact that this is equivalent to $G$ will be clear and the game trees will be naturally identified.

We need some basic results on Minsky machines to show such a machine can be constructed with only three registers. Minsky showed how a two-register Minsky machine can double or triple the value in one register by using the other register as a scratchpad \cite{MinskyBook1967}. We expand on this and show in Proposition~\ref{prop:minsky_shift_algo} in Appendix~\ref{sec:app_minsky_algo} that there exists a short algorithm which takes the register values $(a,b,0)$ as an input and computes $(0,2^a b,0)$. Similarly, this algorithm can be adapted so that on input $(a,b,0)$ it computes $(0,3^a b,0)$. Richard Schroeppel expanded on Minsky's work and proved that for any partial recursive function $f$ of one variable, there exists a Minsky machine with three registers such that when the registers are initialized with $(n,0,0)$, the machine outputs $(f(n),0,0)$ when it halts, for any $n\in\mathbb{N}$. His proof is constructive and involves an exact outline for how a Minsky machine simulates the states of any given Turing machine \cite{Schroeppel1972}.

We fix a standard effective coding of partial recursive functions by natural numbers, and let $q\in\mathbb{N}$ be a code for the characteristic function of the predicate $P$. Suppose that $h: \mathbb{N}^{<\omega} \rightarrow \mathbb{N}$ is some computable injective encoding function from finite natural number sequences to natural numbers such that its inverse is also computable.

We will now list all the required states of the machine in order. The registers are initialized with $(0,5^{h(q)},0)$. Suppose that after $n$ rounds, with move sequence $(w_1,b_1,\ldots,w_n,b_n)$, the machine has decided that the game is not yet determined and its registers have the values $(0,5^{h_n},0)$ where the number $h_n =  h(q,w_1,b_1,\ldots,w_n,b_n)$ encodes the simulated game and the move history. The following series of states is performed:
\begin{enumerate}[label=(\roman*)]
    \item A $\operatorname{WHITE}$ state is called, followed by a $\operatorname{JZDEC}(r_1)$ state, allowing the first player to pick an arbitrary non-negative integer $w_{n+1}$, and the registers now read $(w_{n+1},5^{h_n},0)$.
    \item We apply the short algorithm of Proposition~\ref{prop:minsky_shift_algo}(i) to compute\\
    $(0,2^{w_{n+1}}5^{h_n},0)$.
    \item A $\operatorname{BLACK}$ state is called, allowing the second player to pick an arbitrary non-negative integer $b_{n+1}$, and the registers now read $(b_{n+1},2^{w_{n+1}}5^{h_n},0)$.
    \item We apply the short algorithm of Proposition~\ref{prop:minsky_shift_algo}(ii) to compute\\
    $(0, 2^{w_{n+1}} 3^{b_{n+1}} 5^{h_n} ,0)$.
    \item Using Schroeppel's result, the uniqueness of prime factorization and the recursiveness of $P$, there exists an explicit algorithm which takes $(0, 2^{w_{n+1}} 3^{b_{n+1}} 5^{h_n} ,0)$ as an input and outputs $(0,0,0)$ if $P((w_1,b_1,\ldots,w_{n+1},b_{n+1}))$ holds, and otherwise outputs $(0,1+5^{h_{n+1}},0)$, where $h_{n+1}=h(q,w_1,b_1,\ldots,w_{n+1},b_{n+1})$. In short, this routine takes as input the code for $P$ together with the finite move history up to this point, checks for a finite witness of membership in player~1's payoff set, and otherwise stores the code for $P$ and the updated history for the next round.
    \item A $\operatorname{JZDEC}(r_2)$ state decrements the second register. In the special case that its value was already $0$, the $\operatorname{HALT}$ state of the machine is reached and player~1 wins. Otherwise, return to the start of step (i). Everything repeats with the next pair of moves.
\end{enumerate}

This loop is repeated unless White is declared victorious by a program halt. It is clear that the described machine halts if and only if player~1 has won the corresponding $\Sigma^0_1$ game $G$. Moves and strategies in $G$ and the halting game $H_\mathcal{M}$ can be naturally identified with each other by identifying moves in $G$ with the natural number in the first register after steps (i) and (iii) of the algorithm, respectively. Moves in $G$ after the corresponding halting game $H_\mathcal{M}$ has concluded can be neglected since they do not further affect the outcome of the game.

Note that as the predicate $P$ is encoded entirely by the initial value in the second register, namely $5^{h(q)}$, the list of states in the described Minsky machine can be chosen to be independent of the game $G$. That this is possible is unsurprising given the existence of universal Minsky machines not relying on any input encoding scheme, as shown in \cite{Schroeppel1972} and \cite{Gregusov1979}. All in all, any arbitrary $\Sigma^0_1$ game can be simulated by a halting game on this particular Minsky machine with input $\mathcal{M}$.

By Lemma~\ref{lem:main-chess} we computably obtain the chess position $p$ that simulates $\mathcal{M}$. Statement (i) of the lemma implies that the number of pieces $N_g$ of position $p$ is independent of the initial register values of $\mathcal{M}$, and thus independent of the choice of game $G$. (In particular, all chess positions computed by this procedure are identical up to a different initial placement of the second black register queen.) Statements (i) and (ii) of the theorem immediately follow from their corresponding statements in the lemma, using the above-mentioned identification of players and moves in $G$ and the halting game $H_\mathcal{M}$.
\end{proof}

We remark that the construction in the proof above remains valid even under consideration of the threefold repetition draw rule of chess. In particular, no position is ever repeated along the main line starting from $p$, since the entire move history of $G$ is recorded in the values of the three registers, and thus, no position of the black register queens is ever identically repeated during normal execution of the machine.

Having proven our main theorem, we record several interesting consequences of our construction. First, we immediately obtain:
\begin{corollary}
\label{cor:turing}
    There exists an algorithm which for any Turing machine $T$ computes an infinite chess position with $N_g$ pieces such that White has a winning strategy if and only if $T$ halts.
\end{corollary}
\begin{proof}
    Given a Turing machine $T$, consider the Gale–Stewart game $G$ in which player~1 wins if and only if $T$ halts, independently of the players’ moves. This is a $\Sigma^0_1$ game: the predicate $P(\bar f(n))$ asserting that $T$ halts within $n$ steps is recursive. By Theorem~\ref{thm:main}, we computably obtain an infinite chess position with $N_g$ pieces from which White can force a win if and only if player~1 can force a win in $G$, equivalently, if and only if $T$ halts.
\end{proof}

However, we can go much further than that. Leveraging our main theorem, the ability to simulate any $\Sigma^0_1$ game settles many questions about the complexity of winning strategies and position evaluation in infinite chess. 

We first consider winning strategies for the open player White, who, we recall, is not satisfied with a draw and only wins by checkmating Black. It has already been shown that if an infinite chess position $p$ has a winning strategy for White, then it has a winning strategy at most hyperarithmetic in $p$ \cite{evans2013transfinite}. It turns out that this upper bound is sharp, due to the following corollary of our main construction:
\begin{corollary}
\label{cor:hyper}
    For any hyperarithmetic set $A$ there exists an infinite chess position $p$ with $N_g$ pieces such that White is winning and $A$ is recursive in every winning strategy for the associated chess game.
\end{corollary}
\begin{proof}
    It has been shown by Andreas Blass that for any hyperarithmetic set $A$ there exists a recursive game $H$ such that $A$ is recursive in every winning strategy for the associated game \cite{blass1972complexity}. Since the game is recursive, both players' payoff sets are open in the product topology, and one of the players has a winning strategy. By interchanging the players and inserting an irrelevant initial move if necessary, we obtain a $\Sigma^0_1$ game $G$ in which player~1 is winning. Every winning strategy for player~1 in $G$ computes a winning
    strategy in $H$, and hence computes $A$.
    
    By Theorem~\ref{thm:main}, the corresponding chess position $p$ has $N_g$ pieces and is winning for White. Moreover, every winning strategy for White from $p$ computes a winning strategy for player~1 in $G$, and therefore computes $A$.
\end{proof}

Now we may ask: what about the complexity of drawing a game of infinite chess? First, let $\mathcal{O}$ denote Kleene’s $\Pi^1_1$-complete set of notations for the computable ordinals. It is known that whenever a winning strategy for player~1 in a $\Pi^0_1$ game exists, that player has a winning strategy recursive in Kleene's $\mathcal{O}$ \cite{moschovakis1974elementary}. Identifying that player as the chess player satisfied with a win or draw, we obtain that for any given infinite chess position with finitely many pieces, if a player has a drawing strategy, then he has an $\mathcal{O}$-recursive drawing strategy.

Our construction implies that there exist chess positions admitting no hyperarithmetic but instead only more complex drawing strategies:
\begin{corollary}
\label{cor:nonhyper}
    There exists a chess position $p$ with the following properties:
    \begin{enumerate}[label=(\roman*)]
        \item The position $p$ is computable and has $N_g$ pieces.
        \item White has a computable strategy winning against every hyperarithmetic strategy for Black.
        \item Allowing arbitrary play, neither player has a winning strategy, and both players can force a draw.
    \end{enumerate}
\end{corollary}
\begin{proof}
    We closely follow the proof of Theorem 3 from Andreas Blass' 1972 paper `Complexity of winning strategies' \cite{blass1972complexity}. Leveraging the fact that there exist recursive sets not well ordered by the Kleene-Brouwer ordering, but containing no infinite descending hyperarithmetic sequences \cite{rogers1967theory}, Blass constructs a $\Sigma^0_1$ game $G$ wherein player~1 wins if and only if player~2 is unable to name an infinite descending sequence in such a set $P$.
    
    Theorem~\ref{thm:main} immediately implies the claim for infinite chess. In particular, in the corresponding computable infinite chess position $p$ with $N_g$ pieces that simulates $G$, Black can force a draw by indefinite play by continuing to name the elements of $P$ in descending order forever. However, if Black is restricted to only hyperarithmetic strategies, he will not be able to do so and White will win by simply following the main line.
\end{proof}

Corollaries~\ref{cor:hyper} and \ref{cor:nonhyper} underline the point initially raised in Section~\ref{sec:gs-games}, namely that drawing is generally harder than winning in infinite chess.

The corollaries above answer the question of how hard it is to convert an already winning (resp. drawing) position in infinite chess. However, how hard is it to correctly evaluate positions in the first place? We note that the set of infinite chess positions with finitely many pieces is countable and, thus, we implicitly identify it with a subset of $\mathbb N$ through some arbitrary computable encoding from here on. We obtain that the problem of correctly evaluating winning positions in infinite chess is not only undecidable but even $\Pi_1^1$-complete:
\begin{corollary}
\label{cor:pi11-complete}
The set $W$ of infinite chess positions with $N_g$ pieces where White is winning is $\Pi_1^1$-complete.
\end{corollary}
\begin{proof}
    According to a theorem by Yiannis N.\ Moschovakis, the set of codes for $\Sigma^0_1$ games that are winning for player~1 is a universal $\Pi_1^1$ set \cite{moschovakis1980descriptive}. This immediately implies that $W$ is $\Pi_1^1$-hard, as every $\Sigma^0_1$ game can be uniformly computably mapped to some infinite chess position with $N_g$ pieces, according to Theorem~\ref{thm:main}.

    The converse, namely that $W$ is a $\Pi_1^1$ set, follows from the identification of infinite chess with finitely many pieces as a $\Sigma^0_1$ game, as discussed in Section~\ref{sec:gs-games}. More precisely, every finite-piece position $p$ can be uniformly computably mapped to a code for a $\Sigma^0_1$ game in which player~1 has a winning strategy if and only if White has a winning strategy from $p$.
\end{proof}

In particular, every $\Pi^1_1$ set $A\subseteq\mathbb N$ admits a uniformly computable family $(p_n)_{n\in\mathbb N}$ of infinite chess positions with $N_g$ pieces such that White has a winning strategy from $p_n$ if and only if $n\in A$. Further, Corollary~\ref{cor:turing} is just a special case of the preceding completeness result. Indeed, for every hyperarithmetic oracle $A$, there is a computable transformation mapping each oracle Turing machine $T^A$ to an infinite chess position with $N_g$ pieces from which White can force a win if and only if $T^A$ halts.

A further immediate implication of Theorem~\ref{thm:main} is that the question of which game values can be attained in infinite chess with finitely many pieces is answered:
\begin{corollary}
    For every recursive ordinal $\alpha<\omega_1^{\text{CK}}$, there exists a computable infinite chess position with at most $N_g$ pieces and game value $\alpha$.
\end{corollary}
\begin{proof}
    For each recursive ordinal $\beta$, the set of $N_g$-piece positions with game value below $\beta$ is hyperarithmetic, by effective transfinite recursion on the definition of game value. Consequently, the game values of winning $N_g$-piece positions are unbounded in $\omega_1^{\text{CK}}$: otherwise the set $W$ of $N_g$-piece positions where White is winning would be hyperarithmetic, contradicting Corollary~\ref{cor:pi11-complete}.

    It only remains to show that the set of game values of positions with at most $N_g$ pieces is an initial segment of the ordinals. This follows from a simple transfinite induction argument, which can be found in the proof of Lemma~5 of the 2026 paper `Universality of infinite chess', for instance \cite{bolan2026universality}.
\end{proof}

We note that the corollary above alternatively also follows more explicitly from the chess construction of Section~\ref{sec:chess-minsky-machine-with-input} because every move in the game being simulated corresponds to multiple moves on the chessboard. Thus, the chess position $p$ simulating some game $G$ will never have a smaller game value than $G$.

We wish to briefly discuss how the fully constructive nature of our chess machines allows us to explicitly transform logical predicates into the winning condition in some infinite chess position with finitely many pieces. Every arithmetic or hyperarithmetic predicate has a representation as a computable infinitary formula \cite{montalban2026beyond, takeuti1963predicates}. Given such a formula $\varphi(\bar x)$ in negation normal form and a tuple $\bar n$, consider its \emph{evaluation game} in the standard model of arithmetic $\mathcal{N}$: Player~1 chooses witnesses at existential quantifiers and constituents at disjunctions, player~2 makes the corresponding choices at universal quantifiers and conjunctions, while invalid choices lose immediately. At a literal, player~1 wins if and only if it is true under the chosen assignment. Since the syntax tree is well founded, every play reaches a verdict after finitely many choices, giving a clopen payoff set in the product topology. Our construction thus computably produces a position $p_{\varphi,\bar n}$ with finitely many pieces such that

\begin{equation}
\mathcal N\models\varphi(\bar n) \quad\Longleftrightarrow\quad \text{White has a winning strategy from }p_{\varphi,\bar n}.
\end{equation}

For example, $\exists w\,\forall x\,\exists y\,\forall z\,R(w,x,y,z)$ with recursive $R$ corresponds to successive WHITE, BLACK, WHITE, and BLACK state inputs in that order followed by a computation testing $R$. In this construction, truth is encoded by the existence of a winning strategy for the `existential' player White, while falsity gives the `universal' player Black a drawing strategy.

Finally, all results of this section are completely independent of whether one considers the fifty-move rule or not, or whether one considers a normal chess problem or a selfmate problem. All in all, we obtain the following theorem:
\secondthm*
\begin{proof}
    This immediately follows from Lemma~\ref{lem:second-chess}, which allows us to repeat the proof of Theorem~\ref{thm:main} verbatim for all these different rule combinations.
\end{proof}

\begin{appendices}

\section{Open Source Repository}
\label{sec:app_source}
An accompanying open source repository is available on GitHub at \url{https://github.com/mjtb49/ChessMinskyWebsite}.

Due to the fully explicit nature of the chess construction in this paper, we are able to explicitly convert halting games on Minsky machines with input into infinite chess positions with finitely many pieces. We have implemented such a program that automatically facilitates this conversion in that repository. The program allows the user to inspect fully assembled positions as described in this paper, to play back the main line in such positions, and to try out deviations from the main line against an engine opponent.

In particular, the repository contains an explicit infinite chess position that can simulate every $\Sigma^0_1$ game, given a suitable initial placement of the register queens. We have constructed this position by using the universal encoding-agnostic $8$-register Minsky machine described in the 1979 paper `Small universal Minsky machines' \cite{Gregusov1979} in order to implement a halting game simulator with $8$ registers, exactly analogously to the $3$-register construction in the proof of Theorem~\ref{thm:main}. Then we converted that machine into an equivalent $3$-register machine by simulating all $7$ non-input registers with a single register using prime number encoding and a scratchpad register. This simulation strategy is explicitly outlined in Marvin Minsky's book `Computation: finite and infinite machines' \cite{MinskyBook1967}. Converting this machine into a concrete infinite chess position with finitely many pieces according to Lemmas~\ref{lem:main-chess} and \ref{lem:second-chess} yields a position with $N_g = \num[group-separator={,}]{2104710455}$ pieces without the fifty-move rule, and a position with $N_g = \num[group-separator={,}]{2106382126}$ pieces with the fifty-move rule, assuming that we do not need to add more than one white pawn to the top right of the position --- see Sections~\ref{sec:fifty} and \ref{sec:assembly}. Naturally, we did not optimize our construction in this paper for piece count and these numbers can certainly be made much lower.

Further interesting machines can also be found in the repository, alongside their descriptions. For example, we have explicitly constructed a relatively small position with finitely many pieces such that White has a winning strategy if and only if the Collatz conjecture is true. The machine is built by using a $\operatorname{BLACK}$ state to let Black name an arbitrary number $n$ at the beginning and then letting the machine execute the Collatz algorithm starting from $n+1$. The machine enters the HALT state upon reaching the number $1$, so Black can only draw the game if he was successful in naming a counterexample to the Collatz conjecture. The position has $\num[group-separator={,}]{1747449}$ pieces without the fifty-move rule.

\section{Minsky Machine Algorithms}
\label{sec:app_minsky_algo}

\setcounter{proposition}{0}
\renewcommand{\theproposition}{B\arabic{proposition}}

In the proof of Theorem~\ref{thm:main} in Section~\ref{sec:results} we require some simple `left shift' algorithms on Minsky machines to assemble the full simulation of the halting game.

\begin{proposition}
\label{prop:minsky_shift_algo}
The following holds:
    \begin{enumerate}[label=(\roman*)]
        \item There exists a three-register Minsky machine $\mathcal M$ such that for all $a,b\in\mathbb{N}$, on input $(r_1,r_2,r_3) = (a,b,0)$ it halts with $(0, 2^a b, 0)$.
        \item There exists a three-register Minsky machine $\mathcal M$ such that for all $a,b\in\mathbb{N}$, on input $(r_1,r_2,r_3) = (a,b,0)$ it halts with $(0, 3^a b, 0)$.
    \end{enumerate}
\end{proposition}
\begin{proof}
    \begin{enumerate}[label=(\roman*)]
        \item Define $\mathcal M$ by the following labeled states:
        \begin{equation*}
            \begin{array}{rll}
                z_1: & \operatorname{JZDEC}(r_1,\ z_h,\ z_2),\\
                z_2: & \operatorname{JZDEC}(r_2,\ z_5,\ z_3),\\
                z_3: & \operatorname{INC}(r_3,\ z_4),\\
                z_4: & \operatorname{INC}(r_3,\ z_2),\\
                z_5: & \operatorname{JZDEC}(r_3,\ z_1,\ z_6),\\
                z_6: & \operatorname{INC}(r_2,\ z_5),\\
                z_h: & \operatorname{HALT},
            \end{array}
        \end{equation*}
        with the pointer being initially set to state $z_1$.

        In state $z_1$, if $r_1 = 0$ the machine halts. Otherwise, it decrements $r_1$ and enters state $z_2$. Since $z_1$ is the only state manipulating register $r_1$, the machine performs exactly $a$ iterations of the $z_2$-to-$z_1$ subroutine and ends with $r_1 = 0$. 
        
        We now investigate this subroutine. Suppose the machine enters $z_2$ with $(r_1,r_2,r_3) = (x,y,0)$. While $r_2 > 0$, the cycle $z_2 \rightarrow z_3 \rightarrow z_4 \rightarrow z_2$ executes: it decrements $r_2$ once and increments $r_3$ twice. After exactly $y$ cycles we reach $z_2$ with $(x,0,2y)$ and enter state $z_5$. Now, while $r_3 > 0$, the cycle $z_5 \rightarrow z_6 \rightarrow z_5$ executes: it decrements $r_3$ once and increments $r_2$ once. After exactly $2y$ cycles, we enter state $z_1$ with $(x,2y,0)$. Thus, starting at $z_2$ with $(x,y,0)$, the subroutine enters $z_1$ with $(x,2y,0)$.

        Therefore, with each iteration of the $z_2$-to-$z_1$ subroutine, $r_2$ gets doubled while $r_1$ is decremented by $1$. Starting from $(a,b,0)$, after $a$ iterations the machine reaches $(0,2^a b,0)$, and then $z_1$ jumps to $z_h$.

        \item Define $\mathcal M$ by the following labeled states:
        \begin{equation*}
            \begin{array}{rll}
                z_1: & \operatorname{JZDEC}(r_1,\ z_h,\ z_2),\\
                z_2: & \operatorname{JZDEC}(r_2,\ z_6,\ z_3),\\
                z_3: & \operatorname{INC}(r_3,\ z_4),\\
                z_4: & \operatorname{INC}(r_3,\ z_5),\\
                z_5: & \operatorname{INC}(r_3,\ z_2),\\
                z_6: & \operatorname{JZDEC}(r_3,\ z_1,\ z_7),\\
                z_7: & \operatorname{INC}(r_2,\ z_6),\\
                z_h: & \operatorname{HALT},
            \end{array}
        \end{equation*}
        with the pointer being initially set to state $z_1$.

        The analysis of this machine is essentially identical to that of the machine in \emph{(i)}, except that the first cycle of the $z_2$-to-$z_1$ subroutine increments $r_3$ three times instead of twice. Thus, every iteration of the subroutine triples the value in the second register instead of doubling it, with everything else being identical.
    \end{enumerate}
\end{proof}

\section{Showcase of Chess Components}
\label{sec:appendix-showcase}

\setcounter{figure}{0}
\renewcommand{\thefigure}{C\arabic{figure}}

This appendix contains some modified versions of the chess components introduced in Section~\ref{sec:chess-minsky-machine-with-input} for the sake of completeness. As such, all their functionalities have already been analyzed in terms of their similar counterparts, but they are all needed in order to assemble the chess computer.

\begin{figure}[H]
    \centering
    \includegraphics[width=\textwidth]{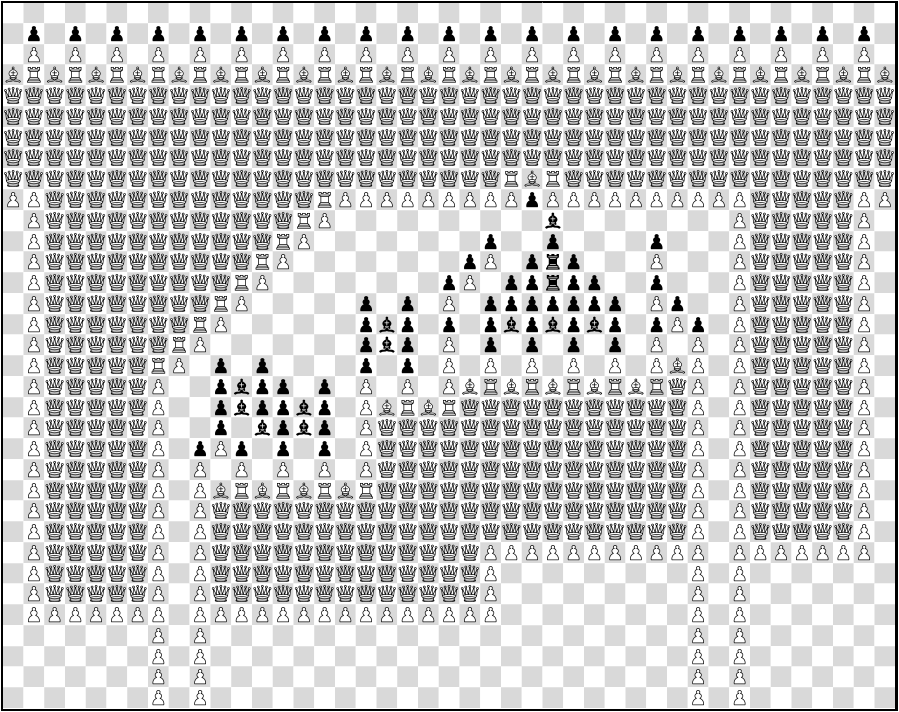}
    \caption{Tempo-losing top U-turn embedded into a horizontal wall. Note that the width of the component can easily be modified by changing the length of the designated diagonal queen move. A version of this component is used in the INC, WHITE and JZDEC states.}
    \label{fig:App_Tempo_Losing_Top_Turn}
\end{figure}

\begin{figure}[H]
    \centering
    \includegraphics[width=\textwidth]{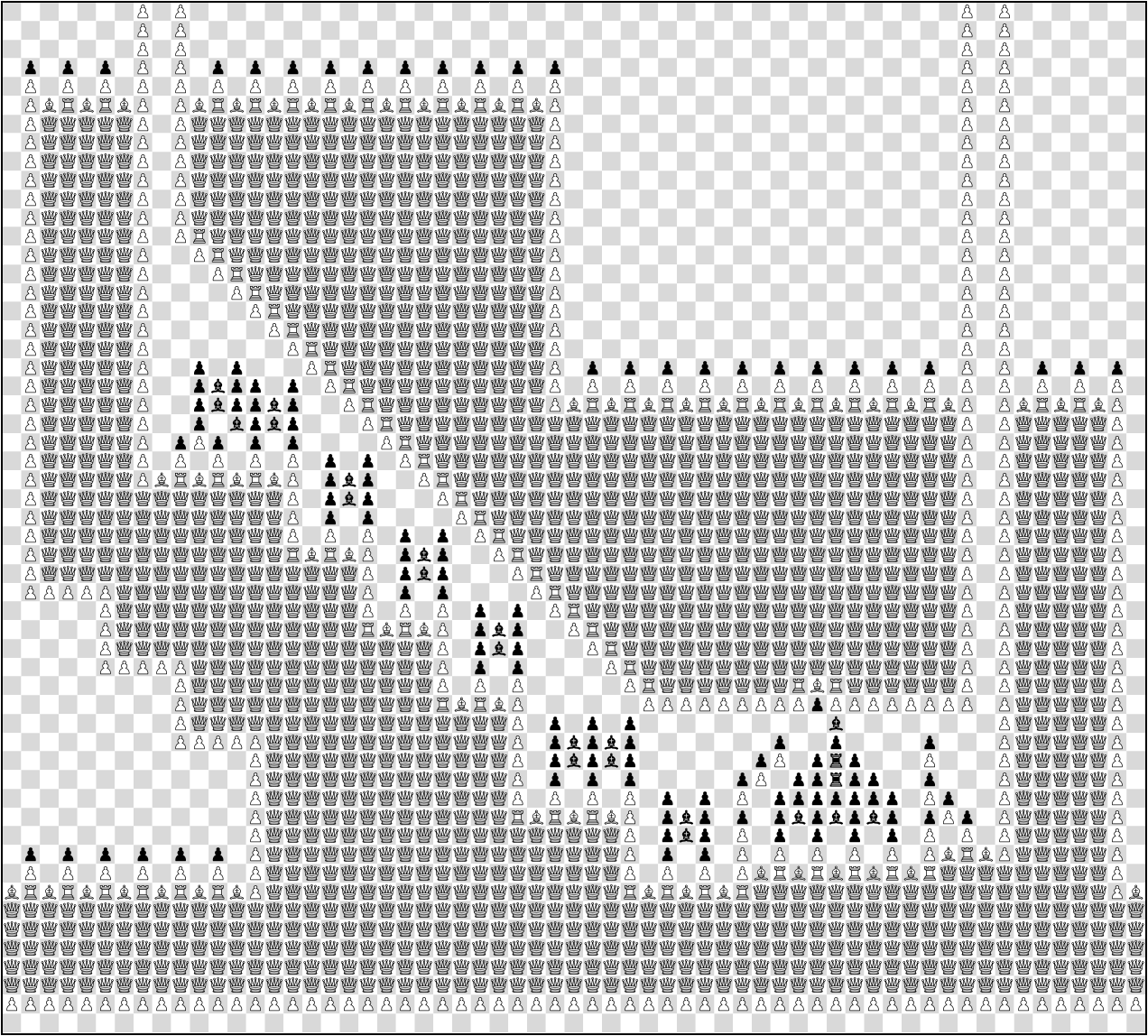}
    \caption{Tempo-losing bottom U-turn embedded into a horizontal wall. The width of the component has been modified in contrast to that of Figure~\ref{fig:App_Tempo_Losing_Top_Turn} by changing the length of the designated diagonal queen move. This shows how the horizontal distance between the vertical pipes can be easily accounted for in the U-turns.}
    \label{fig:App_Tempo_Losing_Bottom_Turn}
\end{figure}

\begin{figure}[H]
    \centering
    \includegraphics[width=\textwidth]{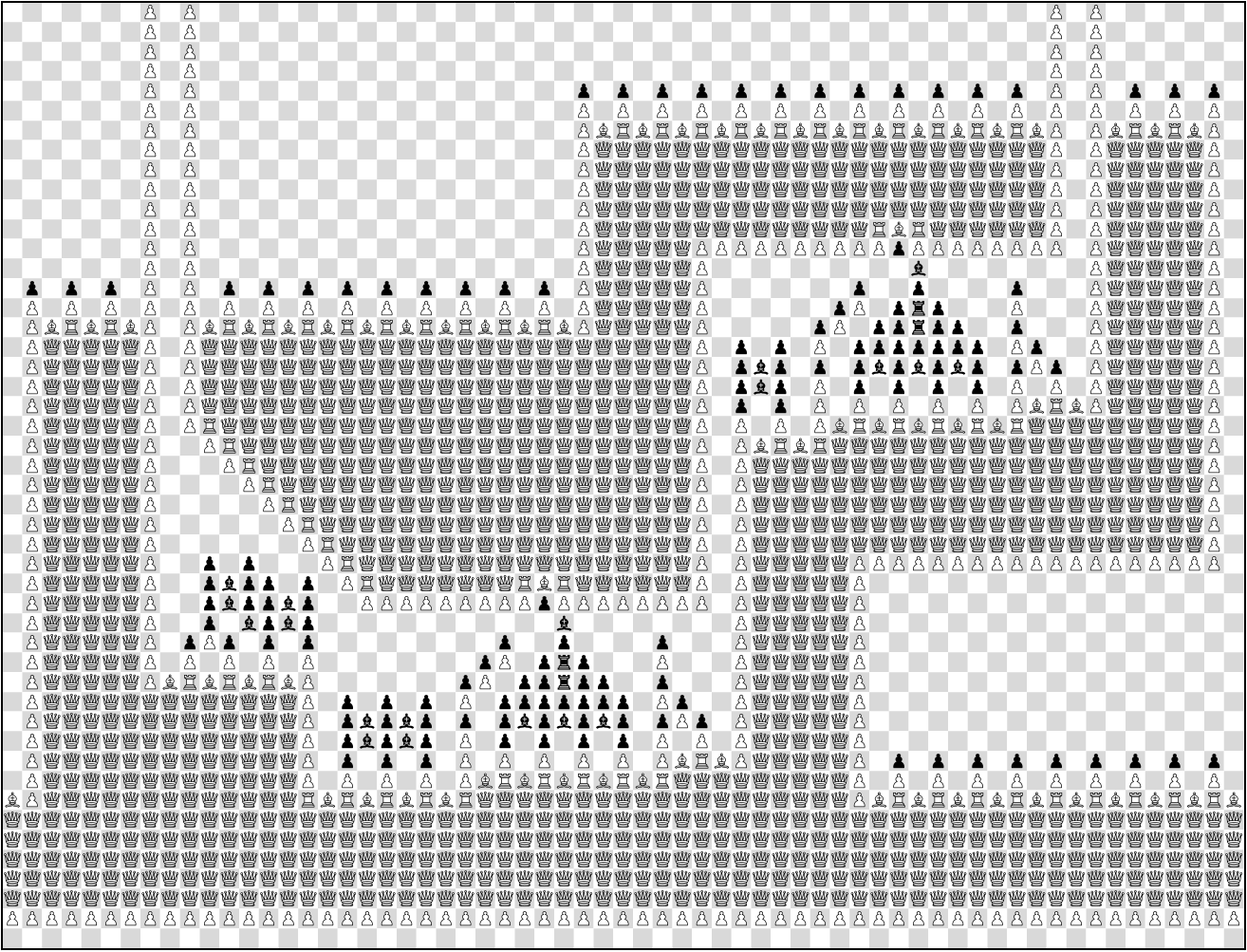}
    \caption{Tempo-losing bottom U-turn embedded into a horizontal wall, which costs five tempi to traverse for the white state queen instead of three. An additional top-to-bottom gate has been added into the component in contrast to Figure~\ref{fig:App_Tempo_Losing_Bottom_Turn}, thus adding two additional tempi to the white state queen's path. This showcases that adding additional tempi to the states in multiples of two can be achieved via the use of one-way gates in the U-turns.}
    \label{fig:App_Tempo_Losing_Bottom_Turn_5_Tempi}
\end{figure}

\begin{figure}[H]
    \centering
    \includegraphics[width=\textwidth]{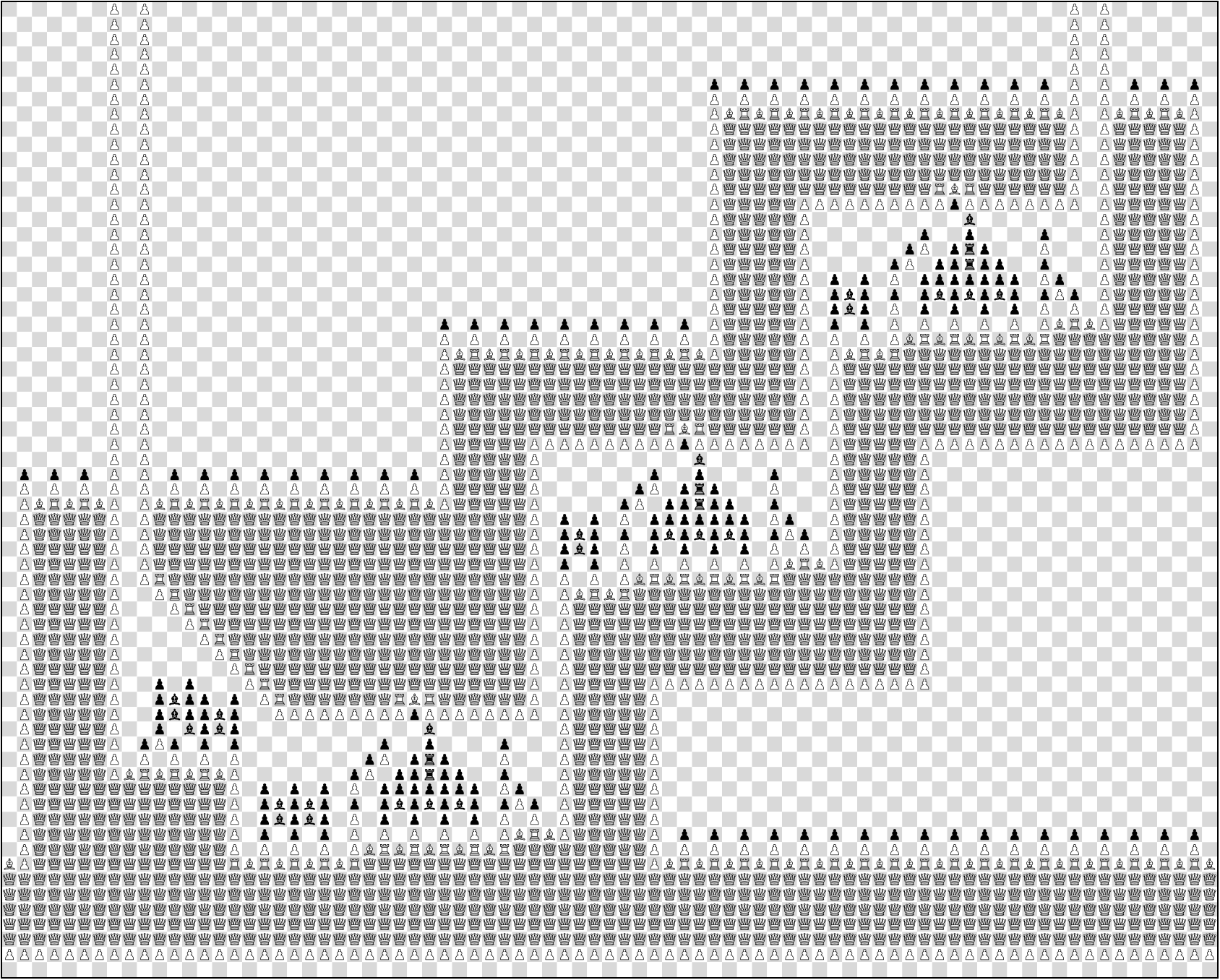}
    \caption{Tempo-losing bottom U-turn embedded into a horizontal wall, which costs seven tempi to traverse for the white state queen. A version of this component is used in the BLACK state.}
    \label{fig:App_Tempo_Losing_Bottom_Turn_7_Tempi}
\end{figure}

\begin{figure}[H]
    \centering
    \includegraphics[width=\textwidth]{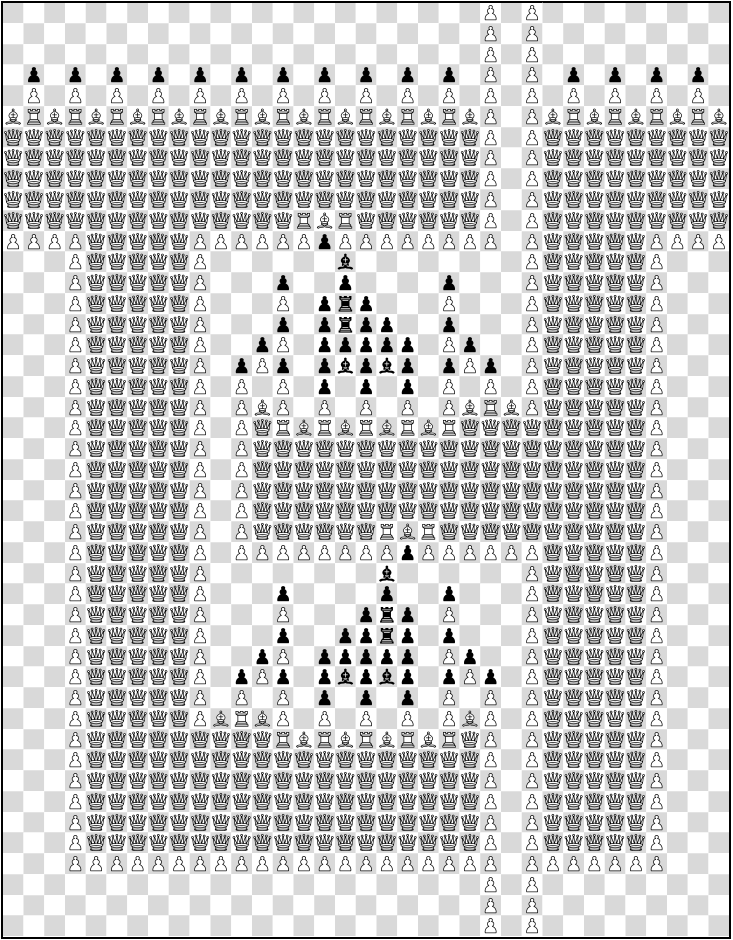}
    \caption{Top-to-bottom gate embedded into the horizontal wall between the transition area and the logic block. This component is used at the start of all JZDEC and BLACK states.}
    \label{fig:App_Top_To_Bot_Gate_Set}
\end{figure}

\begin{figure}[H]
    \centering
    \includegraphics[width=\textwidth]{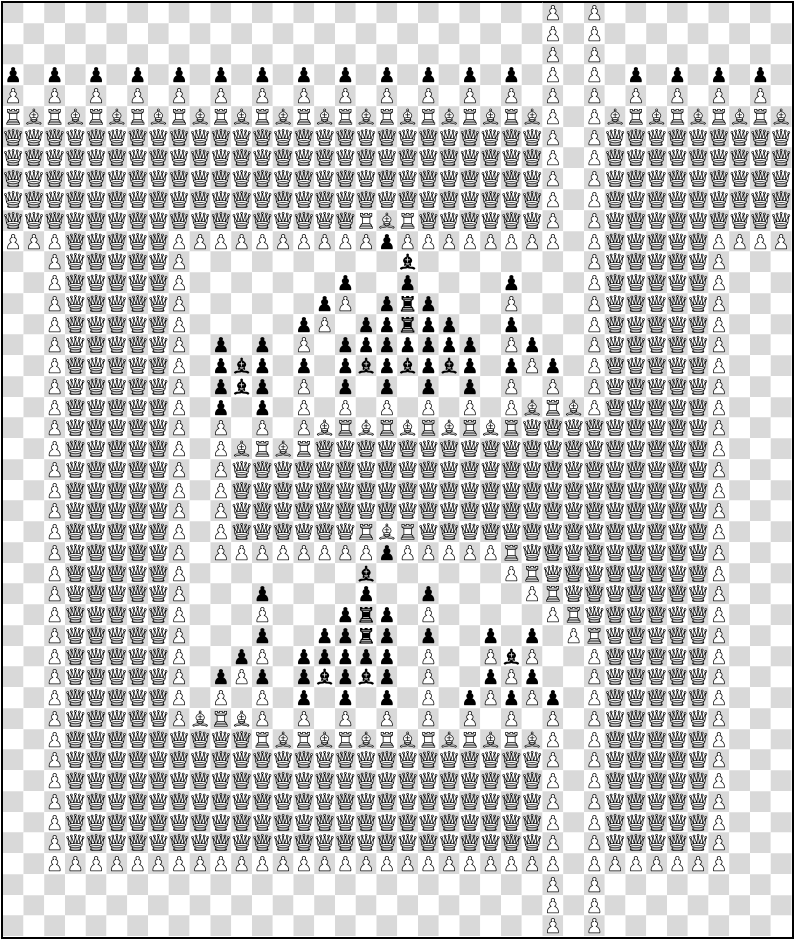}
    \caption{Tempo-losing top-to-bottom gate embedded into the horizontal wall between the transition area and the logic block. This component is used at the start of all INC and WHITE states.}
    \label{fig:App_Top_To_Bot_Tempo_Losing_Gate}
\end{figure}

\begin{figure}[H]
    \centering
    \includegraphics[width=\textwidth]{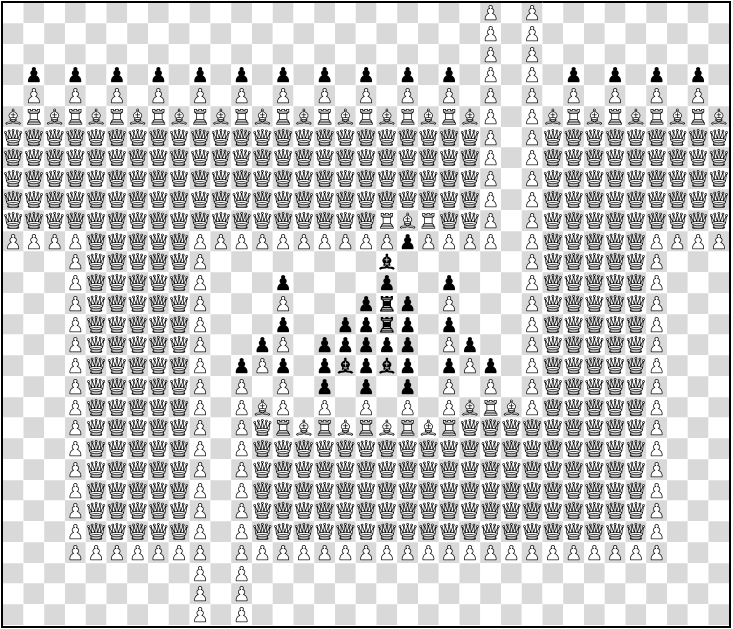}
    \caption{Bottom-to-top gate embedded into the horizontal wall between the logic and register blocks. This component and its converse top-to-bottom version are used several times in all nonhalting states in order to allow the white state queen to traverse the wall between the logic and register blocks.}
    \label{fig:App_Bot_To_Top_Wall_Gate}
\end{figure}

\begin{figure}[H]
    \centering
    \includegraphics[width=\textwidth]{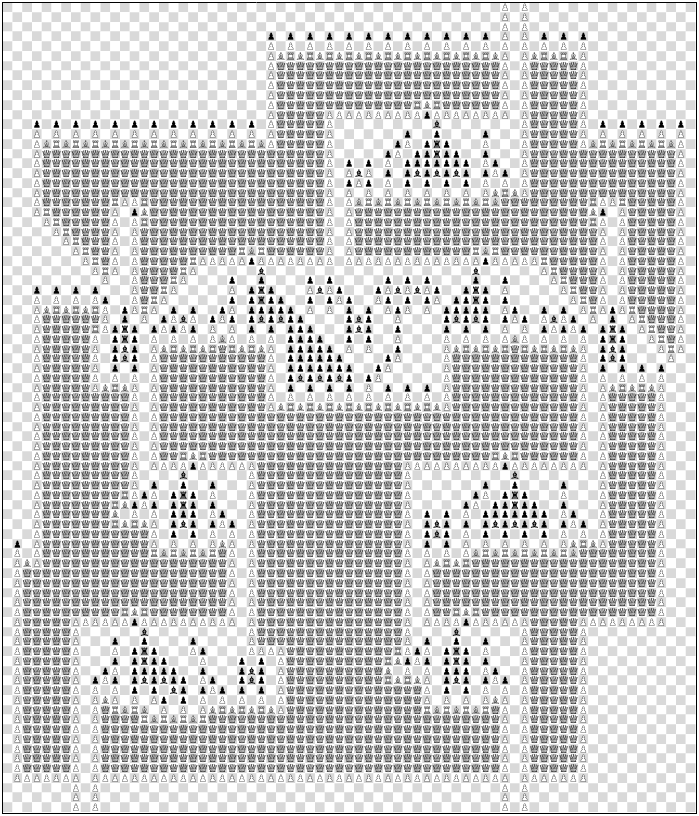}
    \caption{Complete JZ block, as used in JZDEC states. Partial versions of this figure are analyzed in Section~\ref{sec:jzdec}.}
    \label{fig:App_Full_JZ_Block}
\end{figure}
\newpage

\begin{figure}[H]
    \centering
    \includegraphics[height=0.95\textheight]{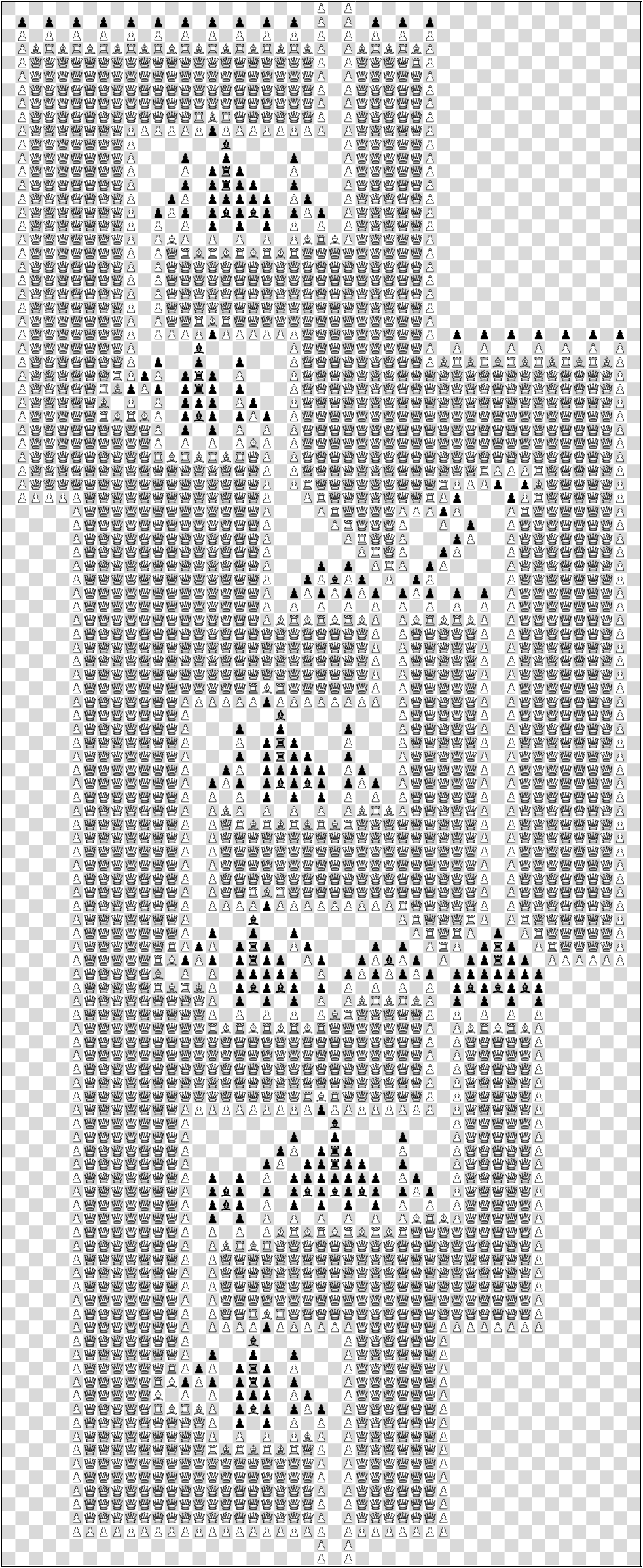}
    \caption{Complete black input block, as used in BLACK states. A partial version of this figure is analyzed in Section~\ref{sec:input}.}
    \label{fig:App_Full_Black_Input_Block}
\end{figure}

\begin{figure}[H]
    \centering
    \includegraphics[width=\textwidth]{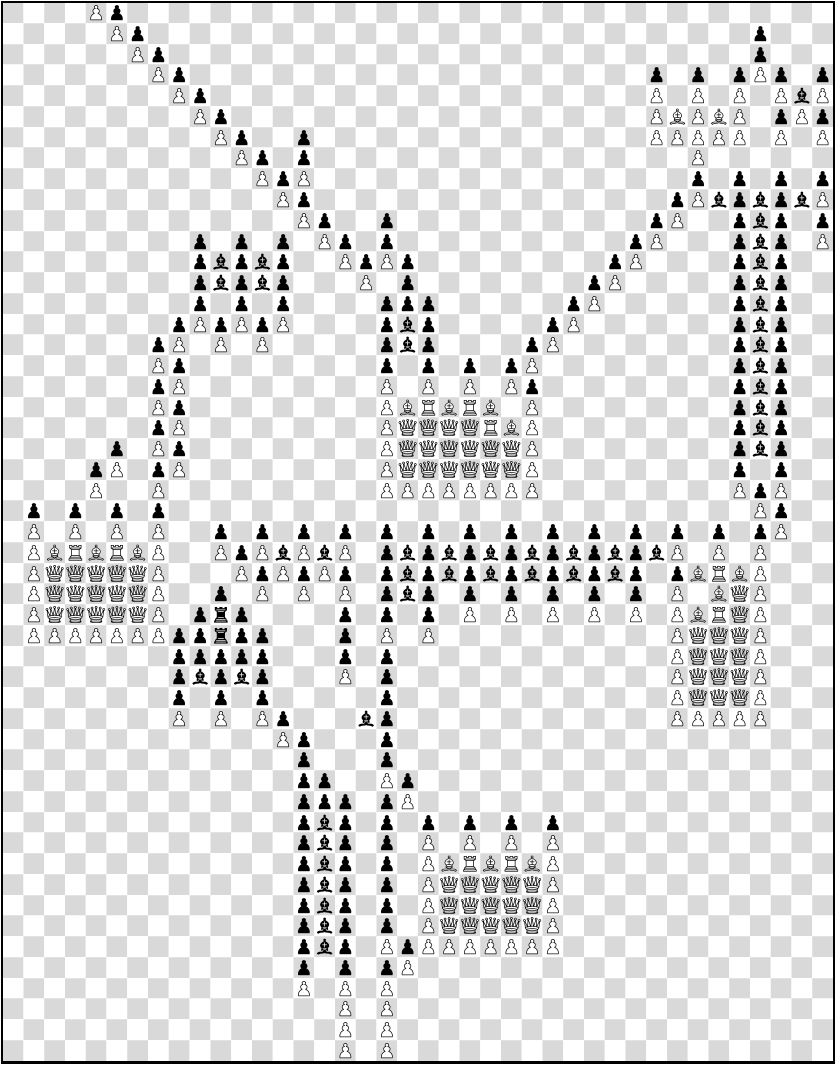}
    \caption{Transition entrance with left-facing diagonal and horizontal white input corridor. This component is used for the appropriate states in the transition area.}
    \label{fig:App_Transition_Entrance_L_White_Input}
\end{figure}

\begin{figure}[H]
    \centering
    \includegraphics[height=0.9\textheight]{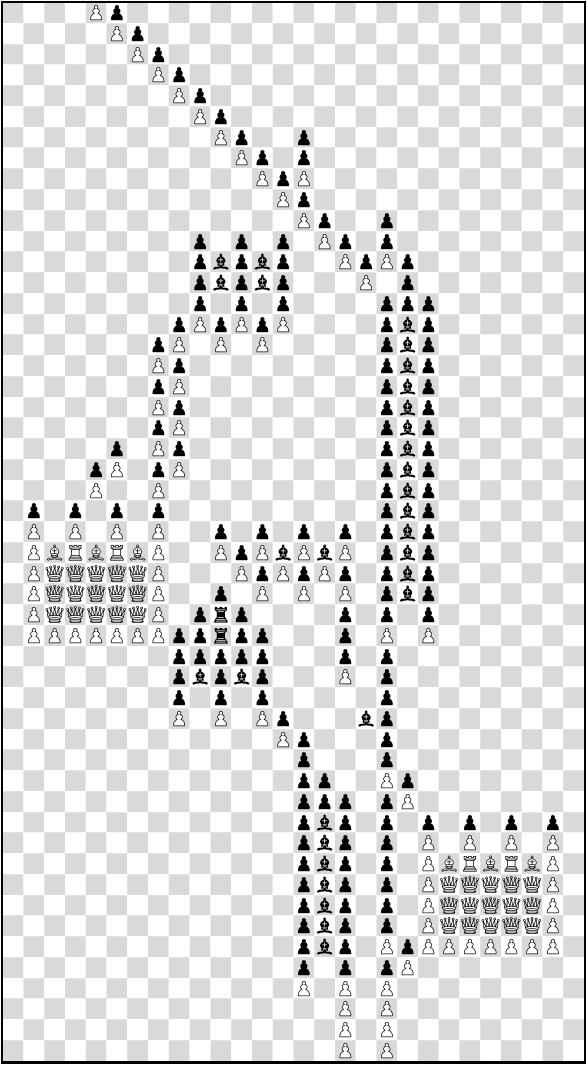}
    \caption{Transition entrance with left-facing diagonal and without horizontal white input corridor. This component is used for the appropriate states in the transition area.}
    \label{fig:App_Transition_Entrance_L}
\end{figure}

\begin{figure}[H]
    \centering
    \includegraphics[height=0.9\textheight]{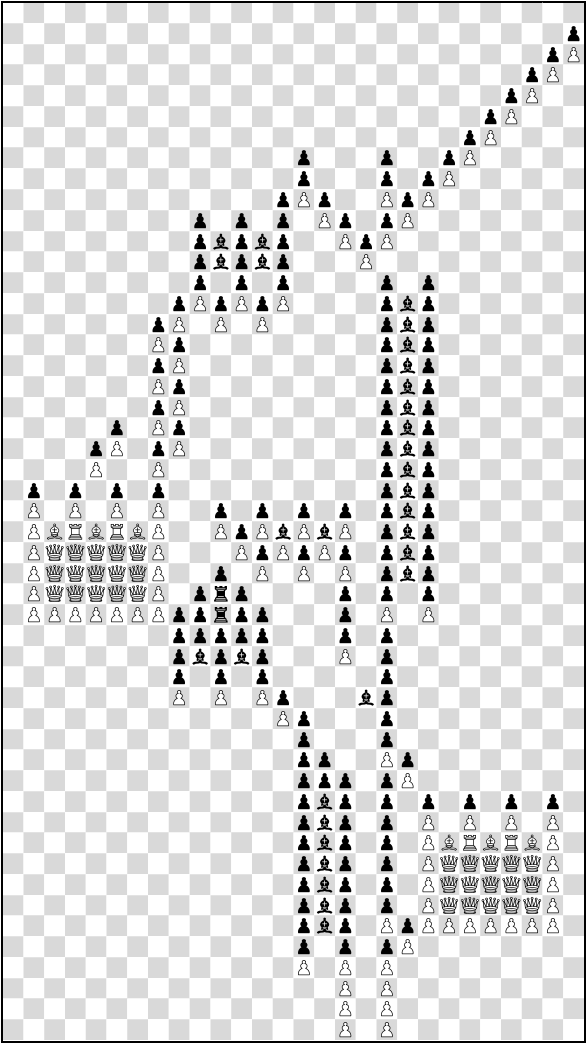}
    \caption{Transition entrance with right-facing diagonal and without horizontal white input corridor. This component is used for the appropriate states in the transition area.}
    \label{fig:App_Transition_Entrance_R}
\end{figure}

\begin{figure}[H]
    \centering
    \includegraphics[scale=0.83]{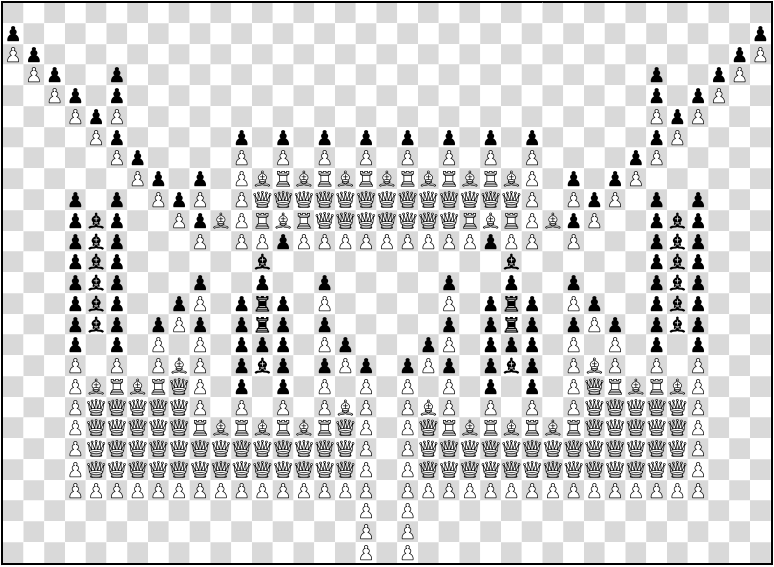}
    \caption{Transition exit component without horizontal white input corridor. This component is used in the transition area for all states other than the WHITE state.}
    \label{fig:App_Transition_Exit}
\end{figure}

\begin{figure}[H]
    \centering
    \includegraphics[scale=0.83]{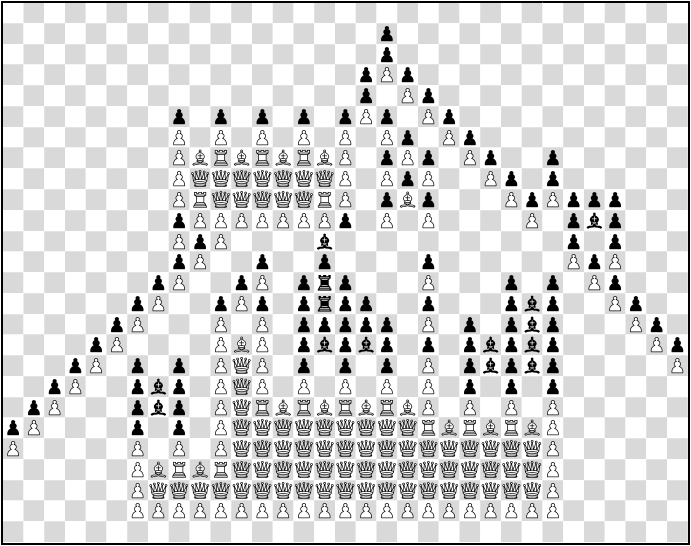}
    \caption{Diagonal turn from left to right. This component and its mirror version are used in the transition area.}
    \label{fig:App_Diagonal_Turn_R}
\end{figure}

\end{appendices}

\bibliographystyle{plain}
\bibliography{Sources}

\end{document}